\documentclass[a4paper,11pt]{article}
\usepackage[T1]{fontenc}
\usepackage{lmodern,microtype,mathtools}
\usepackage{amsmath,amssymb,amsthm}
\usepackage{indentfirst,enumitem,authblk}
\newcommand{\E}{\mathbb E}
\newcommand{\prob}{\mathbb P}
\usepackage[a4paper,textwidth=16cm,textheight=23cm,centering]{geometry}
\usepackage{hyperref}
\hypersetup{colorlinks=true,linkcolor=blue,citecolor=blue,urlcolor=black,
  pdftitle={The Erdős matching theorem for large s},
  pdfauthor={Jie Wen and Benjian Lv},pdfsubject={Draft 5.10},
  bookmarksnumbered=true}
\setlist[itemize]{itemsep=0pt,topsep=0pt}
\theoremstyle{plain}
\newtheorem{theorem}{Theorem}[section]
\newtheorem{lemma}[theorem]{Lemma}
\newtheorem{proposition}[theorem]{Proposition}

\newtheorem{conjecture}{Conjecture}
\newtheorem{claim}{Claim}
\theoremstyle{remark}

\numberwithin{equation}{section}
\allowdisplaybreaks[2]
\title{\bf The Erd\H{o}s matching theorem for large $s$}
\author[1]{Jie Wen\thanks{E-mail: \text{jwen@mail.bnu.edu.cn}}}
\author[1]{Benjian Lv\thanks{Corresponding author. E-mail: \text{bjlv@bnu.edu.cn}}}
\affil[1]{\small Laboratory of Mathematics and Complex Systems (Ministry of Education),
School of Mathematical Sciences, Beijing Normal University, Beijing 100875, China}
\date{}
\AddToHook{env/abstract/begin}{\setlength{\leftmargini}{0.5cm}}
\begin{document}
\renewcommand{\baselinestretch}{1.2}
\maketitle

\vspace{-1.5em}
\begin{abstract}
We prove the Erd\H{o}s matching conjecture whenever $s$ exceeds
an absolute constant, determining all maximum-sized families of
$k$-subsets of an $n$-set with no $s+1$ pairwise disjoint
members.


\end{abstract}

\section{Introduction}

How large can a family $\mathcal F$ of $k$-subsets of
$[n]=\{1,2,\ldots,n\}$ be if no $s+1$ of its members are pairwise
disjoint? A collection of pairwise disjoint members of $\mathcal F$
is called a \emph{matching}, and the maximum size of such a
collection is the \emph{matching number} $\nu(\mathcal F)$.
Since a matching of size $s+1$ requires $k(s+1)$ points, we may
take the entire family $\binom{[n]}k$ of $k$-subsets of $[n]$
whenever $n<k(s+1)$.

For $n\geq k(s+1)$, the same observation suggests taking all the
$k$-sets contained in a fixed $(k(s+1)-1)$-set. We call such a
family a \emph{clique}. Another way to ensure that
$\nu(\mathcal F)\leq s$ is to take all the $k$-sets intersecting
a fixed $s$-set, giving what we call a \emph{cover family}.
Both constructions have matching number $s$. In 1965, Erd\H{o}s
conjectured that one of them is always extremal.

\begin{conjecture}[Erd\H{o}s matching conjecture~\cite{Erdos}]\label{conj:emc}
Let $n,k,s$ be positive integers with $n\geq k(s+1)$.
If $\mathcal F\subseteq\binom{[n]}k$ and $\nu(\mathcal F)\leq s$, then
\[
 |\mathcal F|\leq
 \max\left\{\binom{k(s+1)-1}k,\ \binom nk-\binom{n-s}k\right\}.
\]
\end{conjecture}

The Erd\H{o}s matching conjecture, one of the central problems in
extremal set theory, has attracted substantial attention over the
past six decades and has proved exceptionally challenging.
Two celebrated special cases are the Erd\H{o}s--Gallai matching
theorem~\cite{EG} for $k=2$ and the Erd\H{o}s--Ko--Rado
theorem~\cite{EKR} for $s=1$. Even for $k=3$, progress was slow.
Frankl, R\"odl and Ruci\'nski~\cite{FRR} proved the conjecture
for $n\geq4(s+1)$,
and \L uczak and Mieczkowska~\cite{LM} for all sufficiently large
$n$. Nearly
half a century after the conjecture was posed, Frankl~\cite{FranklThree} settled this case in full. For $k=4$, Frankl, Lu, Ma and
Wu~\cite{FLMW} proved the conjecture for $n\geq5s$ and sufficiently
large $n$. Hou, Hu and Liu~\cite{HHL} obtained the full range
of $n$ for $s\geq6004$. Very recently, Bence-Muk~\cite{BM}
verified the conjecture for $s=2$ and $k\in\{4,5,6\}$.

For general $k$ and $s$, a clique is extremal when $n=k(s+1)$,
as is implicit in the work of Kleitman~\cite{Kleitman}.
Frankl~\cite{FranklClique}
showed that a clique remains extremal for
$k(s+1)\leq n<(k+\varepsilon_k)(s+1)$, where
$\varepsilon_k=1/(2k^{2k+1})$ and $s>k$. For $k\geq5$
and $s>101k^3$, Kolupaev and Kupavskii~\cite{KK} enlarged this
range considerably by taking $\varepsilon_k=1/(100k)$.

At the other end of the range, Erd\H{o}s~\cite{Erdos} proved
that a cover family is extremal for $n>C_ks$, where $C_k$
depends only on $k$. Bollob\'as, Daykin and Erd\H{o}s~\cite{BDE}
proved this for $n>2k^3s$. Huang, Loh and Sudakov~\cite{HLS}
obtained the same conclusion for $n>3k^2(s+1)$, and Frankl,
\L uczak and Mieczkowska~\cite{FLM} for $n>2k^2s/\log k$.
A major advance came in 2013, when Frankl~\cite{Frankl} gave
an elegant, purely combinatorial proof for $n\geq(2k-1)s+k$.
A key ingredient was his extension of Katona's intersecting
shadow theorem (see, e.g.,~\cite[Theorem~1.3]{FranklKatona})
to families with bounded matching number. In 2018, Frankl and
Kupavskii~\cite{FK} further improved the range to $n\geq(5k-2)s/3$
for all sufficiently large $s$ by proving concentration
inequalities for the number of members of a family in a random
matching.

Huang, Loh and Sudakov~\cite{HLS} and, independently, Aharoni and
Howard~\cite{AH} proposed the following rainbow version.
Suppose that $s+1$ families of $k$-subsets of $[n]$ each have
size greater than the bound in Conjecture~\ref{conj:emc}. Can we
choose pairwise disjoint sets, one from each family? Huang, Loh
and Sudakov proved this for $n>3k^2(s+1)$. For fixed $k\geq3$
and sufficiently large $s$, Lu, Wang and Yu~\cite{LWY} improved
the range to $n>2k(s+1)$.

A classical Dirac-type problem is to determine the minimum
$d$-degree that guarantees a matching of a given size in a
$k$-uniform hypergraph. In particular, $d=0$ gives the
Erd\H{o}s matching problem. Fractional matchings are a standard
tool in the study of such problems. For $1\leq d<k$, Alon, Frankl,
Huang, R\"odl, Ruci\'nski and Sudakov~\cite{AFHRRS} reduced the
determination of the asymptotic minimum $d$-degree threshold
for a perfect matching to its fractional analogue. See
Zhao~\cite{Zhao} for a survey.

The study of matchings and fractional matchings in hypergraphs
leads naturally to a classical problem in probability. By duality,
the fractional matching number equals the minimum weight of a
fractional vertex cover. Thus, if we sample $k$ vertices
independently and uniformly, they can form an edge only if
their weights sum to at least one.
For a sum $S$ of independent nonnegative random variables with
given means, Samuels~\cite{Samuels,SamuelsFour} conjectured a sharp
upper bound on $\prob(S\geq t)$ for $t>\E S$. For one summand
this is Markov's inequality. Samuels established the bound for
at most four summands. In a recent breakthrough, Ling~\cite{Ling}
proved the conjecture in full. Using Samuels' result, Alon
et~al.~\cite{AFHRRS} proved the asymptotic fractional Erd\H{o}s
matching conjecture in certain ranges for $k=3,4$.

A similar approach led to a major advance on the Manickam--Mikl\'os--Singhi
conjecture~\cite{MM,MS}. It asserts that for $n\geq4k$ every
sequence of $n$ real numbers with nonnegative sum has at least
$\binom{n-1}{k-1}$ subsequences of length $k$ whose sum is also
nonnegative. As Ruci\'nski observed (see~\cite{AHS}),
this is equivalent to the assertion that for $n\geq4k$ the
maximum number of edges in an $n$-vertex $k$-uniform hypergraph
with no perfect fractional matching is $\binom{n-1}k$. Alon,
Huang and Sudakov~\cite{AHS} combined fractional covers with a
tail estimate to prove the conjecture for $n\geq33k^2$.
Very recently, the conjecture was settled by the authors~\cite{MMS}.

Sharp tail bounds for sums of independent random variables
have recently led to two major advances on the Erd\H{o}s
matching conjecture. Cao, Liu and Zhang~\cite{CLZ} obtained
an approximate fractional cover by an elegant application of the
weak hypergraph regularity lemma. For fixed
$k\geq2$ and $n\geq(k+1)s$, they showed that if $\nu(\mathcal F)\leq s$,
then there is a fractional cover of weight at most $s+o(n)$
for all but $o(n^k)$ members of $\mathcal F$. Combining this
with a tail estimate and a stability argument, they proved that
a cover family is extremal in this range for all $s$ sufficiently
large in terms of $k$. As they observed in~\cite[Section~6.1]{CLZ},
Ling's theorem extends the range to $n\geq(k+0.6)s$ for each
fixed $k\geq5$ and all sufficiently large $s$.

In a remarkable recent paper, Chi, Sun and Wang~\cite{CSW}
proved Conjecture~\ref{conj:emc} for each fixed $k\geq3$, all
$s\geq s_0(k)$ and every $n\geq k(s+1)$, and characterized
all extremal families in this range. A key ingredient
was their proof of a conjecture of \L uczak, Mieczkowska
and \v Sileikis~\cite{LMS} on the maximum tail probability of
a sum of independent and identically distributed nonnegative
random variables with a given mean.

\medskip
In this paper, we settle the Erd\H{o}s matching conjecture for
all but finitely many values of $s$.

\begin{theorem}\label{thm:main}
There exists an absolute constant $s_0$ such that the following
holds for all integers $s\geq s_0$, $k\geq1$ and $n\geq k(s+1)$.
If $\mathcal F\subseteq\binom{[n]}k$ and $\nu(\mathcal F)\leq s$, then
\[
 |\mathcal F|\leq
 \max\left\{\binom{k(s+1)-1}k,\ \binom nk-\binom{n-s}k\right\}.
\]
Moreover, equality holds only if $\mathcal F$ consists of all
$k$-sets contained in a fixed $(k(s+1)-1)$-set or of all $k$-sets
intersecting a fixed $s$-set.
\end{theorem}

\medskip
\noindent\pdfbookmark[2]{Organization}{organization}%
\textbf{Organization.}
The rest of this paper is organized as follows.
In Section~\ref{sec:outline} we outline the proof of
Theorem~\ref{thm:main}. In Section~\ref{sec:tools} we collect
some preliminary results and reduce the proof to two values
of $n$ (Proposition~\ref{prop:crossing}). In Section~\ref{sec:pair}
we use random pairings to reduce the uniformity and obtain a
density bound valid for all $k$. Sections~\ref{sec:shift}
and~\ref{sec:nonshift} deal with families close to one of the
two extremal constructions, first for shifted families and then
in general. In Section~\ref{sec:main} we complete the proof of
Proposition~\ref{prop:crossing} assuming a uniform stability
result for sums of independent random variables
(Proposition~\ref{prop:iid}). We reduce this result to a
statement about local maxima in Section~\ref{sec:iid} and
prove the latter in Section~\ref{sec:local}.
Section~\ref{sec:numerical} contains the numerical estimates.

\section{Outline of the proof of Theorem~\ref{thm:main}}\label{sec:outline}

Let $\mathcal F$ be a largest family of $k$-subsets of $[n]$ with
matching number at most $s$. Our first aim is to show that
$\mathcal F$ is close to a clique or a cover family. When $k$ is
small compared with $s$, we use a fractional cover of almost
all members of $\mathcal F$ to reduce this question to a stability
problem for sums of independent random variables. For larger $k$,
the main idea is to reduce the uniformity by alternating random
pairings with shifts. We use the linear algebra method to show that if
the resulting family is close to a clique or a cover family, then
$\mathcal F$ is close to a construction of the same type. Finally,
a matching argument shows that $\mathcal F$ itself is a clique
or a cover family.

Two ingredients in the proof are motivated by the authors'
recent work on the Manickam--Mikl\'os--Singhi conjecture~\cite{MMS}.
The first is the cap-move technique. In~\cite{MMS}, the authors
adapted Han's cap-move reformulation~\cite{Han} of Ling's
deletion argument~\cite{Ling} to derive tail bounds for
weighted Bernoulli sums. Here we extend these bounds to sums
of independent nonnegative random variables. Together with
fractional covers, Lemma~\ref{lem:cap}\,\textup{(ii)} gives a
density bound uniform in $k$ (Lemma~\ref{lem:weak}). The sharper
estimate in Lemma~\ref{lem:cap}\,\textup{(i)}, which takes into
account the conditional mean shortfall, is crucial to the proof
of the uniform stability result (Proposition~\ref{prop:iid}).

The second is the linear algebra method involving the inclusion
and disjointness matrices of the Johnson scheme. In~\cite{MMS},
the authors used these matrices to estimate the number of disjoint
pairs between two families. Here we use the eigenspace decomposition
of the Johnson scheme to estimate the changes in density and point
degrees under random pairing and the deletion of sets.
These estimates are essential both in reducing the uniformity
and in recovering the extremal families.

\medskip
\noindent\pdfbookmark[2]{The initial reduction}{outline0}%
\textbf{The initial reduction.}
Put $r=s+1$ and write $n=rk+d$. We may assume $k\geq2$.
For $Q\in\binom{[n]}{rk-1}$ and $X\in\binom{[n]}{r-1}$, write
\[
 \mathcal C_Q=\binom Qk
 \qquad\text{and}\qquad
 \mathcal S_X=\left\{F\in\binom{[n]}k:F\cap X\ne\emptyset\right\}
\]
for the clique on $Q$ and the cover family determined by $X$,
respectively. As $n$ increases, $|\mathcal C_Q|$ remains constant,
whereas $|\mathcal S_X|$ increases strictly. Let $n_0$ be the
largest integer $n$ for which $|\mathcal C_Q|\geq|\mathcal S_X|$.
In Section~\ref{sub:induction} we reduce the theorem to the two cases
$n=n_0,n_0+1$ for shifted families (Proposition~\ref{prop:crossing}).

Recall that in a shifted family we may replace any point of a
member by a smaller point outside the member. For $n<n_0$ we
adjoin isolated points. For $n>n_0+1$ we use induction on $n$,
starting at $n_0+1$, where the cover family is extremal.
By shiftedness, the shadow of the $k$-sets in $[n-1]$ outside
the family is disjoint from the link of $n$. Thus the
Kruskal--Katona theorem gives the required bound on this link.
Shifting preserves size and does not increase the matching number
(Lemma~\ref{lem:shifts}\,\textup{(ii)}). To recover the equality
cases we show that if a shift gives a clique or a cover family,
the original family is of the same type (Lemma~\ref{lem:unshift}).

Suppose then that $n\in\{n_0,n_0+1\}$. Thus $0.4r\leq d\leq0.6r$
for large $r$ (Lemma~\ref{lem:two-sizes}). Let
$\mathcal F\subseteq\binom{[n]}k$ be shifted with $\nu(\mathcal F)<r$
and $\rho(\mathcal F)=|\mathcal F|/\binom nk\geq\max\{\rho_1,\rho_2\}$,
where $\rho_1$ and $\rho_2$ are the densities of a clique and a
cover family, respectively.

For a uniform family $\mathcal A$, let $\Delta_C(\mathcal A)$
and $\Delta_S(\mathcal A)$ be the minima of
$\rho(\mathcal A\setminus\mathcal T)$ over cliques and cover
families, respectively, on the same ground set and of the same
uniformity. For $\mathcal F$ the minima are attained by
$\mathcal C_{[rk-1]}$ and $\mathcal S_{[r-1]}$ by shiftedness
(Lemma~\ref{lem:shifts}\,\textup{(i)}). Thus by Lemma~\ref{lem:shift}
it suffices to show that, as $r\to\infty$ with $k$ allowed to vary,
\[
 \min\{\Delta_C(\mathcal F),\Delta_S(\mathcal F)\}=o(1).
\]

\medskip
\noindent\pdfbookmark[2]{The reduced family and its four properties}{outline1}%
\textbf{The reduced family.}
Suppose first that $k\leq r^{1/8}$. By Lemma~\ref{lem:round}
we can assign nonnegative weights of sum less than $r$ to the points
of $[n]$ so that all but $o(\binom nk)$ members of $\mathcal F$
have weight at least one. If we sample $k$ points independently
and uniformly from $[n]$, they are distinct with probability
$1-o(1)$. Conditional on this event, they form a uniform $k$-set.
Hence the probability that their total weight is at least one
is bounded below by $\rho(\mathcal F)-o(1)$.

For larger $k$ this argument may fail. Indeed, if $k/r\to\infty$,
then $n\sim rk$ and the probability that the $k$ points are
distinct tends to zero. To apply independent sampling for
arbitrary $k$, we first reduce the uniformity.

We construct a shifted family
$\mathcal H\subseteq\binom{[rj+d]}j$ with the following properties.
\begin{itemize}
\item[\rm(i)] $2\leq j\leq\min\{k,r^{1/8}\}$. If $j<k$, then $j>r^{1/8}/2$.
\item[\rm(ii)] $\nu(\mathcal H)<r$.
\item[\rm(iii)] $\rho(\mathcal H)=\rho(\mathcal F)+o(1)$.
\item[\rm(iv)] Closeness to either construction passes from $\mathcal H$
to $\mathcal F$. More precisely,
\[
 \Delta_C(\mathcal H)=o(1)\ \Longrightarrow\ \Delta_C(\mathcal F)=o(1)
 \quad\text{and}\quad
 \Delta_S(\mathcal H)=o(1)\ \Longrightarrow\ \Delta_S(\mathcal F)=o(1).
\]
\end{itemize}
Lemma~\ref{lem:iterate} gives \textup{(i)}--\textup{(iii)}.
By \textup{(i)} and \textup{(ii)} we may apply Lemma~\ref{lem:round}
to $\mathcal H$. Using \textup{(iii)} and the uniform stability
estimate of Proposition~\ref{prop:iid}, we find a construction
approximating $\mathcal H$ (Lemma~\ref{lem:end}).
Lemma~\ref{lem:reverse} gives \textup{(iv)}.

\medskip
\noindent\pdfbookmark[2]{Pairing and shifting}{outline2}%
\textbf{The construction of $\mathcal H$ (Lemma~\ref{lem:iterate}).}
Keeping $r$ and $d$ fixed, we start with $i=k$ and $\mathcal A=\mathcal F$.
Given a shifted family $\mathcal A\subseteq\binom{[ri+d]}i$ with
$\nu(\mathcal A)<r$, we stop if $i\leq r^{1/8}$ and put $j=i$
and $\mathcal H=\mathcal A$. Otherwise we proceed as follows.

\smallskip
\noindent\emph{Step A. Random pairing.}
Put $\ell=\lceil i/2\rceil$ and $m=r\ell+d$. We add $2m-(ri+d)$
points and partition the enlarged set into $m$ pairs labelled
by $[m]$. We put an $\ell$-set of labels in $\mathcal G\subseteq\binom{[m]}\ell$
if the union of the corresponding pairs, after the adjustments
described below, belongs to $\mathcal A$. By Lemma~\ref{lem:pair}
we can arrange that $\nu(\mathcal G)<r$ and
$\rho(\mathcal G)=\rho(\mathcal A)+O(i^{-1/5})$. We retain one
representative $\sigma(h)\in[ri+d]$ of each pair $h\in[m]$ for
use when we reverse this step.

\smallskip
\noindent\emph{Step B. Shifting.}
Both Lemmas~\ref{lem:round} and~\ref{lem:pair} require
shiftedness. Thus we shift $\mathcal G$ until no shift changes it.
We replace $\mathcal A$ by the resulting family and $i$ by
$\ell$, and return to the stopping rule.

If $k\leq r^{1/8}$, then $\mathcal H=\mathcal F$. Otherwise
the last pairing gives $j>r^{1/8}/2$. Only Step A can change
the density. In reverse order the uniformities grow geometrically,
so the errors sum to $O(r^{-1/40})$ independently of the
number of pairings.

\medskip
\noindent\pdfbookmark[2]{Choosing the representatives}{outline3}%
\textbf{The choice of representatives (Lemma~\ref{lem:pair}).}
For \textup{(iv)} we need more information from Step A. At every
uniformity a clique is determined by the $d+1$ points outside
it and a cover family by the $r-1$ points of its cover. To
identify the corresponding points in $[ri+d]$ from those in
$[m]$, we compare sums of degrees before and after pairing.

Write $I(\binom Y1,\mathcal G)=\sum_{G\in\mathcal G}|G\cap Y|$.
In Step A we choose $\mathcal G$ and the injection
$\sigma:[m]\to[ri+d]$ together so that for every $Y\subseteq[m]$
with $|Y|\leq2r$,
\[
 \frac{I(\binom Y1,\mathcal G)}{\binom m\ell}
 =\frac{I(\binom{\sigma(Y)}1,\mathcal A)}{\binom{ri+d}i}
    +O(i^{-1/5}).
\]
The estimate holds also for the complements. We need the same
$\sigma$ for all $Y$ since we choose $Y$ only when reversing Step A.

For even $i$ and $d=0$, a union of $\ell$ pairs is already an
$i$-set in $[ri]$. In general we divide $[ri+d]$ into an initial
segment and a final segment, reserving the latter for
replacements. Starting with a uniform pairing, we exchange
points between pairs so that each pair meets the initial segment.
In each union of $\ell$ pairs we replace the added points by
distinct unused points chosen uniformly from the final segment
and, for odd $i$, delete a uniform point of the union in the
initial segment. We keep the $\ell$-set if these choices are
possible and the resulting $i$-set belongs to $\mathcal A$.

Different unions may receive the same replacement. However, a
matching of size $r$ in $\mathcal G$ would leave $d$ pairs unused.
These supply $d$ points of the initial segment, and for odd $i$
we also have the $r$ deleted points. Thus we have at least
$2m-(ri+d)$ unused points smaller than every replacement. By shiftedness we could
use them to make all replacements distinct, giving a matching
of size $r$ in $\mathcal A$.

To choose $\sigma$, we consider the orthogonal decomposition
of the indicator vector of $\mathcal A$ in the Johnson scheme.
Its projection
onto the first nontrivial eigenspace is determined by the point
degrees (Lemma~\ref{lem:point-projection}). The corresponding
point weights are proportional to the differences between the
link densities and $\rho(\mathcal A)$. We give added points
weight zero. Under pairing, the weights of the two points in
each pair simply add. The difficulty is that the higher eigenspaces
may also contribute to the new point degrees. In
Lemma~\ref{lem:pairhigh} we show that for a uniform pairing
this contribution is small on average.

In each pair we retain an original point of largest absolute
weight. For a uniform pairing, the expected sum of the fourth
powers of the smaller absolute weights is $O(r/i)$, since the sum
of squared weights is $O(r)$. Thus by H\"older's inequality the
expected loss in the normalized degree sum is $O(i^{-1/4})$,
even if we choose $Y$ after pairing. Claims~\ref{cl:pairtv}
and~\ref{cl:pairexchange} account for the adjustments to the
unions and the pairing. This gives both estimates for the same outcome.

\medskip
\noindent\pdfbookmark[2]{Independent sampling}{outline4}%
\textbf{Finding the construction by independent sampling.}
By Lemma~\ref{lem:densities}, the main terms for $\rho_1$ and
$\rho_2$ are $(rk/n)^k$ and $1-(1-r/n)^k$, respectively.

These agree when $r/n=x_k=1/(k+c_k)$, where
$(kx_k)^k=1-(1-x_k)^k$ (see~\eqref{eq:cross}).
At both $n_0$ and $n_0+1$, Lemma~\ref{lem:two-sizes} gives
\[
 d/r=c_k+O(1/r)\qquad\text{and}\qquad
 \rho_i=(kx_k)^k+O(1/r)\quad(i=1,2).
\]
If $j<k$, then $j,k\to\infty$, so $c_j,c_k\to-\log(1-e^{-1})$
and both $(jx_j)^j$ and $(kx_k)^k$ tend to $1-e^{-1}$.
Thus in all cases $d/r=c_j+o(1)$ and, by property \textup{(iii)}
of $\mathcal H$,
$\rho(\mathcal H)\geq(jx_j)^j-o(1)$.

To see why this is the right density, let $U_1,\ldots,U_j$ be
independent and uniform on $(0,1)$. For a nonincreasing function
$v:(0,1)\to[0,1]$, put $E=\{\sum_{i=1}^jv(U_i)\geq1\}$.
For each of the following two functions we have
$\int_0^1 v=x_j$ and $\prob(E)=(jx_j)^j$.
\begin{itemize}
\item[\rm(i)] For $v=\mathbf1_{(0,jx_j]}/j$, all $j$ terms must be
positive. Thus $E=H_C=\{\max_i U_i\leq jx_j\}$.
\item[\rm(ii)] For $v=\mathbf1_{(0,x_j]}$, one positive term suffices.
Thus $E=H_S=\{\min_i U_i\leq x_j\}$.
\end{itemize}
Chi, Sun and Wang~\cite[Theorem~1.2(iii)]{CSW} showed that
these two distributions of $v(U_1)$ are the only ones that
maximize $\prob(E)$ subject to $\int_0^1v\leq x_j$.
Since $j$ may tend to infinity with $r$, we need the following
stability version of their result with $\delta$ independent of $j$.

\medskip
\noindent\pdfbookmark[2]{Uniform stability at the crossing}{outline5}%
\textbf{Uniform stability (Proposition~\ref{prop:iid}).}
\emph{For every $\varepsilon>0$ there is a $\delta>0$ such that
for all $j\geq2$ and all $v$ as above with $\int_0^1v\leq x_j$,}
\[
 \prob(E)\geq(jx_j)^j-\delta
 \quad\Longrightarrow\quad
 \min\{\prob(E\setminus H_C),\prob(E\setminus H_S)\}\leq\varepsilon.
\]

\medskip
\noindent\pdfbookmark[2]{Coupling the two samples}{outline6}%
\textbf{Coupling the two samples (Lemma~\ref{lem:end}).}
We use the same $U_i$ to choose a $j$-set and to form the sum.
To keep the mean of each summand at most $x_j$, we enlarge the ground set to
$[N]$, where $N=\max\{rj+d,\lceil r/x_j\rceil\}$. As $d/r=c_j+o(1)$,
we add only $o(r)$ isolated points. Lemma~\ref{lem:round} gives
weights $1\geq w_1\geq\cdots\geq w_N\geq0$ of sum less than $r$
such that all but $o(\binom Nj)$ members of $\mathcal H$ have
weight at least one.

To see why these weights exist, set aside the first
$B=\lceil r^{2/3}\rceil$ points. If the remaining family had
a fractional matching of size $r$, we could sample $r$ members
independently with probabilities proportional to its weights.
For $i>B$ the expected number of occurrences in $[i]$ would be
at most $i-B$.
By Hoeffding's inequality we can make all these counts at most
$i$ simultaneously. Replacing the $h$th smallest occurrence by
$h$ gives $r$ disjoint members by shiftedness, a contradiction
(Claim~\ref{cl:round-matching}). Linear programming duality gives the weights, since only $o(\binom Nj)$ sets
meet $[B]$ and sorting cannot decrease the number of covered members.

Put $v(u)=w_{\lceil Nu\rceil}$, so $\int_0^1v<r/N\leq x_j$.
Let $A$ be the event that the $\lceil NU_i\rceil$ form a member
of $\mathcal H$. With probability $1-o(1)$ these points are
distinct and in $[rj+d]$, in which case they form a uniform
$j$-set there. Hence $\prob(A)=\rho(\mathcal H)+o(1)$ and
$\prob(A\setminus E)=o(1)$, so $\prob(E)\geq(jx_j)^j-o(1)$.
By Proposition~\ref{prop:iid}, for some $H\in\{H_C,H_S\}$ we have
\[
 \prob(A\setminus H)
 \leq\prob(A\setminus E)+\prob(E\setminus H)=o(1).
\]
Since $Nx_j-r=o(r/j)$, replacing $jx_j$ by $(rj-1)/N$ and $x_j$
by $(r-1)/N$ changes either event with probability $o(1)$.
On distinct points of $[rj+d]$ the new events mean membership
in $\mathcal C_{[rj-1]}$ and $\mathcal S_{[r-1]}$, respectively.
Thus $\rho(\mathcal H\setminus\mathcal T)=o(1)$ for one of these
constructions $\mathcal T$. As $\rho(\mathcal T)=(jx_j)^j+o(1)$,
we also have $\rho(\mathcal H)=(jx_j)^j+o(1)$.

\medskip
\noindent\pdfbookmark[2]{Reversing the reduction}{outline7}%
\textbf{Reversing the reduction (Lemma~\ref{lem:reverse}).}
For \textup{(iv)} we may assume $j<k$. Then $j>r^{1/8}/2$
and eventually $0.45<d/r<0.47$. At each step both constructions
and the intermediate family have density $1-e^{-1}+o(1)$
by Lemmas~\ref{lem:iterate}, \ref{lem:end} and~\ref{lem:densities}.

Passing to a subsequence, we fix the type of construction
approximating $\mathcal H$. At each step the minimizing set
may change, but we keep the same type. To see why the errors do not accumulate, we use the
following result in the range of $d$ common to its two parts.

\medskip
\noindent\pdfbookmark[2]{The excluded interval}{outline8}%
\textbf{An excluded interval (Lemma~\ref{lem:nonshift}).}
\emph{Fix a sufficiently small $\gamma>0$. For sufficiently large
$r$ and $k$, if $0.45r\leq d\leq0.47r$ and
$\mathcal A\subseteq\binom{[rk+d]}k$ has $\nu(\mathcal A)<r$, then
the following hold.}
\begin{itemize}
\item[\rm(i)] $|\rho(\mathcal A)-\rho_1|\leq\gamma^3$ implies
$\Delta_C(\mathcal A)\notin[\gamma^2,\gamma]$.
\item[\rm(ii)] $|\rho(\mathcal A)-\rho_2|\leq\gamma^3$ implies
$\Delta_S(\mathcal A)\notin[\gamma^2,\gamma]$.
\end{itemize}

For fixed $\gamma$ and sufficiently large $r$, the corresponding
minimum for $\mathcal H$ is less than $\gamma^2$. At each step
it suffices to keep the minimum below $\gamma$, since
Lemma~\ref{lem:nonshift} then puts it below $\gamma^2$ again.

\smallskip
\noindent\emph{Reversing Step B.}
We undo the shifts one at a time. A single shift changes
membership for at most a fraction $2/r$ of all sets. Keeping
the same construction gives a minimum at most $\gamma^2+2/r<\gamma$.

\smallskip
\noindent\emph{Reversing Step A.}
We are now back at the family $\mathcal G$ of $\ell$-sets of
$[m]$ obtained by pairing. Choose a construction $\mathcal T$
of the fixed type with $\rho(\mathcal G\setminus\mathcal T)<\gamma^2$.
\begin{itemize}
\item[\rm(i)] For a clique, let $Y$ consist of the $d+1$ points
outside it. The members of $\mathcal G$ meeting $Y$ form
$\mathcal G\setminus\mathcal T$.
\item[\rm(ii)] For a cover family $\mathcal T=\mathcal S_Y$,
the members of the complement of $\mathcal G$ meeting $Y$ form
$\mathcal T\setminus\mathcal G$. Its density differs from that
of $\mathcal G\setminus\mathcal T$ by $o(1)$.
\end{itemize}
Let $U$ be uniform on $\binom{[m]}\ell$. Since $|Y|\leq2r$,
we have $\E|U\cap Y|^3\leq22$. In the clique case H\"older's
inequality gives
\[
 \frac{I(\binom Y1,\mathcal G)}{\binom m\ell}
 =\E[|U\cap Y|\mathbf1_{\{U\in\mathcal G\setminus\mathcal T\}}]
 \leq22^{1/3}\rho(\mathcal G\setminus\mathcal T)^{2/3}
 <3\gamma^{4/3}.
\]
In the cover case we obtain the bound $3\gamma^{4/3}+o(1)$ for
the complement of $\mathcal G$.

We now use the injection $\sigma$ chosen in this round of Step A.
By Lemma~\ref{lem:pair} the same bounds hold up to $o(1)$ for
the normalized degree sums over $\sigma(Y)$ in $\mathcal A$
and its complement, respectively. We take the
clique on $[ri+d]\setminus\sigma(Y)$ in the first case and
the cover family $\mathcal S_{\sigma(Y)}$ in the second.
Each set in the corresponding difference is counted at least
once. Reversing the difference again in the cover case, we
obtain a minimum at most $3\gamma^{4/3}+o(1)<\gamma$ and hence
less than $\gamma^2$. The error is uniform over all rounds since
$i\geq j>r^{1/8}/2$.

Thus the corresponding minimum for $\mathcal F$ is less than
$\gamma^2$ independently of the number of rounds. Since $\gamma$
can be arbitrarily small, this proves \textup{(iv)}. By shiftedness we may
take $Q=[rk-1]$ or $X=[r-1]$. In the clique case
$\rho(\mathcal C_Q\setminus\mathcal F)\leq\Delta_C(\mathcal F)$
since $\rho(\mathcal F)\geq\rho_1$. Since $0.4r\leq d\leq0.6r$ and
both $\rho_1$ and $1-\rho_2$ are bounded away from zero
(Lemma~\ref{lem:two-sizes}), Lemma~\ref{lem:shift} applies in
either case, completing the proof of Theorem~\ref{thm:main}.

\medskip
\noindent\pdfbookmark[2]{Completing a matching}{outline9}%
\textbf{Completing a matching.}
In proving Lemmas~\ref{lem:shift} and~\ref{lem:nonshift}, we use
a standard approach to stability problems for matchings in
hypergraphs (see, e.g.,~\cite{LM,LWY,FLMW}). In each case, let
$\mathcal T$ be a clique or a cover family attaining the
corresponding minimum. Assuming that the conclusion fails, we
first find a matching in $\mathcal F\setminus\mathcal T$ and
then extend it to a matching of size $r$ in $\mathcal F$.
In Lemma~\ref{lem:shift}, $|\mathcal F|\geq|\mathcal T|$ gives
$|\mathcal T\setminus\mathcal F|\leq|\mathcal F\setminus\mathcal T|$.
In Lemma~\ref{lem:nonshift} we still have
$|\mathcal T\setminus\mathcal F|\leq(1+\gamma)|\mathcal F\setminus\mathcal T|$,
since $|\rho(\mathcal F)-\rho(\mathcal T)|\leq\gamma^3$ and
$\rho(\mathcal F\setminus\mathcal T)\geq\gamma^2$.

For a clique on $Q$, suppose that $q$ disjoint members together
use $t$ points outside $Q$. There remain exactly $(r-q)k+t-1$
points of $Q$. If we cannot complete the matching there, then
for $1\leq t=o(r-q)$ the proportion of $k$-sets on these points
outside the family is at least $(1-o(1))t/(r-q)$
(Lemma~\ref{lem:small}). For a shifted family we choose members
each using one point outside $Q$. Thus $t=q$ increases by one
at each step, while the proportion increases by at most $o(1/r)$
(Claims~\ref{cl:sh-links} and~\ref{cl:sh-choice}). For an arbitrary
family we may need to increase the ratio further by choosing
members inside $Q$, reducing $r-q$ with little change in $t$
(Claims~\ref{cl:ns-step}--\ref{cl:ns-clean}).

For a cover $X$, restrict the links at points of $X$ to
$[n]\setminus X$. Choosing $m+1$ disjoint members of $\mathcal F$ there allows
us to discard the $m$ smallest links. We need one $(k-1)$-set
from each remaining link, all disjoint from one another and from
the members already chosen. For shifted families the links are
nested. We choose from the smaller links first and find a matching
in the smallest of the remaining dense links
(Claims~\ref{cl:sh-admissible} and~\ref{cl:sh-outside},
Lemma~\ref{lem:weak}\,\textup{(ii)}). Without shiftedness we
choose disjoint sets each belonging to at least $99.9\%$ of the
remaining links, with more than $0.1\%$ of the sets in each link.
Hall's theorem then applies (Claims~\ref{cl:ns-B}--\ref{cl:ns-sets}).

\medskip
\noindent\pdfbookmark[2]{Changes in density and point degrees}{outlineDegrees}%
\textbf{Changes in density and point degrees.}
In both cases we choose a member of one family at each step,
delete its points and restrict the other families to the
remaining points. We estimate the change in density by
counting disjoint pairs. The action of the disjointness matrices
on the eigenspaces of the Johnson scheme allows us to isolate
the contribution of the point degrees to the expected change in
density and to bound the contribution of the higher eigenspaces
(Lemmas~\ref{lem:sh-degree} and~\ref{lem:sh-delete}).
Without shiftedness we first bound individual degrees by
exchanging a point of the minimizing $Q$ or $X$ with one
outside it. To apply the density estimates repeatedly, we also
need to know how the point degrees themselves change after a
deletion. This is the content of Lemma~\ref{lem:ns-restriction}.

\medskip
\noindent\pdfbookmark[2]{Why the estimate is uniform}{outline10}%
\textbf{Why the stability estimate is uniform.}
To prove Proposition~\ref{prop:iid}, we return to $k$ summands
and put $x=x_k$. As $k\to\infty$, both extremal
distributions converge weakly to the point mass at zero, whereas
\[
 \prob(H_C\setminus H_S)=\prob(x<U_i\leq kx\text{ for all }i)
 =((k-1)x)^k\longrightarrow(1-e^{-1})e^{-1}.
\]
This is why we compare the events on the same probability space.

Suppose the proposition fails. Taking a convex combination of
$v$ and the constant function one, we can raise the mean to $x$
without shrinking $E$. Thus for some fixed small $\gamma>0$
we may maximize $\prob(E)$ over distributions of mean $x$ subject to
\[
 \prob(E\setminus H_C)\geq\gamma/2
 \qquad\text{and}\qquad
 \prob(E\setminus H_S)\geq\gamma/2
\]
and still obtain at least $(kx)^k-o(1)$ along a sequence.
Lemma~\ref{lem:usc} ensures that the maximum is attained.
For fixed $k$ the maximum without the two constraints is
$(kx)^k$ and only the two extremal distributions attain it
(Lemma~\ref{lem:local}\,\textup{(i)}). Both are excluded, so
$k\to\infty$.

We use Lemma~\ref{lem:nonshift} a second time to show that both
inequalities are strict. Its proof needs only the weaker density
bound of Lemma~\ref{lem:weak}, obtained by pairing and fractional
covering with the cap-move inequality
(Lemma~\ref{lem:cap}\,\textup{(ii)}) in place of
Proposition~\ref{prop:iid}.

To apply Lemma~\ref{lem:nonshift} to a constrained maximizer,
we turn the event $E$ back into a family of sets.
Take $r=k^3$ and
$N=\lfloor(r-2)/x\rfloor=rk+d$, so $d/r\to-\log(1-e^{-1})$.
Give point $i$ weight $v((i-1)/N)$, with $v(0)=1$.
The $k$-sets of weight at least one form a shifted family with
matching number less than $r$, since the total weight is at most
$1+Nx<r$. Rounding the $U_i$ to the left endpoints of the $N$
equal intervals changes $\prob(E)$ by at most $k/N$. As in
Lemma~\ref{lem:end}, the family and both constructions have density
$(kx)^k+o(1)$. Since the initial segments attain both minima
by Lemma~\ref{lem:shifts}\,\textup{(i)}, the probabilities in
the constraints agree with $\Delta_C$ and $\Delta_S$ for this
family up to $o(1)$.

Both minima are at least $\gamma/2-o(1)>\gamma^2$ and hence
exceed $\gamma$ by Lemma~\ref{lem:nonshift}. Thus $\prob(E\setminus H)>3\gamma/4$
for $H=H_C,H_S$ (Lemma~\ref{lem:event-gap}). By upper
semicontinuity of $\prob(E\cap H)$, any nearby distribution
of mean $x$ with larger $\prob(E)$ would still satisfy both
constraints. Hence we have a local maximum among all distributions
of mean $x$.

\medskip
\noindent\pdfbookmark[2]{Local maxima of the tail probability}{outline11}%
\textbf{Local maxima (Lemma~\ref{lem:local}).}
Part~\textup{(ii)} rules out precisely this sequence. It states
that as $k\to\infty$, at any local maximum of value at least
$(kx)^k-o(1)$ we have
\[
 \min\{\prob(E\setminus H_C),\prob(E\setminus H_S)\}=o(1).
\]
We outline the proof under the contrary assumption that both
probabilities are bounded away from zero. For fixed $k$, the
same argument applied to a maximizer other than the two examples
proves part~\textup{(i)}.

Put $X_i=v(U_i)$ and $S_j=X_1+\cdots+X_j$. Call $S_k\geq1$
a success and $S_k<1$ a failure. We first show that at a local
maximum the common distribution $P$ of the $X_i$ satisfies
$P\{0\}\geq1-kx$ (Claim~\ref{cl:variation}\,\textup{(i)}).
Thus we can add a small mass at any $z\in[0,1]$ while preserving
the mean by rescaling $P$ and adjusting the mass at zero.
By considering the first variation of the probability of success,
we obtain, for some $M\in(x,1]$,
\[
 \prob(S_{k-1}<1-z)=\prob(S_k<1)\frac{M-z}{M-x}
 \qquad\text{for }P\text{-almost every }z
 \quad\text{(Claim~\ref{cl:variation}\,\textup{(ii)}).}
\]
Thus $X_i\leq M$ almost surely. On failure the shortfall
$1-S_k$ has mean $r_0=\E[1-S_k\mid S_k<1]$ and variance at most
$(r_0-1+kx)(M-r_0)$ by Claim~\ref{cl:variation}\,\textup{(iii)}.
In Claim~\ref{cl:local-gap} we show that $M-r_0<(M-x)/20$ and
$M-x>3.3x$. When $k$ tends to infinity, the increase in the
probability of failure after deleting one observation may be
smaller than the error in $\prob(E)\geq(kx)^k-o(1)$. After
passing to a subsequence, we consider two cases. In both cases
we use Lemma~\ref{lem:cap}\,\textup{(i)}.

\begin{itemize}
\item[\rm(i)] Suppose $kr_0$ is bounded. Setting $z=0$ in the identity above expresses
$\prob(S_{k-1}<1)$ in terms of $M$. Thus we compare the probability
of failure after one deletion with the expected shortfall before
the deletion (Lemma~\ref{lem:deletion}).

Since $P\{0\}\geq1-kx$, we may sample observations of mean $1/k$
and independently replace each by zero with probability $1-kx$.
We arrange that $H_C$ is precisely the event of no replacement.
On $E\setminus H_C$ we have a success even after deleting at
least one observation. This gives a lower bound on the expected
shortfall before replacements (Claim~\ref{cl:shortfall}).

We apply Lemma~\ref{lem:cap}\,\textup{(i)} after each deletion.
We combine the estimates by interpolation using the following
$k$ examples. In the $j$th example the first
$k-j$ observations equal $1/k$ and each of the last $j$ independently
equals $j/k$ with probability $1/j$ and zero otherwise. We delete
observations starting from the last and choose weights that give
equality for two consecutive examples
(Claims~\ref{cl:rec} and~\ref{cl:secant}).

\item[\rm(ii)] Suppose $kr_0\to\infty$. We mix $P$ with the law of $X_1$ conditional
on failure. We estimate the change in the probability of failure
to first order and compare it with the cap-move bound for
independent observations from this mixture.
\end{itemize}

By Cantelli's inequality, the variance bound and the first
variation exclude an interval of values of $X_i$
(Claim~\ref{cl:intervals}). Call an observation lower or upper
according to which of the two remaining intervals contains it.
The probability of an upper observation is less than $x$
(Claim~\ref{cl:upper}), so by monotonicity of $v$ it requires
$U_i\leq x$. Thus on $E\setminus H_S$ all observations are lower.
Since $\prob(E\setminus H_S)$ is bounded away from zero, we can
absorb the $o(1)$ error in the probability of failure.

Counting failures with zero or one upper observation gives a
lower bound on the probability of success given that all
observations are lower (Claim~\ref{cl:lower-probabilities}).
The upper bound on the probability of failure given one upper
observation, together with the Berry--Esseen inequality, bounds
the variance of the sum of the lower observations
(Claim~\ref{cl:small-variance}). An exponential moment estimate
now contradicts the lower bound, proving
Lemma~\ref{lem:local}\,\textup{(ii)} and hence
Proposition~\ref{prop:iid}.

\section{Preliminaries and the initial reduction}\label{sec:tools}

Throughout Sections~\ref{sec:tools}--\ref{sec:main} put $r=s+1$ and
$n=rk+d$. We omit the ground set and the uniformity from the
notation for cliques and cover families when they are clear
from the context. For $\mathcal H\subseteq\binom{[n]}k$, write
$\rho(\mathcal H)=|\mathcal H|/\binom nk$ for its density. When
we need to specify the ground set $U$, we write
$\rho_U(\mathcal H)=|\mathcal H|/\binom{|U|}k$ for
$\mathcal H\subseteq\binom Uk$. We omit the argument when the
family is clear. Unless otherwise specified, $\rho=\rho(\mathcal F)$.
For a function $f$ on a family of sets, $\overline f$ denotes its
average. Write $\rho_1$ and $\rho_2$ for the densities of a clique and a
cover family, respectively. Thus
\[
 \rho_1=\frac{\binom{rk-1}k}{\binom{rk+d}k}
 \qquad\text{and}\qquad
 \rho_2=1-\frac{\binom{rk+d-r+1}k}{\binom{rk+d}k}.
\]
For a real number $z$ put $z_+=\max\{z,0\}$ and $z_-=\max\{-z,0\}$.
We take $\binom ab=0$ for $b<0$ or $b>a$. All logarithms are natural.

\subsection{Families of sets and shifting}

For $\mathcal A\subseteq 2^{[n]}$ and $X\subseteq[n]$, let
$\mathcal A[X]$ consist of the members of $\mathcal A$ containing
$X$ and put $\mathcal A[\overline X]=\mathcal A\setminus\mathcal A[X]$.
The link of $X$ in $\mathcal A$ and the family of members disjoint
from $X$ are denoted by
\[
 \mathcal A(X)=\{A\setminus X:A\in\mathcal A[X]\}
 \quad\text{and}\quad
 \mathcal A(\overline X)=\{A\in\mathcal A:A\cap X=\emptyset\},
\]
respectively. When $\mathcal A$ is uniform, we take their densities
on $[n]\setminus X$. We write $\mathcal A[i]$, $\mathcal A(i)$
and $\mathcal A(\overline i)$ when $X=\{i\}$. For
$\mathcal B\subseteq2^{[n]}$, put
$\mathcal A[\mathcal B]=\bigcup_{B\in\mathcal B}\mathcal A[B]$.
In particular, the members of $\mathcal F$ meeting $X$ form the
family $\mathcal F[\binom X1]=\mathcal F\setminus\mathcal F(\overline X)$.

For background on shadows and shifting, see Frankl's
survey~\cite{FranklShifting} and the survey by Frankl and
Tokushige~\cite[Section~2]{FT}. For $\mathcal A\subseteq\binom{[n]}a$
and $1\leq j<a$, the
$j$th shadow $\partial^j\mathcal A$ consists of the $(a-j)$-sets
contained in some member of $\mathcal A$. We write
$\partial\mathcal A=\partial^1\mathcal A$ for the immediate shadow.

We write
$A=(a_1,\ldots,a_k)$ for the $k$-set $\{a_1,\ldots,a_k\}$ when
$a_1<\cdots<a_k$. For two such sets $A$ and $B=(b_1,\ldots,b_k)$,
we write $A\prec B$ if $a_i\leq b_i$ for every $i\in[k]$.
A family $\mathcal F$ is \emph{shifted} if $A\prec B$ and
$B\in\mathcal F$ imply $A\in\mathcal F$. For $1\leq i<j\leq n$,
let $(i\,j)$ be the transposition of $i$ and $j$. Set
$S_{i,j}(A)=(i\,j)A$ if $j\in A$
and $i\notin A$, and set $S_{i,j}(A)=A$ otherwise. Put
\[
 S_{i,j}(\mathcal F)
 =\{S_{i,j}(A):A\in\mathcal F\}
   \cup\{A\in\mathcal F:S_{i,j}(A)\in\mathcal F\}.
\]
A family is shifted precisely when it is invariant under all these
shifts. Indeed, $S_{i,j}(B)\prec B$ for every $B$. Conversely, if
$A\prec B$, we can obtain $A$ from $B$ by replacing $b_i$ by $a_i$
whenever $a_i<b_i$, in increasing order of $i$.

We shall also use shifting to find the clique and the cover family
having the largest intersections with a shifted family.

\begin{lemma}\label{lem:shifts}
Let $n\geq rk$ and $\mathcal F\subseteq\binom{[n]}k$.
\begin{itemize}
\item[\rm(i)] If $\mathcal F$ is shifted, then for every
$Q\in\binom{[n]}{rk-1}$ and $X\in\binom{[n]}{r-1}$ we have
\[
 |\mathcal F\setminus\mathcal C_{[rk-1]}|
 \leq |\mathcal F\setminus\mathcal C_Q|
 \quad\text{and}\quad
 |\mathcal F\setminus\mathcal S_{[r-1]}|
 \leq |\mathcal F\setminus\mathcal S_X|.
\]
\item[\rm(ii)] For $1\leq i<j\leq n$, we have
$|S_{i,j}(\mathcal F)|=|\mathcal F|$ and
$\nu(S_{i,j}(\mathcal F))\leq\nu(\mathcal F)$.
Moreover, a finite sequence of shifts transforms $\mathcal F$
into a shifted family.
\end{itemize}
\end{lemma}

\begin{proof}
	\textup{(i)} It suffices to maximize $|\mathcal F\cap\mathcal C_Q|$
	and $|\mathcal F\cap\mathcal S_X|$, respectively. Suppose that
	we replace a point $j$ of $Q$ or $X$ by a smaller point $i$
	outside the corresponding set. In either case, every member
	lost from the intersection contains $j$ but not $i$. By
	shiftedness, its image under $(i\,j)$ belongs to $\mathcal F$
	and is a member gained in the exchange. Since these images
	are distinct, the size of the intersection cannot decrease.
	Repeating this operation until $Q=[rk-1]$ or $X=[r-1]$
	gives the desired inequalities.
	
	\textup{(ii)} It is well known that $\mathcal F$ can be
	transformed into a shifted family by a finite sequence of
	shifts (see Frankl~\cite[Section~2]{FranklClique}).
	
	The shift $S_{i,j}$ replaces precisely those members $A$
	for which $S_{i,j}(A)\notin\mathcal F$ by their distinct images
	under $(i\,j)$. Thus $|S_{i,j}(\mathcal F)|=|\mathcal F|$.
	Take a matching in $S_{i,j}(\mathcal F)$. Since every new member
	contains $i$, the matching uses at most one new member. If it
	uses none, we are done. Otherwise, replace the new member $F$
	by $(i\,j)F\in\mathcal F$. If another member $G$ of the matching
	contains $j$, then $i\notin G$ and $G$ was retained only because
	$(i\,j)G\in\mathcal F$. In this case we also replace $G$ by
	$(i\,j)G$. This gives a matching of the same size in $\mathcal F$,
	as required.
\end{proof}

\subsection{Reduction to \texorpdfstring{$n_0$ and $n_0+1$}{n0 and n0+1}}\label{sub:induction}

Let $r\geq3$ and $k\geq2$. At $n=rk$ a clique has density
$1-1/r$. The density of a cover family is at most
$(r-1)k/n=1-1/r$, by counting the sets through each point
of the cover. As $n$ increases, the size of a clique stays
fixed and that of a cover family increases strictly. Thus
there is a largest integer $n_0=n_0(r,k)$ for which
\[
 \binom{rk-1}k\geq\binom{n_0}k-\binom{n_0-r+1}k.
\]
We shall prove the following proposition in Section~\ref{sub:transfer}.

\begin{proposition}\label{prop:crossing}
Let $r$ be sufficiently large, $k\geq2$ and $n\in\{n_0,n_0+1\}$.
If $\mathcal F\subseteq\binom{[n]}k$ is shifted and
$\nu(\mathcal F)<r$, then $\rho\leq\max\{\rho_1,\rho_2\}$, with
equality only if $\mathcal F=\mathcal C_{[rk-1]}$ or
$\mathcal F=\mathcal S_{[r-1]}$.
\end{proposition}

For $n<n_0$ we can add isolated points. To pass from $n-1$
to $n$ on the other side of the crossing, we need the cover
family to be extremal at $n-1$. This is why we include $n_0+1$
in Proposition~\ref{prop:crossing}. For a related reduction
in the $4$-uniform case, see Hou, Hu and
Liu~\cite[Lemma~2.3]{HHL}. We first record how to recover
the equality cases when we undo the shifts.

\begin{lemma}\label{lem:unshift}
Let $r\geq3$, $k\geq2$ and $n\geq rk$. Suppose that
$\mathcal F\subseteq\binom{[n]}k$ has matching number less than $r$.
If $S_{i,j}(\mathcal F)$ is a clique or a cover family, then
$\mathcal F$ is of the same type.
\end{lemma}

\begin{proof}
Suppose $S_{i,j}(\mathcal F)\ne\mathcal F$ and that
$S_{i,j}(\mathcal F)=\mathcal C_Q$ or $\mathcal S_X$.
In each pair of sets interchanged by $(i\,j)$ the shift preserves
the number of members. Since the shift changes $\mathcal F$, some
pair has just one member after shifting, namely the set through
$i$. This is possible only if $i\in Q$, $j\notin Q$ in the clique
case and $i\in X$, $j\notin X$ in the cover case.
Put $V=Q\setminus\{i\}$ in the first case and
$V=[n]\setminus(X\cup\{j\})$ in the second.
For each $B\in\binom V{k-1}$, exactly one of $B\cup\{i\}$ and
$B\cup\{j\}$ belongs to $\mathcal F$. Color $B$ by the corresponding
point. These are exactly the pairs with one member after shifting.
Every other set has unchanged membership.

Two disjoint sets of different colors would give two disjoint
members of $\mathcal F$. In the clique case we could partition
the $(r-2)k$ remaining points of $V$ into $r-2$ further members.
In the cover case there would still be
$n-r-2(k-1)\geq(r-2)(k-1)$ points of $V$ available. We could
choose $r-2$ disjoint $(k-1)$-sets on these points and extend them
by distinct points of $X\setminus\{i\}$. In both cases the further
sets contain neither $i$ nor $j$, so they already belong to
$\mathcal F$. This contradicts $\nu(\mathcal F)<r$.
Thus disjoint sets have the same color.
Since $|V|\geq2(k-1)+1$, any two $(k-1)$-sets differing in one
point have a common disjoint $(k-1)$-set in $V$. Changing one
point at a time shows that the coloring is constant. Hence
$\mathcal F$ is the shifted family or its image under $(i\,j)$.
\end{proof}

\pdfbookmark[3]{Proof of Theorem \ref{thm:main} assuming Proposition \ref{prop:crossing}}{initialReduction}
\begin{proof}[Proof of Theorem~\ref{thm:main} assuming Proposition~\ref{prop:crossing}]
For $k=1$ both constructions consist of $r-1$ singletons.
Suppose that $k\geq2$ and $r=s+1$ is sufficiently large for
Proposition~\ref{prop:crossing}. By Lemma~\ref{lem:shifts}\,\textup{(ii)}
we may shift $\mathcal F$ without changing its size or increasing
its matching number. If the resulting family is a clique or a
cover family, Lemma~\ref{lem:unshift} applied to one shift at a
time shows that $\mathcal F$ is of the same type. Thus we may
assume throughout the proof that $\mathcal F$ is shifted.

Proposition~\ref{prop:crossing} gives the assertion for $n_0$
and $n_0+1$. For $rk\leq n<n_0$, we adjoin $n_0-n$ isolated
points after $n$. The resulting family is still shifted and
has size at most $\binom{rk-1}k$. Equality is possible only
for a clique, since every point of $[n_0]$ lies in a member
of any cover family on $[n_0]$.

For $n>n_0+1$ we proceed by induction on $n$, starting at
$n_0+1$. As the cover family is strictly larger than the clique
at $n-1$, the induction hypothesis applied to
$\mathcal F(\overline n)$ gives
$|\mathcal D|\geq\binom{n-r}k$, where
$\mathcal D=\binom{[n-1]}k\setminus\mathcal F(\overline n)$.
If $B\in\mathcal F(n)$, then every extension of $B$ to a
$k$-set in $[n-1]$ belongs to $\mathcal F$ by shiftedness.
Hence $\partial\mathcal D$ is disjoint from $\mathcal F(n)$.
By the Kruskal--Katona theorem,
\[
 \binom nk-|\mathcal F|
 \geq|\mathcal D|+|\partial\mathcal D|
 \geq\binom{n-r}k+\binom{n-r}{k-1}
 =\binom{n-r+1}k.
\]
Equality implies $|\mathcal D|=\binom{n-r}k$. By induction
$\mathcal F(\overline n)$ consists of all $k$-sets in $[n-1]$
meeting a fixed $(r-1)$-set $X$. Then
$\partial\mathcal D=\binom{[n-1]\setminus X}{k-1}$, so every
member of $\mathcal F(n)$ also meets $X$. Thus
$\mathcal F\subseteq\mathcal S_X$, and equality of sizes
gives $\mathcal F=\mathcal S_X$.
\end{proof}

\subsection{The Johnson scheme}

Algebraic methods based on the Johnson scheme are classical tools
in extremal set theory. We refer the reader to the papers of
Lov\'asz~\cite{Lovasz} and Wilson~\cite{Wilson} and the monograph
of Godsil and Meagher~\cite{GM}.

For $0\leq a,b\leq m$,
the \emph{inclusion matrix} $W_{ab}$ and the \emph{disjointness matrix}
$\overline W_{ab}$ are zero-one matrices whose rows and columns are
indexed by $\binom{[m]}a$ and $\binom{[m]}b$, respectively. The
$(A,B)$-entry of $W_{ab}$ is one if and only if $A\subseteq B$, and
that of $\overline W_{ab}$ is one if and only if $A\cap B=\varnothing$.
Write $\chi_{\mathcal A}$ for the indicator vector of a family
$\mathcal A$ and $\mathbf 1_a$ for the all-one vector indexed by
the $a$-sets. For $\mathcal A\subseteq\binom{[m]}a$ and
$\mathcal B\subseteq\binom{[m]}b$, the numbers of ordered disjoint
pairs and ordered containment pairs in $\mathcal A\times\mathcal B$
are given by
\[
 D(\mathcal A,\mathcal B)
 =\chi_{\mathcal A}^{\mathsf T}\overline W_{ab}\chi_{\mathcal B}
 \quad\text{and}\quad
 I(\mathcal A,\mathcal B)
 =\chi_{\mathcal A}^{\mathsf T}W_{ab}\chi_{\mathcal B},
\]
respectively. We use the Euclidean inner product and norm.

For $0\leq j\leq a\leq m/2$, put $U_j^{(a)}=\operatorname{row}(W_{ja})$,
identifying each row with its transpose. Set $U_{-1}^{(a)}=\{0\}$ and
$V_j^{(a)}=U_j^{(a)}\cap(U_{j-1}^{(a)})^\perp$.
The identity $W_{j-1,j}W_{ja}=(a-j+1)W_{j-1,a}$ gives
$U_{j-1}^{(a)}\subseteq U_j^{(a)}$ for $1\leq j\leq a$. Since
$W_{aa}$ is the identity matrix, the spaces $V_0^{(a)},\ldots,V_a^{(a)}$
give an orthogonal decomposition of $\mathbb R^{\binom ma}$, with
$V_0^{(a)}=\langle\mathbf 1_a\rangle$.

For $\mathcal H\subseteq\binom{[m]}a$ of density $\rho$, write
$\chi_{\mathcal H}=\alpha_0+\cdots+\alpha_a$, where
$\alpha_j\in V_j^{(a)}$. Put
$\omega_j(\mathcal H)=\|\alpha_j\|^2/\binom ma$.
Since $\alpha_0=\rho\mathbf 1_a$ and $\|\chi_{\mathcal H}\|^2=|\mathcal H|$,
orthogonality gives $\sum_{j=1}^a\omega_j(\mathcal H)=\rho(1-\rho)$.

For a $b$-set $B$, the $B$-entry of $\overline W_{ba}\chi_{\mathcal H}$
is $|\mathcal H(\overline B)|$. To estimate the variance of
$\rho(\mathcal H(\overline B))$ for a uniform $B$ in
Sections~\ref{sec:shift} and~\ref{sec:nonshift}, we shall compute
the contribution of each $V_j^{(a)}$ separately.

\begin{lemma}\label{lem:johnson}
Let $0\leq a,b\leq m/2$ and $0\leq j\leq a$.
\begin{itemize}
\item[\rm(i)] We have
\[
 \overline W_{ba}W_{ja}^{\mathsf T}
 =\binom{m-b-j}{a-j}\overline W_{bj}
 =\binom{m-b-j}{a-j}\sum_{i=0}^{j}(-1)^iW_{ib}^{\mathsf T}W_{ij}.
\]
The matrix $\overline W_{ba}$ maps $V_j^{(a)}$ into $V_j^{(b)}$
if $j\leq b$ and vanishes on $V_j^{(a)}$ otherwise. For $b=a$
its eigenvalue on $V_j^{(a)}$ is $(-1)^j\binom{m-a-j}{a-j}$.
\item[\rm(ii)] For $\alpha\in V_j^{(a)}$ and any positive integer
$k$ with $a,b\leq k\leq m/2$, we have
\[
 \frac{\|\overline W_{ba}\alpha\|^2}
      {\binom mb\binom{m-b}a^2}
 =\frac{\binom aj\binom bj}{\binom{m-a}j\binom{m-b}j}
  \frac{\|\alpha\|^2}{\binom ma}
 \leq\left(\frac{k}{m-k}\right)^{2j}
  \frac{\|\alpha\|^2}{\binom ma}.
\]
\end{itemize}
\end{lemma}

\begin{proof}
\textup{(i)} For a $b$-set $B$ and a $j$-set $J$, the $(B,J)$-entry
of $\overline W_{ba}W_{ja}^{\mathsf T}$ counts the $a$-sets
containing $J$ and disjoint from $B$. This gives the first equality.
The second follows by inclusion-exclusion, since the $(B,J)$-entry
of $W_{ib}^{\mathsf T}W_{ij}$ is $\binom{|B\cap J|}i$.

Thus $\overline W_{ba}$ maps $U_j^{(a)}$ into $U_j^{(b)}$ for
$j\leq b$. Its transpose maps $U_{j-1}^{(b)}$ into $U_{j-1}^{(a)}$,
so $\overline W_{ba}$ maps $V_j^{(a)}$ into $V_j^{(b)}$. If $j>b$,
the image of the transpose lies in $U_b^{(a)}\subseteq U_{j-1}^{(a)}$,
so $\overline W_{ba}$ vanishes on $V_j^{(a)}$.
For $b=a$ write $\alpha=W_{ja}^{\mathsf T}y\in V_j^{(a)}$.
The term with $i=j$ gives $(-1)^j\binom{m-a-j}{a-j}\alpha$,
and all other terms lie in $U_{j-1}^{(a)}$. Since
$\overline W_{aa}\alpha\in V_j^{(a)}$, this proves the eigenvalue
formula.

\textup{(ii)} If $j>b$, the equality follows from \textup{(i)} and
$\binom bj=0$. Suppose that $j\leq b$ and write
$\alpha=W_{ja}^{\mathsf T}y$. By \textup{(i)}, the term with
$i=j$ in the expansion of $\overline W_{ba}\alpha$ is
$(-1)^j\binom{m-b-j}{a-j}W_{jb}^{\mathsf T}y$. All other terms
belong to $U_{j-1}^{(b)}$, which $\overline W_{ab}$ maps into
$U_{j-1}^{(a)}$. Applying \textup{(i)} to
$\overline W_{ab}W_{jb}^{\mathsf T}y$ with $a$ and $b$
interchanged, we obtain
\[
 \overline W_{ab}\overline W_{ba}\alpha
 -\binom{m-b-j}{a-j}\binom{m-a-j}{b-j}\alpha
 \in U_{j-1}^{(a)}.
\]
By \textup{(i)}, $\overline W_{ba}$ maps $V_j^{(a)}$ into
$V_j^{(b)}$ and $\overline W_{ab}$ maps $V_j^{(b)}$ into
$V_j^{(a)}$. Thus the difference also belongs to $V_j^{(a)}$
and hence is zero by orthogonality.
Taking the inner product with $\alpha$ and using
$\binom mb\binom{m-b}a=\binom ma\binom{m-a}b$, we obtain
\[
 \frac{\|\overline W_{ba}\alpha\|^2}{\binom mb\binom{m-b}a^2}
 =\frac{\binom{m-b-j}{a-j}}{\binom{m-b}a}
  \frac{\binom{m-a-j}{b-j}}{\binom{m-a}b}
  \frac{\|\alpha\|^2}{\binom ma}.
\]
The first ratio on the right is $\binom aj/\binom{m-b}j$
and the second is $\binom bj/\binom{m-a}j$. Each is at most
$(k/(m-k))^j$ by comparing the factors.
\end{proof}

We shall compare sums of point degrees in Section~\ref{sec:pair}.
For $1\leq a\leq m/2$, denote by $\Pi_a$ the orthogonal projection
onto $U_1^{(a)}=V_0^{(a)}\oplus V_1^{(a)}$. As $\mathbf 1_a$
and every row of $W_{1a}$ belong to this space, the projection
of $\chi_{\mathcal H}$ determines the density of $\mathcal H$
and the degree of each point.

\begin{lemma}\label{lem:point-projection}
Let $1\leq a\leq m/2$. For a vector $L$ on $\binom{[m]}a$, put
$w(L)=W_{1a}(L-\overline L\mathbf 1_a)/\binom{m-2}{a-1}$.
\begin{itemize}
\item[\rm(i)] The entries of $w(L)$ sum to zero. Moreover,
\[
 \Pi_aL=\overline L\mathbf 1_a+W_{1a}^{\mathsf T}w(L)
 \quad\text{and}\quad
 \|\Pi_aL\|^2=\binom ma\overline L^2+\binom{m-2}{a-1}\|w(L)\|^2.
\]
\item[\rm(ii)] For every $J\subseteq[m]$ we have
\[
 \chi_{\binom J1}^{\mathsf T}W_{1a}L
 =\binom{m-1}{a-1}|J|\overline L+\binom{m-2}{a-1}\sum_{i\in J}w_i(L).
\]
\end{itemize}
\end{lemma}

\begin{proof}
Each column of $W_{1a}$ has sum $a$, so the entries of $w(L)$
sum to zero. The diagonal and off-diagonal entries of
$W_{1a}W_{1a}^{\mathsf T}$ differ by $\binom{m-2}{a-1}$. Hence
$W_{1a}W_{1a}^{\mathsf T}w(L)=\binom{m-2}{a-1}w(L)$, and
$L-\overline L\mathbf 1_a-W_{1a}^{\mathsf T}w(L)$ is orthogonal
to every row of $W_{1a}$. This gives the formula for $\Pi_a L$.
Its two summands are orthogonal, and
$\|W_{1a}^{\mathsf T}w(L)\|^2=\binom{m-2}{a-1}\|w(L)\|^2$,
proving \textup{(i)}. Summing the entries of $W_{1a}L$ over
$i\in J$ gives \textup{(ii)} by the definition of $w(L)$.
\end{proof}

\subsection{A cap-move inequality}

We extend the cap-move inequality in~\cite[Lemma~7.1]{MMS} from
weighted Bernoulli sums to sums $S=\sum_{i=1}^N X_i$ of independent
nonnegative random variables. When the $X_i$ have finite support,
we adapt the argument of Chi, Sun and Wang~\cite[Lemma~2.11]{CSW}
to choose $i$ and $u$ in the cap move $X_i\mapsto\min\{X_i,u\}$
(Claim~\ref{cl:cap-step}).

In Section~\ref{sec:local} we need the bound in \textup{(i)} in terms
of the conditional mean of $\lambda-S$ given $S<\lambda$. For
the fractional cover argument in Section~\ref{sec:pair}, the bound
in \textup{(ii)} suffices. The latter also follows by scaling
from Ling~\cite[Corollary~1.3]{Ling}.

\begin{lemma}\label{lem:cap}
Let $X_1,\ldots,X_N$ be independent nonnegative random variables.
Put $S=\sum_{i=1}^N X_i$ and let $M>0$ satisfy $\E X_i\leq M$ for
all $i$.
\begin{itemize}
\item[\rm(i)] Suppose $\lambda>0$ and $\prob(S<\lambda)>0$. Put
$r_0=\E[\lambda-S\mid S<\lambda]$ and
$j=\lfloor(\E S-\lambda+r_0)/M\rfloor$. If $M<r_0$, then
\[
 \prob(S<\lambda)\geq
 \left(1-\frac{M}{r_0}\right)^j
 \frac{\lambda-\E S+jM}{r_0}
 \geq\left(1-\frac{M}{r_0}\right)^{(\E S-\lambda+r_0)/M}.
\]
\item[\rm(ii)] For every $t>0$ we have
\[
 \prob(S<\E S+t)\geq\min\left\{\frac{t}{t+M},e^{-1}\right\}.
\]
\end{itemize}
\end{lemma}

\begin{proof}
\textup{(i)} Suppose first that each $X_i$ has finite support.
Write $A=\{S<\lambda\}$ and $m=\E[S\mid A]$. If all the summands
are constant, then $\prob(A)=1$ and $j=0$, so equality holds.
Otherwise we successively reduce their supports without increasing
the conditional mean of the sum below $\lambda$.

\begin{claim}\label{cl:cap-step}
If some $X_i$ is nonconstant, we can choose such an $i$ and a
value $u$ in its support below its maximum so that the sum
$S'=S-X_i+\min\{X_i,u\}$ satisfies $\E[S'\mid S'<\lambda]\leq m$.
\end{claim}

\begin{proof}[Proof of Claim~\ref{cl:cap-step}]
If $\operatorname{Var}(S\mid A)>0$, choose $i$ with
$\operatorname{Cov}(S,X_i\mid A)>0$. This is possible since
$\sum_i\operatorname{Cov}(S,X_i\mid A)=\operatorname{Var}(S\mid A)$.
Otherwise take any nonconstant $X_i$. Let $u_1<\cdots<u_l$
be the values of $X_i$. Put
$b_h=\E[(S-m)\mathbf 1_{\{X_i=u_h\}}\mid A]$ and
$B_h=\sum_{v=1}^h b_v$. Since $B_0=B_l=0$, summation by parts gives
\[
 \operatorname{Cov}(S,X_i\mid A)=\sum_{h=1}^l u_h b_h
 =-\sum_{h=1}^{l-1}(u_{h+1}-u_h)B_h .
\]
If the covariance is positive, the minimum of the $B_h$ is
negative. At an index $h$ attaining it we have $1\leq h<l$
and $b_h=B_h-B_{h-1}\leq0$. If $\operatorname{Var}(S\mid A)=0$,
we take $h=1$, since $S=m$ on $A$ and hence $b_1=B_1=0$.

In either case set $u=u_h$ and $S'=S-X_i+\min\{X_i,u\}$.
On $X_i\leq u$ the sum is unchanged. On $X_i>u$ the conditional
law of $S'$ is that of $S$ given $X_i=u$, by independence. Thus
\[
 \frac{\E[(S'-m)\mathbf 1_{\{S'<\lambda\}}]}{\prob(A)}
 =B_h+\frac{\prob(X_i>u)}{\prob(X_i=u)}b_h\leq0 .
\]
As $\prob(S'<\lambda)\geq\prob(A)>0$, this proves the claim.
\end{proof}

Each cap preserves independence and removes at least one point
from the support of a summand. Thus by Claim~\ref{cl:cap-step}
we can continue until all the summands are constant.
Let $S_t$ be the sum after $t$ steps, with $S_0=S$. Write
$c_t=\prob(S_t<\lambda)$ and $r_t=\E[\lambda-S_t\mid S_t<\lambda]$.
Since $S_t\leq S_{t-1}$, the $c_t$ are nondecreasing. Our
choice of the cap ensures that the $r_t$ are also nondecreasing.
As in~\cite[proof of Lemma~7.1]{MMS}, let
$g_t=\E S_t-\E[S_t\mid S_t<\lambda]=\E S_t-\lambda+r_t$.
Put $z_t=g_{t-1}-g_t$. To bound $c_0$ we shall show that
$0\leq z_t\leq M$ and $c_{t-1}/c_t\geq1-z_t/r_0$ at each step.

At step $t$ let $X$ be the variable being capped and $u$ the cap.
The shortfall increases by at most $(X-u)_+$, and an increase
requires $S_{t-1}-X+u<\lambda$. This event is independent of $X$
and implies $S_t<\lambda$. Since $c_tr_t=\E(\lambda-S_t)_+$, we have
\begin{align*}
 0\leq(c_t-c_{t-1})r_{t-1}
 &=\E\big[(\lambda-S_t)_+-(\lambda-S_{t-1})_+\big]-c_t(r_t-r_{t-1})\\
 &\leq\E(X-u)_+\,\prob(S_{t-1}-X+u<\lambda)-c_t(r_t-r_{t-1})\\
 &\leq c_t\big(\E(S_{t-1}-S_t)-(r_t-r_{t-1})\big)=c_tz_t.
\end{align*}
Hence $c_{t-1}/c_t\geq1-z_t/r_{t-1}\geq1-z_t/r_0$.
Also $0\leq z_t\leq\E(X-u)_+\leq M$, since $r_t\geq r_{t-1}$
and earlier caps can only decrease the mean of $X$.

At the last step $c_t=1$ and $g_t=0$, since the sum is constant
and $c_t\geq c_0>0$. Hence $\sum_tz_t=g_0=\E S-\lambda+r_0$.
Write $g_0/M=j+\theta$ with $0\leq\theta<1$. Multiplying the
bounds on $c_{t-1}/c_t$ and applying~\cite[(7.4)]{MMS} with
$v_t=z_t/r_0$ and $Q=M/r_0$ gives
\begin{align*}
 \prob(A)=\prod_t\frac{c_{t-1}}{c_t}
 &\geq\prod_t\left(1-\frac{z_t}{r_0}\right)
 \geq\left(1-\frac M{r_0}\right)^j
       \left(1-\frac{\theta M}{r_0}\right)\\
 &=\left(1-\frac M{r_0}\right)^j\frac{\lambda-\E S+jM}{r_0}
 \geq\left(1-\frac M{r_0}\right)^{j+\theta}.
\end{align*}
The last inequality follows by applying the weighted
arithmetic-geometric mean inequality to $1$ and $1-M/r_0$ with
weights $1-\theta$ and $\theta$.

For general variables we replace $X_i$ by
$2^{-l}\lceil2^l\min\{X_i,l\}\rceil$ and $M$ by $M+2^{-l}$.
The approximations converge almost surely and are bounded by
$X_i+1$, so their means converge. For $l>\lambda$, the new sum is
at least $l$ if any variable is truncated and at least $S$
otherwise. Thus the indicators of the strict events
converge even on $S=\lambda$. By dominated convergence the
probabilities and conditional shortfalls converge as well. For
large $l$ the new conditional shortfall exceeds $M+2^{-l}$.
The middle expression in \textup{(i)} is continuous even when
$g_0/M$ crosses an integer, since the factor $1-\theta M/r_0$
tends to $1-M/r_0$ as $\theta\uparrow1$. Thus the bound passes
to the limit.

\textup{(ii)} Let $\lambda=\E S+t$ and put
$r_0=\E[\lambda-S\mid S<\lambda]$ as in \textup{(i)}. Since
$\lambda>\E S$, we have $\prob(S<\lambda)>0$ and
$r_0\prob(S<\lambda)=\E(\lambda-S)_+\geq t$. If $r_0\leq t+M$,
this gives $\prob(S<\lambda)\geq t/(t+M)$. Otherwise put
$a=(r_0-t)/M>1$ and $b=t/M>0$. By \textup{(i)} and the numerical
inequality in the proof of~\cite[Lemma~7.2(ii)]{MMS},
\[
 \prob(S<\lambda)\geq\left(1-\frac1{a+b}\right)^a
 \geq\min\left\{e^{-1},\frac b{1+b}\right\}
 =\min\left\{e^{-1},\frac t{t+M}\right\}.\qedhere
\]
\end{proof}

\subsection{A fractional cover of almost all members}

We seek a fractional cover of weight less than $r$ for the
members avoiding a short initial segment. The length of this
segment must satisfy two requirements. It must be large enough
that, when we sample $r$ members according to a fractional matching,
we can make them disjoint by shifting despite fluctuations in the
number of points of each initial segment counted with multiplicity.
It must also be small enough that the proportion of $j$-sets
meeting the reserved segment tends to zero uniformly in $j$.
We show that this is possible for $j\leq r^{1/8}$.

\begin{lemma}\label{lem:round}
Let $r$ be sufficiently large, $2\leq j\leq r^{1/8}$,
$0\leq d\leq r$ and $N=rj+d$. Suppose that
$\mathcal F\subseteq\binom{[N]}j$ is shifted and $\nu(\mathcal F)<r$.
There exist weights $1\geq w_1\geq\cdots\geq w_N\geq0$ of sum
less than $r$ such that $\sum_{i\in F}w_i\geq1$ for all but
$o\bigl(\binom Nj\bigr)$ members $F$ of $\mathcal F$.

Let $U_1,\ldots,U_j$ be independent and uniform on $(0,1)$ and
put $Y_i=\lceil NU_i\rceil$. For the events
\[
 A=\{\{Y_1,\ldots,Y_j\}\in\mathcal F\}
 \qquad\text{and}\qquad E=\left\{\sum_{i=1}^j w_{Y_i}\geq1\right\}
\]
we have $\prob(A)=\rho+o(1)$ and
$\prob(A\setminus E)=o(1)$. The error terms tend to zero as
$r\to\infty$, uniformly in $j$, $d$ and $\mathcal F$.
\end{lemma}

\begin{proof}
Put $B=\lceil r^{2/3}\rceil$ and $\mathcal G=\mathcal F(\overline{[B]})$.
To obtain the weights, we first find a fractional cover of
$\mathcal G$.

\begin{claim}\label{cl:round-matching}
The fractional matching number of $\mathcal G$ is less than $r$.
\end{claim}

\begin{proof}[Proof of Claim~\ref{cl:round-matching}]
Suppose otherwise. By scaling the weights of a fractional
matching, we obtain nonnegative numbers $x_G$, $G\in\mathcal G$,
such that $\sum_{G\in\mathcal G}x_G=r$ and
$\sum_{G\in\mathcal G[i]}x_G\leq1$ for every $i\in[N]$.

We choose $G_1,\ldots,G_r$ independently, taking $G$ with probability
$x_G/r$ at each choice. To obtain disjoint members by shifting, it
suffices that the $r$ sets together use at most $i$ points of $[i]$,
counted with multiplicity, for every $i\in[N]$. This holds for
$i\leq B$ by the choice of $\mathcal G$. For $i>B$ we have
$\E\sum_{a=1}^r|G_a\cap[i]|=\sum_{h=B+1}^i\sum_{G\in\mathcal G[h]}x_G
\leq i-B$. Since the summands $|G_a\cap[i]|$ lie in $[0,j]$,
Hoeffding's inequality gives
\[
 \sum_{i=B+1}^N \prob\left(\sum_{a=1}^r|G_a\cap[i]|>i\right)
 \leq N\exp\left(-\frac{2B^2}{rj^2}\right)
 \leq (j+1)r\exp(-2r^{1/12})=o(1).
\]
Here $B^2/(rj^2)\geq r^{4/3-1-1/4}=r^{1/12}$.

By the union bound we may choose $G_1,\ldots,G_r$ satisfying
$\sum_{a=1}^r|G_a\cap[i]|\leq i$ for every $i\in[N]$.
We list the $rj$ elements of the chosen sets in nondecreasing order, counting each
occurrence separately and breaking ties arbitrarily. If the $h$th
entry is $i$, then there are at least $h$ occurrences in $[i]$,
so $h\leq i$. We replace this occurrence by $h$ in the set from
which it came. If $A$ is replaced by $A'$, then $A'\prec A$,
so $A'\in\mathcal F$ by shiftedness. As every
point of $[rj]$ has been used exactly once, this gives a matching
of size $r$, a contradiction.
\end{proof}

By Claim~\ref{cl:round-matching} and linear programming duality
there are nonnegative weights on $[N]$ of sum less than $r$ such
that every member of $\mathcal G$ has weight at least one.
We call a set \emph{covered} if its weight is at least one.
We may reduce each weight greater than one to one
without changing which sets are covered. We now sort the weights
in nonincreasing order. Suppose we interchange the weights of
$a<b$ with the larger weight at $b$. If $F\in\mathcal F$ ceases
to be covered, then $b\in F$ and $a\notin F$. By shiftedness
$(a\,b)F\in\mathcal F$. The interchange swaps the weights of these
two sets, so $(a\,b)F$ is newly covered. This map is injective, and
hence sorting cannot decrease the number of covered members.

Let $w_1,\ldots,w_N$ be the sorted weights. Before sorting, every
uncovered member of $\mathcal F$ met $[B]$. Hence the proportion
of all $j$-sets that are uncovered members of $\mathcal F$ after
sorting is at most
\[
 \frac{\binom Nj-\binom{N-B}j}{\binom Nj}
 \leq\frac{jB}N\leq\frac Br=o(1).
\]

The probability that two of the $Y_i$ coincide is at most
$\binom j2/N=o(1)$. Conditional on the $Y_i$ being distinct,
they form a uniform $j$-set on $[N]$. Since $A$ requires
distinctness and $A\setminus E$ requires an uncovered member of
$\mathcal F$, we have $\prob(A)=\rho+o(1)$ and
$\prob(A\setminus E)\leq jB/N=o(1)$.
\end{proof}

\section{Reducing the uniformity by random pairing}\label{sec:pair}

For a shifted family $\mathcal F$ of $k$-sets on $rk+d$ points,
we shall construct a shifted family $\mathcal H$ of $j$-sets on
$rj+d$ points, where $j\leq r^{1/8}$. We use this construction twice.
For the density bound in Section~\ref{sub:weak} we need only
$\nu(\mathcal H)<r$ and $\rho(\mathcal H)=\rho(\mathcal F)+o(1)$.
In Section~\ref{sec:main} we shall also recover a clique or a cover
family approximating $\mathcal F$ from one approximating $\mathcal H$.

\subsection{The construction of the reduced family}\label{sub:iteration}

We first state the result for one pairing. Recall that
$I(\binom Y1,\mathcal G)=\sum_{h\in Y}|\mathcal G[h]|$.
The points of $Y$ will be chosen only when we reverse the pairing.

\begin{lemma}\label{lem:pair}
Let $r$ and $k$ be sufficiently large, $0\leq d\leq r$,
$n=rk+d$, $\ell=\lceil k/2\rceil$ and $m=r\ell+d$.
If $\mathcal F\subseteq\binom{[n]}k$ is shifted and $\nu(\mathcal F)<r$,
then there exist a family $\mathcal G\subseteq\binom{[m]}\ell$
and an injection $\sigma:[m]\to[n]$ with the following properties.
\begin{itemize}
\item[\rm(i)] $\nu(\mathcal G)<r$ and
$\rho(\mathcal G)=\rho(\mathcal F)+O(k^{-1/5})$.
\item[\rm(ii)] For every $Y\subseteq[m]$ with $|Y|\leq2r$,
\[
 \frac{I(\binom Y1,\mathcal G)}{\binom m\ell}
 =\frac{I(\binom{\sigma(Y)}1,\mathcal F)}{\binom nk}+O(k^{-1/5}).
\]
\end{itemize}
The density estimate and \textup{(ii)} also hold for the complements
of $\mathcal G$ and $\mathcal F$ with the same $\sigma$.
The implied constants are absolute.
\end{lemma}

We prove Lemma~\ref{lem:pair} in Section~\ref{sub:onepair}.
The family $\mathcal G$ in the lemma need not be shifted. Thus
we alternate pairing with shifting, keeping $r$ and $d$ fixed.

\begin{lemma}\label{lem:iterate}
Let $r$ be sufficiently large, $k\geq2$ and $0\leq d\leq r$.
Let $\mathcal F\subseteq\binom{[rk+d]}k$ be shifted with $\nu(\mathcal F)<r$.
By successive applications of Lemmas~\ref{lem:pair} and~\ref{lem:shifts}
we obtain a shifted family $\mathcal H\subseteq\binom{[rj+d]}j$
with the following properties.
\begin{itemize}
\item[\rm(i)] $2\leq j\leq\min\{k,r^{1/8}\}$. If $k\leq r^{1/8}$,
then $j=k$ and $\mathcal H=\mathcal F$. Otherwise $j>r^{1/8}/2$.
\item[\rm(ii)] $\nu(\mathcal H)<r$.
\item[\rm(iii)] $\rho(\mathcal H)=\rho(\mathcal F)+O(r^{-1/40})$.
\end{itemize}
The matching number bound and the density estimate hold for every
intermediate family, with an absolute implied constant.
\end{lemma}

\begin{proof}
Start with $i=k$ and $\mathcal A=\mathcal F$. At the beginning
of each round, $\mathcal A\subseteq\binom{[ri+d]}i$ is shifted
and $\nu(\mathcal A)<r$. If $i\leq r^{1/8}$, stop and put
$j=i$ and $\mathcal H=\mathcal A$. Otherwise perform the following
two steps.

\smallskip
\noindent\emph{Step A. Random pairing.}
Put $\ell=\lceil i/2\rceil$ and $m=r\ell+d$. Apply Lemma~\ref{lem:pair}
to $\mathcal A$ with $i$ in place of $k$. Keep both the resulting
family $\mathcal G\subseteq\binom{[m]}\ell$ and the injection
$\sigma:[m]\to[ri+d]$.

\smallskip
\noindent\emph{Step B. Shifting.}
Apply Lemma~\ref{lem:shifts}\,\textup{(ii)} to $\mathcal G$,
recording the shifts in order. Replace $\mathcal A$ by the resulting
shifted family and $i$ by $\ell$, and repeat the procedure.

The uniformity decreases strictly in every round. If we perform
at least one pairing, the last one starts with $i>r^{1/8}$, so
$j=\lceil i/2\rceil>r^{1/8}/2$. This proves \textup{(i)}.
Both steps preserve the bound on the matching number, proving
\textup{(ii)}. Only Step A can change the density, by $O(i^{-1/5})$.
Since $i/\lceil i/2\rceil\geq3/2$ for $i\geq3$, reading the
rounds in reverse order gives a total error of at most
\[
 O(j^{-1/5})\sum_{h\geq0}(2/3)^{h/5}=O(r^{-1/40})
\]
whenever there is a pairing. The same bound applies if we stop
at any intermediate family.
\end{proof}

\subsection{A density bound uniform in the set size}\label{sub:weak}

In Sections~\ref{sec:shift} and~\ref{sec:nonshift} we shall use
the following bound on the remaining family after choosing
some members of a matching. For this purpose the cap-move
inequality suffices.

\begin{lemma}\label{lem:weak}
Let $\rho_{\max}(r,k,d)$ be the maximum density of a family of
$k$-sets on $rk+d$ points with matching number less than $r$.
\begin{itemize}
\item[\rm(i)] As $r\to\infty$, uniformly for $k\geq1$ and $0\leq d\leq r$,
\[
 \rho_{\max}(r,k,d)\leq \max\left\{\frac1{1+d/r},1-e^{-1}\right\}+o(1).
\]
\item[\rm(ii)] For all sufficiently large $r$ and all $k\geq1$,
we have $\rho_{\max}(r,k,d)\leq 0.80$ whenever $d\geq 0.39r$.
\end{itemize}
\end{lemma}

\begin{proof}
\textup{(i)} For $k=1$ the maximum density is $(r-1)/(r+d)$.
For $d=0$ the bound is trivial. Suppose $k\geq2$ and $u=d/r>0$.
By Lemma~\ref{lem:shifts}\,\textup{(ii)} there is a shifted family
$\mathcal F$ of maximum size. Take $\mathcal H$ and $j$ as in
Lemma~\ref{lem:iterate} and apply Lemma~\ref{lem:round} with
$N=rj+d$. Let $A$ be the event that the sampled points form a
member of $\mathcal H$ and $E$ the event that their total weight
is at least one. Each sampled weight has mean at most $r/N=1/(j+u)$,
so the mean of the sum is at most $1-u/(j+u)$. Thus
Lemma~\ref{lem:cap}\,\textup{(ii)} with $M=1/(j+u)$ and
$t=u/(j+u)$ gives
\begin{align*}
 \rho_{\max}(r,k,d)
 &=\rho(\mathcal H)+o(1)
  =\prob(A)+o(1)\leq\prob(E)+o(1)\\
 &\leq1-\min\{u/(1+u),e^{-1}\}+o(1)
 =\max\{1/(1+u),1-e^{-1}\}+o(1),
\end{align*}
where we used $\prob(A\setminus E)=o(1)$ in the first line.

\textup{(ii)} For $0.39r\leq d\leq r$ both terms in the maximum
in \textup{(i)} are less than $0.73$. For $d>r$ we restrict the
family to a uniform $(rk+r)$-set.
Every restriction has matching number less than $r$, and the
expected density on this set equals the original density.
Thus $\rho_{\max}(r,k,d)\leq\rho_{\max}(r,k,r)$, as required.
\end{proof}

\subsection{The projection for a uniform pairing}\label{sub:projection}

For the proof of Lemma~\ref{lem:pair} we first consider a uniform
pairing without any exchanges or replacements. Let $\ell\geq2$,
$m\geq2\ell$, $N=2m$ and $q=2\ell$. Choose a partition $\pi$
of $[N]$ into pairs labelled by $[m]$ uniformly at random.
For $U\in\binom{[m]}\ell$ write $\pi(U)$ for the union of
the pairs with labels in $U$.

Let $R_\pi$ be the submatrix of $W_{qq}$ consisting of the rows
indexed by $\pi(U)$ for $U\in\binom{[m]}\ell$, so that
$(R_\pi L)(U)=L(\pi(U))$. Write $\{a_j,b_j\}$ for
the pair indexed by $j$. Summing point weights over $\pi(U)$
amounts to summing the pair weights $w_{a_j}+w_{b_j}$ over $j\in U$.
Hence $R_\pi$ maps $U_1^{(q)}$ into $U_1^{(\ell)}$.
Recall that $\Pi_a$ denotes the orthogonal projection onto
$U_1^{(a)}$. We shall use the following estimate to compare the
point degrees after pairing with those obtained by adding the
two weights in each pair.

\begin{lemma}\label{lem:pairhigh}
Let $r\geq32$, $\ell\geq2$, $0\leq d\leq r$ and $m=r\ell+d$.
Put $N=2m$ and $q=2\ell$. For any vector $L$ on $\binom{[N]}q$
orthogonal to $U_1^{(q)}$, we have
\[
 \E_\pi\|\Pi_\ell R_\pi L\|^2
 \leq O(1/\ell)\frac{\binom m\ell}{\binom Nq}\|L\|^2.
\]
\end{lemma}

\begin{proof}
Put $M=\E_\pi R_\pi^{\mathsf T}\Pi_\ell R_\pi$. Since $\pi$ is
uniform, $M$ commutes with every permutation of $[N]$. Fix
$1\leq i\leq q$. For $B\in\binom{[N]}q$ and $J\in\binom{[N]}i$,
the $(B,J)$-entry of
$MW_{iq}^{\mathsf T}$ depends only on $|B\cap J|$. The functions
$\binom tj$, $0\leq j\leq i$, form a basis for functions on
$\{0,\ldots,i\}$. Since $W_{jq}^{\mathsf T}W_{ji}$ has
$(B,J)$-entry $\binom{|B\cap J|}j$, we obtain
$MW_{iq}^{\mathsf T}=\sum_{j=0}^i c_j W_{jq}^{\mathsf T}W_{ji}$.
Thus $M$ preserves each $U_i^{(q)}$, including the space of
constant vectors by symmetry. Since $M$ is symmetric, it also
preserves $V_i^{(q)}$. For $L\in V_i^{(q)}$, write
$L=W_{iq}^{\mathsf T}u$. The term with $j=i$ gives $c_iL$
and all other terms lie in $U_{i-1}^{(q)}$. Hence
$ML-c_iL\in V_i^{(q)}\cap U_{i-1}^{(q)}=\{0\}$.

Since $\E_\pi\|\Pi_\ell R_\pi L\|^2=\langle L,ML\rangle$,
it suffices to verify the estimate for one nonzero vector in
each $V_i^{(q)}$ with $2\leq i\leq q$. We choose a vector whose
projection after pairing vanishes unless some two of $2i$
specified points are paired together.

Fix $2\leq i\leq q$ and take $2i$ distinct points
$x_1,y_1,\ldots,x_i,y_i$. For $J\subseteq[i]$
put $A_J=\{x_j:j\in J\}\cup\{y_j:j\in[i]\setminus J\}$.
Let $e_A$ be the unit vector at $A$ and take
$L_i=W_{iq}^{\mathsf T}\sum_{J\subseteq[i]}(-1)^{|J|} e_{A_J}$.
If $B$ contains both $x_j$ and $y_j$, the terms with and without
$j$ cancel. Thus $L_i(B)$ is zero unless $B$ contains exactly one of
$x_j,y_j$ for each $j$, in which case $L_i(B)=\pm1$. Such sets exist
since $N-2i\geq q-i$. Each $(i-1)$-set is disjoint from some
$\{x_j,y_j\}$. Interchanging $x_j,y_j$ fixes the corresponding
row of $W_{i-1,q}$ and negates $L_i$, so $L_i\in V_i^{(q)}$.

Write $H=R_\pi L_i$ and let $A$ consist of the indices of the
pairs containing at least one of the $2i$ specified points.
In applying Lemma~\ref{lem:point-projection} on the different ground
sets we write $v(u,a)=\binom{u-2}{a-1}/\binom ua=a(u-a)/(u(u-1))$.

\begin{claim}\label{cl:paircollision}
If $|A|=2i$, then $\Pi_\ell H=0$. For every $\pi$ we have
$\|\Pi_\ell H\|^2\leq O(ir)(16/r)^{i/2}\|H\|^2$.
\end{claim}

\begin{proof}[Proof of Claim~\ref{cl:paircollision}]
If $|A|=2i$, the $i$ pairs of indices corresponding to $x_j,y_j$
are disjoint. Given a row of $W_{1\ell}$, its index belongs to
at most one such pair. Since $i\geq2$, interchanging the indices
in another pair fixes the row and negates $H$. Thus $H$ is
orthogonal to every row of $W_{1\ell}$.
In general, $H(U)\ne0$ implies that the pairs indexed by $U$ contain
exactly $i$ of the specified points. Hence $U$ contains at least
$\lceil i/2\rceil$ indices from $A$. A uniform $\ell$-set contains
any given $\lceil i/2\rceil$ indices with probability at most
$(\ell/m)^{\lceil i/2\rceil}$. By the union bound,
\[
 \rho_\pi:=\rho(\operatorname{supp}H)
 =\frac{\|H\|^2}{\binom m\ell}
 \leq\binom{2i}{\lceil i/2\rceil}(\ell/m)^{\lceil i/2\rceil}
 \leq (16/r)^{i/2}.
\]
All entries of $w(H)$ outside $A$ are equal by symmetry. Since
their sum is $-\sum_{j\in A}w_j(H)$ and $|A|\leq2i\leq m/2$,
Cauchy--Schwarz gives $\|w(H)\|^2\leq2\sum_{j\in A}w_j(H)^2$.
The numerator in the definition of $w_j(H)$ is the difference
between the sum of $H(U)$ over $U$ containing $j$ and $\ell/m$
times the sum over all $U$. Thus its absolute value is at most
$\sum_U|H(U)|=\|H\|^2$, since $H(U)\in\{0,1,-1\}$. Thus $|w_j(H)|\leq\rho_\pi/v(m,\ell)$.
As $|\overline H|\leq\rho_\pi$,
Lemma~\ref{lem:point-projection}\,\textup{(i)} gives
\begin{align*}
 \|\Pi_\ell H\|^2
 &\leq\binom m\ell\left(\rho_\pi^2+
                 2|A|\rho_\pi^2/v(m,\ell)\right)\\
 &\leq\left(1+4i/v(m,\ell)\right)\rho_\pi\|H\|^2
 \leq O(ir)(16/r)^{i/2}\|H\|^2,
\end{align*}
where $v(m,\ell)\geq1/(4r)$.
\end{proof}

We now choose $U$ uniformly on $\binom{[m]}\ell$, independently
of $\pi$. Given $\pi(U)=B$,
the points inside and outside $B$ are paired uniformly within their
respective sets. If $L_i(B)\ne0$, there are exactly $i$ specified
points in each of the two sets. The event $|A|<2i$ requires
two specified points to form a pair. By the union bound, its
conditional probability is at most
$\binom i2(1/(q-1)+1/(N-q-1))=O(i^2/\ell)$.

By Claim~\ref{cl:paircollision} only pairings with $|A|<2i$
contribute. Since $\|H\|^2/\binom m\ell=\prob(H(U)\ne0\mid\pi)$
and $\pi(U)$ is a uniform $q$-set, we obtain
\begin{align*}
 \E_\pi\|\Pi_\ell R_\pi L_i\|^2
 &\leq O(ir)(16/r)^{i/2}\binom m\ell\prob(H(U)\ne0,\ |A|<2i)\\
 &\leq O\big(i^3r(16/r)^{i/2}/\ell\big)
 \frac{\binom m\ell}{\binom Nq}\|L_i\|^2.
\end{align*}
Here $\prob(L_i(\pi(U))\ne0)=\|L_i\|^2/\binom Nq$. This proves
the lemma since $i^3r(16/r)^{i/2}$ is bounded uniformly for
$i\geq2$ and $r\geq32$.
\end{proof}

\subsection{Proof of the pairing lemma}\label{sub:onepair}

We now return to the $k$-uniform family $\mathcal F$ of
Lemma~\ref{lem:pair}. First we construct $\mathcal G$ so that
any matching of size $r$ in $\mathcal G$ would give one in
$\mathcal F$. We then compare the densities and the point
weights, and use the larger of the two absolute weights in
each pair to choose its representative.

\begin{proof}[Proof of Lemma~\ref{lem:pair}]
We add $2m-n$ points to $[n]$ and partition the enlarged set into
$m$ pairs. To obtain a $k$-set in $[n]$ from $\ell$ pairs, we
replace the added points by points near the end of $[n]$ and
delete one point if $k$ is odd. Different sets may receive the
same point. We shall leave enough smaller points unused to
recover a matching in $\mathcal F$ from one in $\mathcal G$
by shiftedness.

Put $N=2m$, $q=2\ell$, $\delta=q-k\in\{0,1\}$ and
$D=[N]\setminus[n]$. Then $|D|=d+r\delta\leq2r$.
Let $T$ consist of the last $t=\lceil rk^{2/5}\rceil$ points of $[n]$,
and put $Z=T\cup D$ and $P=[n]\setminus T$.

For $B\in\binom{[N]}q$, let $h=|B\cap Z|$. If $h>t$ or
$|B\cap P|<\delta$, we reject $B$. Otherwise we delete a uniform
$\delta$-subset of $B\cap P$ and replace the points of $B\cap D$
by a uniform $|B\cap D|$-subset of $T\setminus B$, independently
of the deletion.
Let $F(B)$ be the probability that the resulting $k$-set belongs
to $\mathcal F$, with $F(B)=0$ if $B$ is rejected.

We choose a uniform partition $\pi$ of $[N]$ into pairs indexed by
$[m]$. Since $|P|\geq|Z|$, there are at least as many pairs contained
in $P$ as in $Z$. For each pair in $Z$ we exchange one point with a
point of a distinct pair in $P$, using each pair at most once.
We fix any rule for making these exchanges given $\pi$.
In the resulting partition $\pi'$, every pair meets $P$.
For $U\in\binom{[m]}\ell$, let $\pi'(U)$ be the union of the
pairs indexed by $U$, and use similar notation for $\pi(U)$.
For each $U$ we apply the above procedure to $\pi'(U)$,
independently for different $U$. We put $U$ in $\mathcal G$
if the procedure yields a member of $\mathcal F$.
Conditional on $\pi$, this occurs with probability $F(\pi'(U))$.

We have $\nu(\mathcal G)<r$ for every outcome. Indeed, suppose
that $U_1,\ldots,U_r$ are disjoint members of $\mathcal G$.
The $d$ pairs of $\pi'$ left unused contain at least $d$ points of $P$.
Together with the $r\delta$ deleted points these give at least $|D|$
unused points of $P$. In the $r$ corresponding members of $\mathcal F$,
replace each point introduced in place of a point of $D$ by a distinct
unused point of $P$. There are at most $|D|$ such replacements,
each replacing a point of $T$ by a smaller one. Hence by shiftedness
the resulting $k$-sets belong to $\mathcal F$. The points retained
from the $\pi'(U_j)$ were already distinct, so these $r$ members
are disjoint, a contradiction.

To compare the degree sums we use Lemma~\ref{lem:point-projection}.
Write $f=\chi_{\mathcal F}$ and extend the vector $w(f)$ by zero
on $D$. We first estimate the effect of replacing the points
in $D$ and deleting a point when $k$ is odd.

\begin{claim}\label{cl:pairtv}
We have $\overline F=\rho+O(k^{-1/5})$ and
$w_i(F)=w_i(f)+O(k^{-1/5})$ uniformly for $i\in[N]$.
\end{claim}

\begin{proof}[Proof of Claim~\ref{cl:pairtv}]
Let $B$ and $X$ be uniform on $\binom{[N]}q$ and $\binom{[n]}k$,
respectively. We compare $\E F(B)$ and $\E f(X)$, first without
conditioning and then requiring $i\in B$ and, if $i\in[n]$, also
$i\in X$. In each case we compare the laws of $h=|B\cap Z|$
and $|X\cap T|$.
Given $b=|B\cap D|$, the set $B\cap[n]$ is a uniform $(q-b)$-set
subject to the same inclusion requirement as $X$. We take $B\cap[n]$
and $X$ to be the first $q-b$ and the first $k$ points, respectively,
of a uniform ordering of $[n]$, placing $i$ first if required.
Thus the conditional distribution of $X$ is independent of $b$.
The two initial segments differ in $|\delta-b|$ positions. The
probability that any of these positions contains a point of $T$
is at most $|\delta-b|t/(n-1)$. Thus, apart from this probability,
$h=b+|X\cap T|$.

Up to a translation, $|X\cap T|$ has a hypergeometric distribution
with $u=n+O(1)$ points, $l=t+O(1)$ marked points and $a=k+O(1)$
draws. Its largest point mass is $O(\sqrt{r/t})$. Indeed, for
independent binomial variables with parameters $(l,a/u)$ and
$(u-l,a/u)$, this is the distribution of the first given that
their sum is $a$. By Stirling's formula the largest masses are
$O(\sqrt{u/(la)})$ and $O(1/\sqrt a)$, respectively, and the
conditioning event has probability of order $1/\sqrt a$.
The hypergeometric mass function is unimodal, so the absolute
differences between consecutive masses sum to twice its maximum.
Thus the total variation distance to the translate by one is the
largest mass, and the distance to the translate by $b$ is at most
$b$ times this mass. As
$\E b\leq 1+q|D|/N=O(1)$ even conditional on $i\in B$,
averaging the two errors bounds the total variation distance
between the laws of $h$ and $|X\cap T|$ by
\[
 \frac{t}{n-1}\E|\delta-b|+O(\sqrt{r/t})\E b
 =O(k^{-3/5}+k^{-1/5})=O(k^{-1/5}).
\]

For any count $h$ possible for $|X\cap T|$ we have $h\leq t$ and
$q-h\geq\delta$, so the procedure accepts $B$. First suppose
that we do not condition on $i\in B$. By symmetry on $P$ and
$T$, conditional on $|B\cap Z|=h$, the resulting set has the
same distribution as $X$ given $|X\cap T|=h$. The same
holds if we require $i\in B$ for a fixed $i\in D$.

Now let $i\in[n]$ and condition on $i\in B$ and $i\in X$ in
the two samples, respectively. If $i\in T$, the point $i$ is
retained and we use the same symmetry with $i$ fixed. For $i\in P$
the argument applies conditional on retaining $i$.
The probability of deleting $i$ given $i\in B$ is at most
$2/q+\prob(h>q/2\mid i\in B)=O(k^{-3/5})$, since for $h\leq q/2$
we delete at most one of $q-h$ points and
$\E[h\mid i\in B]\leq1+q|Z|/N=O(k^{2/5})$.

For each possible value of $|X\cap T|$ we take the conditional
average of $f(X)$ given that value and extend this function by
zero to all other counts. It takes values in $[0,1]$, so replacing
$|X\cap T|$ by $h$ changes its expectation by at most the total
variation distance. The probability that $h$ is outside the
support of $|X\cap T|$ is at most the same distance. Allowing
also for the deletion of $i$, we obtain $\E F(B)=\E f(X)+O(k^{-1/5})$
under each of the inclusion requirements.

Without conditioning this gives $\overline F=\rho+O(k^{-1/5})$.
For the point weights, the definition in
Lemma~\ref{lem:point-projection} gives
\[
 w_i(F)=\frac{(W_{1q}F)_{\{i\}}-\binom{N-1}{q-1}\overline F}
              {\binom{N-2}{q-1}}
       =\frac{N-1}{N-q}\big(\E[F(B)\mid i\in B]-\overline F\big).
\]
For $i\in D$ the conditional mean is $\rho+O(k^{-1/5})$, as
$X$ is unrestricted. For $i\in[n]$ we use the same formula for
$w_i(f)$ with $n,k,X$ in place of $N,q,B$. The factors
$(N-1)/(N-q)$ and $(n-1)/(n-k)$ differ by $O(1/(rk))$, since
$|q/N-k/n|=|\ell/m-k/n|=d(k-\ell)/(mn)$. This proves the claim.
\end{proof}

We next compare $\mathcal G$ with the restriction of $\Pi_q F$
to unions of pairs of the original partition $\pi$. As in
Section~\ref{sub:projection}, write $\{a_j,b_j\}$ for pair $j$
of $\pi$ and $(R_\pi L)(U)=L(\pi(U))$. Recall that
$v(u,a)=\binom{u-2}{a-1}/\binom ua$.
Write $g=\chi_{\mathcal G}$ and let $K$ be the set
of indices of the pairs changed in passing from $\pi$ to $\pi'$.
For $Y\subseteq[m]$ put $z_Y=W_{1\ell}^{\mathsf T}\chi_{\binom Y1}$,
so $z_Y(U)=|U\cap Y|$ and
$\langle z_Y,g\rangle=I(\binom Y1,\mathcal G)$.

By Lemma~\ref{lem:point-projection}\,\textup{(i)}, restricting
$\Pi_q F$ to the unions of $\ell$ pairs of $\pi$ gives
\[
 R_\pi\Pi_qF=\overline F\mathbf 1_\ell+
 W_{1\ell}^{\mathsf T}(w_{a_j}(F)+w_{b_j}(F))_{j=1}^m.
\]
The pair weights sum to zero, so the average is $\overline F$.
Since $W_{1\ell}W_{1\ell}^{\mathsf T}$ acts as multiplication by
$\binom{m-2}{\ell-1}$ on vectors whose entries sum to zero, we have
$w_j(R_\pi\Pi_q F)=w_{a_j}(F)+w_{b_j}(F)$.
To use these weights in choosing the representatives, we first
compare $g$ with $R_\pi\Pi_qF$.

\begin{claim}\label{cl:pairexchange}
We have $\E_\pi |K|=O(rk^{-1/5})$ and
\[
 \E\left[|\rho(\mathcal G)-\overline F|+
 \max_{\substack{Y\subseteq[m]\\ |Y|\leq2r}}
 \frac{|\langle z_Y,g-R_\pi\Pi_q F\rangle|}{\binom m\ell}\right]
 =O(k^{-1/5}).
\]
\end{claim}

\begin{proof}[Proof of Claim~\ref{cl:pairexchange}]
Each pair in $Z$ requires one exchange involving two indices.
Since two specified points form a pair with probability $1/(N-1)$,
$\E |K|=2\binom{|Z|}2/(N-1)=O(rk^{-1/5})$.

Put $L=F-\Pi_qF$.
The difference $g-R_\pi\Pi_qF$ is the sum of
$g-R_{\pi'}F$, $R_\pi L$ and $R_{\pi'}F-R_\pi F$.
The first two terms can be estimated after projection. Conditional
on $\pi$ and the exchanges, the entries of $g-R_{\pi'}F$ are
independent with mean zero and variance at most one. Thus the
expected squared norm of their projection is at most
$\operatorname{tr}\Pi_\ell\leq m$, as $U_1^{(\ell)}$ is spanned by
the $m$ rows of $W_{1\ell}$. By Cauchy--Schwarz,
Lemma~\ref{lem:pairhigh} with $\ell=\lceil k/2\rceil$ and $\|L\|^2\leq\binom Nq$, we obtain
\[
 \E\frac{\|\Pi_\ell(g-R_{\pi'}F)\|+\|\Pi_\ell R_\pi L\|}
             {\sqrt{\binom m\ell}}
 \leq\sqrt{\frac m{\binom m\ell}}+O(k^{-1/2})=O(k^{-1/2}),
\]
since $\binom m\ell\geq\binom m2$.

For any $Y,J\subseteq[m]$, counting common points and ordered
pairs of distinct points gives
\[
 \frac{\langle z_Y,z_J\rangle}{\binom m\ell}
 =\frac{\ell}m|Y\cap J|
  +\frac{\binom\ell2}{\binom m2}\big(|Y||J|-|Y\cap J|\big)
 \leq\frac{|J|}r+\frac{|Y||J|}{r^2}.
\]
Taking $J=Y$ gives $\|z_Y\|^2\leq6\binom m\ell$ for $|Y|\leq2r$.
Both $z_Y$ and $\mathbf1_\ell$ lie in $U_1^{(\ell)}$.
By Cauchy--Schwarz, the contribution of the first two terms
to the quantity in brackets in Claim~\ref{cl:pairexchange} is
at most $1+\sqrt6$ times the sum of the two projection norms
divided by $\sqrt{\binom m\ell}$. This bound holds simultaneously
for all $Y$ of size at most $2r$ and has expectation $O(k^{-1/2})$.
The vectors $R_{\pi'}F$ and $R_\pi F$ agree on $U$ disjoint from
$K$ and take values in $[0,1]$. Thus the absolute difference is
at most $z_K$ entrywise. For $|Y|\leq2r$, the contributions of
this difference to the density and the normalized degree sum
are together at most
$\langle\mathbf1_\ell+z_Y,z_K\rangle/\binom m\ell\leq4|K|/r$.
Since $\E|K|=O(rk^{-1/5})$, this proves the claim.
\end{proof}

It remains to choose one representative in $[n]$ from each pair
of $\pi'$. By Claim~\ref{cl:pairtv}, $\overline F=\rho+O(k^{-1/5})$
and $w_i(F)=w_i(f)+O(k^{-1/5})$ uniformly on $[N]$. Since
$|\ell/m-k/n|=O(1/(rk))$, we have
$|v(m,\ell)-v(n,k)|=O(1/(rk))$. Applying
Lemma~\ref{lem:point-projection}\,\textup{(ii)}
to $R_\pi\Pi_qF$ and using $|w_i(f)|\leq2$ and $|Y|\leq2r$ gives
\begin{align*}
 \frac{\langle z_Y,R_\pi\Pi_qF\rangle}{\binom m\ell}
 &=\frac{\ell|Y|}m\overline F
       +v(m,\ell)\sum_{j\in Y}\big(w_{a_j}(F)+w_{b_j}(F)\big)\\
 &=\frac{k|Y|}n\rho
       +v(n,k)\sum_{j\in Y}\big(w_{a_j}(f)+w_{b_j}(f)\big)+O(k^{-1/5}).
\end{align*}

For each $j\in[m]$, let $\sigma(j)$ be a point of the $j$th
pair of $\pi'$ maximizing $|w_i(f)|$ over the two points $i$,
giving preference to a point of $[n]$ in a tie. Since every pair of
$\pi'$ meets $P$ and the pairs are disjoint, this defines an injection
into $[n]$.
Put $\eta_j=\min\{|w_{a_j}(f)|,|w_{b_j}(f)|\}$ for the original
pair of $\pi$. By Lemma~\ref{lem:point-projection}\,\textup{(i)},
$v(n,k)\|w(f)\|^2\leq\|f\|^2/\binom nk\leq1$ and
$v(n,k)\geq1/(4r)$. Since each pair occurs with probability
$1/(N-1)$ and $\eta_j^4\leq w_{a_j}(f)^2w_{b_j}(f)^2$, summing
over all unordered pairs gives
$\E_\pi\sum_j\eta_j^4\leq\|w(f)\|^4/(2(N-1))=O(r/k)$.

For $j\notin K$ the absolute difference between
$w_{a_j}(f)+w_{b_j}(f)$ and $w_{\sigma(j)}(f)$ is $\eta_j$,
and for $j\in K$ it is at most six. Using $v(n,k)\leq1/r$,
we apply H\"older's inequality to the sum over $Y$ and Jensen's
inequality to its expectation. By Claim~\ref{cl:pairexchange},
\begin{align*}
 &\E_\pi\max_{|Y|\leq2r}v(n,k)
 \left|\sum_{j\in Y}\big(w_{a_j}(f)+w_{b_j}(f)\big)
                     -\sum_{i\in\sigma(Y)}w_i(f)\right|\\
 &\qquad\leq\frac{(2r)^{3/4}}r\left(\E_\pi\sum_{j=1}^m\eta_j^4\right)^{1/4}
       +\frac{6\E_\pi|K|}r
 =O(k^{-1/4})+O(k^{-1/5}).
\end{align*}
By Lemma~\ref{lem:point-projection}\,\textup{(ii)} for $f$,
replacing the pair weights by the weights of the representatives
gives the normalized degree sum over $\sigma(Y)$. Combining the
last estimate with Claims~\ref{cl:pairtv} and~\ref{cl:pairexchange}
gives
\[
 \E\left[|\rho(\mathcal G)-\rho|+
 \max_{\substack{Y\subseteq[m]\\ |Y|\leq2r}}
 \left|\frac{I(\binom Y1,\mathcal G)}{\binom m\ell}
       -\frac{I(\binom{\sigma(Y)}1,\mathcal F)}{\binom nk}\right|\right]
 =O(k^{-1/5}).
\]
We choose an outcome for which the quantity in brackets is at most
its expectation. Finally, the estimates for the complements follow
by subtraction, since the normalized degree sums for
$\binom{[m]}\ell$ and $\binom{[n]}k$ differ by
$|Y||\ell/m-k/n|=|Y|d(k-\ell)/(mn)\leq2/k$.
\end{proof}

\section{Shifted families close to the two constructions}\label{sec:shift}

\begin{lemma}\label{lem:shift}
Let $r\to\infty$, $k\geq2$ and $n=rk+d$. Suppose that
$\mathcal F\subseteq\binom{[n]}k$ is shifted and $\nu(\mathcal F)<r$.
Put $Q=[rk-1]$ and $X=[r-1]$. The following hold for all
sufficiently large $r$ along any such sequence.
\begin{itemize}
\item[\rm(i)] If $0\leq d\leq 0.6r$ and
$|\mathcal C_Q\setminus\mathcal F|=o\bigl(\binom{rk-1}k\bigr)$,
then $\rho\leq\rho_1$, with equality only if
$\mathcal F=\mathcal C_Q$.
\item[\rm(ii)] If $0.4r\leq d\leq r$ and
$|\mathcal F\setminus\mathcal S_X|=o\bigl(\binom{n-r+1}k\bigr)$,
then $\rho\leq\rho_2$, with equality only if
$\mathcal F=\mathcal S_X$.
\end{itemize}
\end{lemma}

In each part we suppose that $\mathcal F$ differs from the given
construction but has at least as many members. We shall extend a
matching outside the construction to a matching of size $r$ in
$\mathcal F$. In \textup{(i)} we choose $T$ disjoint members each
meeting $[n]\setminus Q$ in one point. This leaves $(r-T)k+T-1$
points of $Q$, on which we shall find $r-T$ disjoint members by
Lemma~\ref{lem:small}. In \textup{(ii)} we first choose disjoint
members in $[n]\setminus X$. Each choice after the first allows
us to discard one of the smallest links at points of $X$.

\subsection{Changes in density after a deletion}

At each step we choose a member of one family, delete its
points and restrict the other families to the remaining points.
To estimate
the change in their densities we first bound the contribution of
the point degrees. The next two lemmas also apply to the families
in Section~\ref{sec:nonshift}, which need not be shifted.

\begin{lemma}\label{lem:sh-degree}
Let $1\leq j\leq m/2$ and put $p=j/m$.
Suppose that $\mathcal D\subseteq\binom{[m]}j$ has density $\rho$.
For $i\in[m]$ put $d_i=\rho(\mathcal D(i))$ and $h_i=d_i-\rho$.
\begin{itemize}
\item[\rm(i)] The projection of $\chi_{\mathcal D}$ onto $V_1^{(j)}$
is $\alpha_1=(m-1)W_{1j}^{\mathsf T}h/(m-j)$, where
$h=(h_i)_{i=1}^m$. Moreover,
\[
 \omega_1(\mathcal D)=\frac{p(m-1)}{m-j}\sum_i h_i^2
 \leq\rho(1-\rho)
 \quad\text{and}\quad
 p\sum_i(h_i)_-^2\leq2\rho^2\log(1/\rho),
\]
with the right side interpreted by continuity at $\rho=0$.
\item[\rm(ii)] If $\max_i d_i\leq\eta$ for some fixed $\eta>0$, then
$p\sum_i h_i^2\leq\omega_1(\mathcal D)\leq(1+o(1))\eta\rho$
as $p,\rho\to0$.
\end{itemize}
\end{lemma}

\begin{proof}
Since $d_i=|\mathcal D[i]|/\binom{m-1}{j-1}$, we have
$W_{1j}(\chi_{\mathcal D}-\rho\mathbf 1_j)=\binom{m-1}{j-1}h$.
By Lemma~\ref{lem:point-projection}\,\textup{(i)} with
$w(\chi_{\mathcal D})=\binom{m-1}{j-1}h/\binom{m-2}{j-1}$, we get
the formula for $\alpha_1$ and
\[
 \omega_1(\mathcal D)
 =\frac{\binom{m-2}{j-1}}{\binom mj}
  \left(\frac{m-1}{m-j}\right)^2\sum_i h_i^2
 =\frac{p(m-1)}{m-j}\sum_i h_i^2
 \leq\sum_{i=1}^j\omega_i(\mathcal D)=\rho(1-\rho).
\]

For the other bounds we may assume $\rho>0$. Put
$u_i=d_i/\rho$ and $\Phi(u)=u\log u-u+1$, taking $0\log0=0$.
Let $A$ be a uniform $j$-set in $[m]$. As the $u_i$ have average
one, Maclaurin's inequality gives $\E\prod_{i\in A}u_i\leq1$.
Moreover, $\prob(i\in A\mid A\in\mathcal D)=pu_i$. Thus, by
Jensen's inequality,
\begin{align*}
 p\sum_i\Phi(u_i)
 &=p\sum_i u_i\log u_i
 =\E\left[\sum_{i\in A}\log u_i\,\middle|\, A\in\mathcal D\right]\\
 &\leq\log\E\left[\prod_{i\in A}u_i\,\middle|\, A\in\mathcal D\right]
 \leq\log(1/\rho).
\end{align*}
By Taylor's formula,
$\Phi(u)/(u-1)^2=\int_0^1(1-t)/(1+t(u-1))\,dt$ is decreasing in
$u$ and equals $1/2$ at $u=1$ by continuity. Thus
$(h_i)_-^2\leq2\rho^2\Phi(u_i)$, proving \textup{(i)}.
If $d_i\leq\eta$ for all $i$, we bound the ratio below by its
value at $\eta/\rho$. For sufficiently small $\rho$ this gives
\[
 p\sum_i h_i^2
 \leq\rho^2\frac{(\eta/\rho-1)^2}{\Phi(\eta/\rho)}\log(1/\rho)
 \leq\frac{\eta\rho\log(1/\rho)}{\log(\eta/\rho)-1}.
\]
Since $1\leq(m-1)/(m-j)\leq1/(1-p)$, part~\textup{(i)}
now gives \textup{(ii)}.
\end{proof}

Deleting a uniform $b$-set preserves the density in expectation.
When we choose the $b$-set uniformly from a subfamily, we
estimate the change in density by counting disjoint pairs.

\begin{lemma}\label{lem:sh-delete}
Let $1\leq j,b\leq k\leq m/2$ and put $\lambda=k/(m-k)$.
Suppose that $\mathcal D\subseteq\binom{[m]}j$ has density $\rho$.
Choose $B$ uniformly from a nonempty family
$\mathcal W\subseteq\binom{[m]}b$ and put
$\rho'=\rho(\mathcal D(\overline B))=|\mathcal D(\overline B)|/\binom{m-b}j$.
\begin{itemize}
\item[\rm(i)] If $\mathcal W=\binom{[m]}b$, then $\E\rho'=\rho$, $\operatorname{Var}(\rho')\leq\lambda^2\rho(1-\rho)$ and $\operatorname{Var}(\rho')\leq\lambda^2\omega_1(\mathcal D)+\lambda^4\rho.$
\item[\rm(ii)] For any nonempty $\mathcal W\subseteq\binom{[m]}b$, we have
\[
 \E\rho'\leq\rho+
 2\lambda\left(\frac{\rho\sqrt{\log(1/\rho)}}
                     {\sqrt{\rho(\mathcal W)}}
                +\sqrt{\rho\log(1/\rho(\mathcal W))}\right)
       +\lambda^2\sqrt{\frac{\rho}{\rho(\mathcal W)}}.
\]
Here we interpret the right side by continuity at $\rho=0$.
\item[\rm(iii)] If $b=j$ and $\mathcal W=\mathcal D$, then
\[
 \left|\E\rho'-\rho+\frac{j}{m-j}\frac{\omega_1(\mathcal D)}{\rho}\right|
 \leq\lambda^2.
\]
\item[\rm(iv)] If $b=j$ and $\mathcal W=\binom{[m]}j\setminus\mathcal D$, then
\[
 \E\rho'\leq\rho+
 \frac{\lambda\omega_1(\mathcal D)+\lambda^2\rho}{1-\rho}.
\]
\end{itemize}
\end{lemma}

\begin{proof}
For \textup{(i)}, the $B$-entry of $\overline W_{bj}\chi_{\mathcal D}$
equals $|\mathcal D(\overline B)|$. Averaging over all $b$-sets $B$
gives $\E\rho'=\rho$. Write
$\chi_{\mathcal D}=\rho\mathbf 1_j+\alpha_1+\cdots+\alpha_j$,
where $\alpha_i\in V_i^{(j)}$. The vectors
$\overline W_{bj}\alpha_i$ are pairwise orthogonal, and
by Lemma~\ref{lem:johnson}\,\textup{(ii)} their contributions to
$\operatorname{Var}(\rho')$ are at most $\lambda^{2i}\omega_i(\mathcal D)$.
The first bound follows since $\lambda\leq1$ and
$\sum_{i=1}^j\omega_i(\mathcal D)=\rho(1-\rho)$. Estimating the contribution of $\alpha_1$
separately gives the second.

Part~\textup{(ii)} is immediate if $\rho=0$. For $\rho>0$ put
$h_i=\rho(\mathcal D(i))-\rho$ and
$h_i^{\mathcal W}=\rho(\mathcal W(i))-\rho(\mathcal W)$ for $i\in[m]$.
Since $\sum_i h_i=0$, Lemma~\ref{lem:johnson}\,\textup{(i)} gives
$\overline W_{bj}W_{1j}^{\mathsf T}h=
-\binom{m-b-1}{j-1}W_{1b}^{\mathsf T}h$.
Also $\langle W_{1b}\chi_{\mathcal W},h\rangle
=\binom{m-1}{b-1}\langle h^{\mathcal W},h\rangle$.
Expanding the disjoint pair count, we obtain
\begin{align*}
 \E\rho'
 &=\frac{D(\mathcal W,\mathcal D)}{|\mathcal W|\binom{m-b}j}=\rho-\frac{m-1}{m-j}\frac j{m-b}\frac bm
       \frac{\langle h^{\mathcal W},h\rangle}{\rho(\mathcal W)}+e.
\end{align*}
Here we used Lemma~\ref{lem:sh-degree}\,\textup{(i)} for $\alpha_1$,
and $e$ is the contribution of $\sum_{i\geq2}\alpha_i$.
Its mean square contribution for a uniform $b$-set is at most
$\lambda^4\rho$ by Lemma~\ref{lem:johnson}\,\textup{(ii)}. Conditioning on membership
in $\mathcal W$ and applying Cauchy--Schwarz gives
$|e|\leq\lambda^2\sqrt{\rho/\rho(\mathcal W)}$.

Only coordinates of opposite signs can give a negative contribution
to the inner product. For the terms with $h_i<0$ we use
Cauchy--Schwarz and
Lemma~\ref{lem:sh-degree}\,\textup{(i)} to obtain
\begin{align*}
 \frac{m-1}{m-j}\frac j{m-b}\frac bm\sum_i(h_i)_-|h_i^{\mathcal W}|
 &\leq\sqrt{\frac{jb}{(m-j)(m-b)}}\sqrt{\frac{2(m-1)}{m-j}}\,
 \rho\sqrt{\rho(\mathcal W)\log(1/\rho)}\\
 &\leq2\lambda\rho\sqrt{\rho(\mathcal W)\log(1/\rho)}.
\end{align*}
The coefficient on the left is symmetric in $j$ and $b$. Interchanging
$\mathcal D$ and $\mathcal W$ gives the bound for the other sign
pattern. Dividing the sum of the bounds by $\rho(\mathcal W)$ and adding
$\rho+|e|$ gives \textup{(ii)}.

If $b=j$ and $\mathcal W=\mathcal D$, the point degree term in
the expansion of $\E\rho'$ is
$-j\omega_1(\mathcal D)/((m-j)\rho)$ by
Lemma~\ref{lem:sh-degree}\,\textup{(i)}, and $|e|\leq\lambda^2$.
This proves \textup{(iii)}. For \textup{(iv)} we subtract from
the unconditional mean $\rho$ the contribution of $B\in\mathcal D$.
By \textup{(iii)} and $j/(m-j)\leq\lambda$, this contribution
is at least $\rho^2-\lambda\omega_1(\mathcal D)-\lambda^2\rho$,
which also holds for $\rho=0$. Dividing the difference by
$1-\rho$ gives \textup{(iv)}.
\end{proof}

\subsection{The clique case}

Suppose we still need $R$ disjoint members on $Rk+t-1$ points,
where $1\leq t=o(R)$. A uniform collection of $R$ disjoint
$k$-sets gives the lower bound $1/R$ on the density of the
complement if we cannot complete the matching. We shall need
a bound of order $t/R$ both here and in the proof of
Lemma~\ref{lem:nonshift}\,\textup{(i)}.

\begin{lemma}\label{lem:small}
Suppose that $R\to\infty$, $k\geq2$ and $1\leq t=o(R)$.
If a family of $k$-sets on $Rk+t-1$ points has no matching of size
$R$, then the density of its complement is at least $(1-o(1))t/R$.
\end{lemma}

\begin{proof}
Suppose to the contrary that the density is at most
$(1-\delta)t/R$ along a sequence, for some fixed $0<\delta<1$.
Write $R_0$ for the initial value of $R$. At each step denote
the current family by $\mathcal A$ and its complement on the
$m=Rk+t-1$ remaining points by $\mathcal D$. Write $\rho$ and
$\rho'$ for the densities of $\mathcal D$ before and after a deletion,
respectively.
If we delete the points of a member of $\mathcal A$, we decrease
$R$ by one. If we delete a single point, we decrease $t$ by one.
In either case the restricted family has no matching of size $R$
for the new value of $R$.

Put $Z=R\rho/t$ and write $Z'$ for its value after a deletion.
A uniform collection of $R$ disjoint $k$-sets contains at least
one member of $\mathcal D$, so $R\rho\geq1$ whenever $t\geq1$.
We shall keep $Z\leq1-\delta$, which in particular excludes $t=1$.
Fix $\xi>0$ sufficiently small in terms of $\delta$.

\begin{claim}\label{cl:sh-one-step}
Suppose $Z\leq1-\delta$, $t/R<\xi$ and $R>\lfloor R_0^{1/4}\rfloor$.
We can either delete a point with $Z'\leq Z$ or delete a member
of $\mathcal A$ with $Z'\leq(1-1/(2R))Z$.
\end{claim}

\begin{proof}[Proof of Claim~\ref{cl:sh-one-step}]
Choose $v$ maximizing $\rho(\mathcal D(v))$ and put
$q=\rho(\mathcal D(v))$, $p=k/m$ and
$\mathcal D_0=\mathcal D(\overline v)$. Counting the members through
$v$ and those disjoint from $v$ gives
$\rho=pq+(1-p)\rho(\mathcal D_0)$. Consequently
\[
 R(\rho-\rho(\mathcal D_0))
 =\frac{Rk}{m-k}(q-\rho)\geq\frac{q-\rho}{1+\xi},
\]
since $t<\xi R$ and $q\geq\rho$. If $q\geq1-\delta/2$, then
$(q-\rho)/(1+\xi)>1-\delta\geq Z$ for small $\xi$, as
$\rho=tZ/R\leq\xi$. Deleting $v$ gives
$R\rho(\mathcal D_0)\leq R\rho-Z=(t-1)Z$.

If $0.1\leq q<1-\delta/2$, we delete a member through $v$.
We choose a uniform $(k-1)$-set $B$ on the other $m-1$ points and
write $\rho'=\rho(\mathcal D_0(\overline B))$. We have
$\E\rho'=\rho(\mathcal D_0)$ and $\prob(B\in\mathcal A(v))=1-q$.
We apply Cauchy--Schwarz to $\rho'$ and the indicator of
$B\in\mathcal A(v)$ after centering both variables. Dividing
by $1-q$ and using Lemma~\ref{lem:sh-delete}\,\textup{(i)}, we obtain
\begin{align*}
 \E[\rho'\mid B\in\mathcal A(v)]-\rho(\mathcal D_0)
 &\leq\sqrt{\frac{q\operatorname{Var}(\rho')}{1-q}}
 \leq\frac{k}{m-1-k}\sqrt{\frac{q\rho(\mathcal D_0)}{1-q}}\\
 &\leq\frac2R\sqrt{\frac{2\xi}{\delta}}
 <\frac{0.1-\xi}{R(1+\xi)}
 \leq\rho-\rho(\mathcal D_0),
\end{align*}
where we chose $\xi$ sufficiently small in terms of $\delta$.
Hence some $B\in\mathcal A(v)$ gives $\rho'<\rho$. Deleting
$B\cup\{v\}$ then gives $Z'\leq(1-1/R)Z$.

Finally, if $q<0.1$, then $\omega_1(\mathcal D)\leq0.15\rho$
by Lemma~\ref{lem:sh-degree}\,\textup{(ii)} with $\eta=0.1$, since
$\rho\leq\xi$ and $p\leq1/R$. Here we take $\xi$ sufficiently
small and $R_0$ sufficiently large. For a uniform member of
$\mathcal A$, Lemma~\ref{lem:sh-delete}\,\textup{(iv)} with
$\lambda=k/(m-k)\leq1/(R-1)$ gives
\[
 \E\rho'-\rho\leq\frac{\rho}{1-\xi}
       \left(\frac{0.15}{R-1}+\frac1{(R-1)^2}\right)\leq\frac{\rho}{2R}.
\]
Thus we can choose a member with
$Z'\leq(1-1/R)(1+1/(2R))Z\leq(1-1/(2R))Z$.
\end{proof}

Initially $t/R=o(1)$. We apply Claim~\ref{cl:sh-one-step} until
$t/R\geq\xi$ or $R=\lfloor R_0^{1/4}\rfloor$. Each deletion
decreases $R+t$, so one of these conditions must hold eventually.
If $t/R$ reaches $\xi$, the last deletion decreased $R$ by one
and kept $t$ fixed. Thus $\xi\leq t/R<\xi(1+1/R)$ and
$(t-1)/R=\xi+o(1)$. Since $1/(1+\xi)>\max\{1-\delta,1-e^{-1}\}$
for small $\xi$, Lemma~\ref{lem:weak}\,\textup{(i)} with $d=t-1$ gives
$\rho\geq\xi/(1+\xi)-o(1)>(1-\delta)t/R$,
a contradiction. Otherwise $R=\lfloor R_0^{1/4}\rfloor$.
Multiplying the factors at the steps in which $R$ decreases and
using $\sum_{i=R+1}^{R_0}1/i\geq\log((R_0+1)/(R+1))$, we obtain
\[
 1\leq R\rho=tZ\leq
 t\exp\left(-\frac12\sum_{i=R+1}^{R_0}\frac1i\right)
 \leq\xi R\sqrt{\frac{R+1}{R_0+1}}=o(1),
\]
again a contradiction.
\end{proof}

\begin{proof}[Proof of Lemma~\ref{lem:shift}\,\textup{(i)}]
Recall that $Q=[rk-1]$, $0\leq d\leq0.6r$ and $\mathcal F$ is
shifted with $\nu(\mathcal F)<r$.
If $\mathcal C_Q\subseteq\mathcal F$, any member outside
$\mathcal C_Q$ leaves at least $(r-1)k$ points of $Q$ uncovered
and so extends to a matching of size $r$. Thus
$\mathcal F=\mathcal C_Q$ in this case. Suppose for a contradiction that
$\rho(\mathcal F)\geq\rho_1$ and $\mathcal D=\mathcal C_Q\setminus\mathcal F$
is nonempty along a subsequence.

For $1\leq i\leq d+1$ put
$\mathcal G_i=\mathcal F(rk-1+i)\cap\binom Q{k-1}$.
By shiftedness, $\mathcal G_1\supseteq\cdots\supseteq\mathcal G_{d+1}$.
We restrict $\mathcal D$ and the $\mathcal G_i$ to the remaining
points of $Q$ after each choice. We write $\rho$ and $\rho'$ for
the densities of $\mathcal D$ before and after the next choice,
respectively, and use the superscript $(0)$ for initial densities
on $Q$. Thus $\rho^{(0)}=|\mathcal D|/\binom{rk-1}k=o(1)$ and
$\rho^{(0)}(\mathcal G_i)=|\mathcal G_i|/\binom{rk-1}{k-1}$.

We seek $T=\lceil1.05r\rho^{(0)}\rceil$ disjoint sets, one
from each of the first $T$ links. These sets leave
$(r-T)k+T-1$ points of $Q$. If each deletion increases $\rho$
by at most $o(1/r)$, the final density is at most
$\rho^{(0)}+o(T/r)\leq(1/1.05+o(1))T/r$. Since $T=o(r)$, this is small enough
to complete the matching by Lemma~\ref{lem:small}. We first
show that there are at least $T$ links and estimate the
density of the smallest of the first $T$.

\begin{claim}\label{cl:sh-links}
We have $T\leq d+1$. Let $h$ count the indices $i\leq T$
with $\rho^{(0)}(\mathcal G_i)\geq\sqrt{\rho^{(0)}}$. If $h<T$, then
\[
 \rho^{(0)}(\mathcal G_T)\geq
 \frac{\rho^{(0)}-0.81h/r-o(\rho^{(0)})}{0.83}.
\]
\end{claim}

\begin{proof}[Proof of Claim~\ref{cl:sh-links}]
If $\mathcal G_i$ contains $r$ disjoint members, then $r-1$ points
of $Q$ are left. We adjoin $rk-1+i$ to one member and a different
remaining point of $Q$ to each of the others. By shiftedness this
gives $r$ disjoint members of $\mathcal F$, a contradiction.
As $|Q|=r(k-1)+r-1$, Lemma~\ref{lem:weak}\,\textup{(ii)} gives
$\rho^{(0)}(\mathcal G_i)\leq0.8$.

We count the members of $\mathcal F$ outside $\mathcal C_Q$
according to their largest point. Fix a $j$-set $J$ outside $Q$
with largest point $rk-1+i$, where $1\leq j\leq k$. Choose a
uniform $(k-1)$-subset $A$ of $Q$ and then a uniform $(k-j)$-subset
$B$ of $A$. If $B\cup J\in\mathcal F$, replacing the $j-1$ smallest
points of $J$ by the points of $A\setminus B$ gives
$A\cup\{rk-1+i\}\in\mathcal F$. Thus
$\prob(B\cup J\in\mathcal F)\leq\rho^{(0)}(\mathcal G_i)$.
Since $B$ is uniform in $\binom Q{k-j}$ and there are
$\binom{i-1}{j-1}$ choices of $J$, we obtain
\begin{equation}\label{eq:sh-tail}
 \begin{aligned}
 \rho^{(0)}
 &\leq\frac{|\mathcal F\setminus\mathcal C_Q|}{\binom{rk-1}k}
 \leq\sum_{i=1}^{d+1}\rho^{(0)}(\mathcal G_i)
          \sum_{j=1}^k\binom{i-1}{j-1}\frac{\binom{rk-1}{k-j}}{\binom{rk-1}k}\leq\sum_{i=1}^{d+1}\frac{\rho^{(0)}(\mathcal G_i)}{r-1}
       \left(1+\frac1{r-1}\right)^{i-1}.
 \end{aligned}
\end{equation}
Here the first inequality uses $|\mathcal F|\geq|\mathcal C_Q|$.
For the last one we used
$\binom{rk-1}{k-j}/\binom{rk-1}k\leq(r-1)^{-j}$ and the binomial
theorem.

The sum of the coefficients in the last line of~\eqref{eq:sh-tail}
is at most
$\exp((0.6r+1)/(r-1))-1<0.83$. For $i<T$ each summand is at
most $0.81/r$, since $T=o(r)$ and $\rho^{(0)}(\mathcal G_i)\leq0.8$.
If $T>d+1$, then
$\rho^{(0)}\leq0.81(T-1)/r<0.81\cdot1.05\rho^{(0)}$,
a contradiction. Thus $T\leq d+1$.

Suppose $h<T$. The terms in~\eqref{eq:sh-tail} with $h<i<T$ contribute
$O((T-1)\sqrt{\rho^{(0)}}/r)=O((\rho^{(0)})^{3/2})$.
Bounding the first $h$ terms by $0.81/r$ each and using
$\rho^{(0)}(\mathcal G_i)\leq\rho^{(0)}(\mathcal G_T)$ for $i\geq T$
gives $\rho^{(0)}\leq0.81h/r+0.83\rho^{(0)}(\mathcal G_T)+o(\rho^{(0)})$,
as required.
\end{proof}

We make the $T$ choices in two stages, starting with the
smaller links. If $h<T$, we choose $T-h$ disjoint members of
$\mathcal G_T$ in the first stage. If $h>0$, in the second
stage we choose $h$ members of $\mathcal G_h$ disjoint from one
another and from all earlier choices.
Since the links are nested, we can adjoin the points $rk-1+i$,
$h<i\leq T$, to the first group and the points $rk-1+i$, $1\leq i\leq h$,
to the second, using each point once.

In both stages let $\mathcal G$ be the link from which we are
about to choose. We use primes for the links restricted to the
points left after deleting the chosen set. In the first stage
we also need to keep $\mathcal G_h$ large enough for the second
stage when $h>0$.

\begin{claim}\label{cl:sh-choice}
If $\rho(\mathcal G)\geq0.05\rho^{(0)}$ and $\rho\leq2\rho^{(0)}$,
we can choose a member of $\mathcal G$ whose deletion gives
\[
 \rho(\mathcal G')\geq\rho(\mathcal G)-1.05/r
 \qquad\text{and}\qquad
 \rho'\leq\rho+o(1/r).
\]
In the first stage with $h>0$ we can also require that
$\sqrt{\rho(\mathcal G_h)}$ decrease by at most
$10/(r\sqrt{\rho(\mathcal G)})$.
\end{claim}

\begin{proof}[Proof of Claim~\ref{cl:sh-choice}]
We choose a uniform member of $\mathcal G$. Since $T=o(r)$, the
number $m$ of remaining points of $Q$ is $(1+o(1))rk$ and hence
$\lambda=k/(m-k)=(1+o(1))/r$. For any link $\mathcal H$ on these points,
conditioning a uniform $(k-1)$-set to belong to $\mathcal G$
in Lemma~\ref{lem:sh-delete}\,\textup{(i)} gives
\[
 \E\big(\rho(\mathcal H')-\rho(\mathcal H)\big)^2
 \leq\frac{\lambda^2\rho(\mathcal H)(1-\rho(\mathcal H))}{\rho(\mathcal G)}.
\]
Taking $\mathcal H=\mathcal G$ and applying Markov's inequality,
we see that $\rho(\mathcal G')<\rho(\mathcal G)-1.05/r$ with
probability at most
$(1+o(1))/1.05^2$. In the first stage with $h>0$, we also take
$\mathcal H=\mathcal G_h$. With probability at least
$1-1/100-o(1)$, the decrease in $\rho(\mathcal G_h)$ is at most
$(10/r)\sqrt{\rho(\mathcal G_h)/\rho(\mathcal G)}$. Dividing by
$\sqrt{\rho(\mathcal G_h)}+\sqrt{\rho(\mathcal G_h')}$ gives
the required bound on the decrease of $\sqrt{\rho(\mathcal G_h)}$.

Let $\mathcal W$ be the family of members of $\mathcal G$
satisfying the required bounds on the links. Since
$1-1/1.05^2-1/100>0.05$, we have
$\rho(\mathcal W)\geq0.05\rho(\mathcal G)\geq0.05^2\rho^{(0)}$.
Averaging over $\mathcal W$ in Lemma~\ref{lem:sh-delete}\,\textup{(ii)} gives a
choice satisfying the bounds on the links and
\[
 \rho'\leq\rho+
 O\left(\frac{\sqrt{\rho^{(0)}\log(1/\rho^{(0)})}}r
             +\frac1{r^2}\right)=\rho+o(1/r).
\]
Here we used $\rho\leq2\rho^{(0)}$ and the monotonicity of
$z\sqrt{\log(1/z)}$ for small $z$. The error term is uniform
over the earlier choices.
\end{proof}

We verify the hypotheses of Claim~\ref{cl:sh-choice} by induction.
Suppose all earlier choices satisfy its conclusions. Since
$T-1<1.05r\rho^{(0)}$,
we have $\rho\leq\rho^{(0)}+(T-1)o(1/r)\leq2\rho^{(0)}$
before each choice.
Before a choice in the first stage, at most $T-h-1$ members have
been chosen. By Claim~\ref{cl:sh-links},
\begin{align*}
 \rho(\mathcal G)
 &\geq\rho^{(0)}(\mathcal G_T)-1.05(T-h-1)/r\\
 &\geq\left(\frac1{0.83}-1.05^2-o(1)\right)\rho^{(0)}
   +\left(1.05-\frac{0.81}{0.83}\right)\frac hr
 >0.05\rho^{(0)}.
\end{align*}
If $h>0$, we make at most $T-1$ choices in the first stage.
By Claim~\ref{cl:sh-choice}, the total decrease in
$\sqrt{\rho(\mathcal G_h)}$ is at most
$10(T-h)/(r\sqrt{0.05\rho^{(0)}})
=O(\sqrt{\rho^{(0)}})=o((\rho^{(0)})^{1/4})$. Initially
$\sqrt{\rho^{(0)}(\mathcal G_h)}\geq(\rho^{(0)})^{1/4}$,
so $\rho(\mathcal G_h)\geq\sqrt{\rho^{(0)}}/2$ at the start of
the second stage. Before each of its $h$ choices, we have
$\rho(\mathcal G)\geq\sqrt{\rho^{(0)}}/2-1.05(h-1)/r
>0.05\rho^{(0)}$.

The $T$ choices leave $(r-T)k+T-1$ points of $Q$ on which
$\rho\leq\rho^{(0)}+o(T/r)\leq(1/1.05+o(1))T/r$. Since
$1\leq T=o(r-T)$ and $1/1.05<1$, Lemma~\ref{lem:small}
with $R=r-T$ and $t=T$ gives $r-T$ disjoint members of $\mathcal F$ on these points.
Together with the $T$ members meeting $[n]\setminus Q$ they give
a matching of size $r$, a contradiction.
\end{proof}

\subsection{The cover case}

\begin{proof}[Proof of Lemma~\ref{lem:shift}\,\textup{(ii)}]
Recall that $X=[r-1]$, $0.4r\leq d\leq r$ and $\mathcal F$ is
shifted with $\nu(\mathcal F)<r$. Suppose that
$\rho(\mathcal F)\geq\rho_2$ along a subsequence. Put $V=[n]\setminus X$,
$N=|V|=r(k-1)+d+1$ and $\mathcal B=\mathcal F(\overline X)$.
For $i\in X$ put $\mathcal L_i=\mathcal F(i)\cap\binom V{k-1}$.
We use the superscript $(0)$ for initial densities on $V$.
Thus $\rho^{(0)}=|\mathcal B|/\binom Nk=o(1)$ and
$\rho^{(0)}(\mathcal L_i)=|\mathcal L_i|/\binom N{k-1}$.
We write $\rho$ and $\rho'$ for the densities of $\mathcal B$
on the remaining points of $V$ before and after each choice.
If $\rho^{(0)}=0$, then $\mathcal F=\mathcal S_X$, so we may
assume $\rho^{(0)}>0$.

By shiftedness,
$\mathcal L_1\supseteq\cdots\supseteq\mathcal L_{r-1}\supseteq
\partial\mathcal B$. Indeed, replacing any point of a member of
$\mathcal B$ by $r-1$ gives a member of $\mathcal F$. Counting the
members of $\mathcal S_X\setminus\mathcal F$ meeting $X$ in
exactly one point, we get
\[
 \sum_{i\in X}(1-\rho^{(0)}(\mathcal L_i))
 \leq\frac{|\mathcal S_X\setminus\mathcal F|}{\binom N{k-1}}
 \leq\frac{|\mathcal B|}{\binom N{k-1}}
 =\frac{N-k+1}{k}\rho^{(0)}\leq r\rho^{(0)}.
\]
The second inequality follows from $|\mathcal F|\geq|\mathcal S_X|$
and the last from $d\leq r$ and $k\geq2$.

Let $m_1$ and $u$ count the links of initial density less than
$0.05$ and less than $0.9$, respectively. The last estimate
gives $m_1\leq r\rho^{(0)}/0.95$ and $u\leq10r\rho^{(0)}=o(r)$.
We divide the links into three groups according to their initial
densities.
\begin{itemize}
\item[\rm(a)] We start with $m_1+1$ disjoint members of $\mathcal B$.
We can then discard the $m_1$ links of initial density
less than $0.05$ in completing the matching.
\item[\rm(b)] We next choose one set from each of the $u-m_1$
links of density in $[0.05,0.9)$, disjoint from one another
and from the members already chosen.
\item[\rm(c)] Among the remaining $r-1-u$ links of density at
least $0.9$, we find $r-1-u$ disjoint sets in the smallest link.
By nesting we can assign a different link to each set.
\end{itemize}
In \textup{(b)} and \textup{(c)} we adjoin the corresponding
point of $X$ to each chosen set.

After each of the $u+1$ choices in \textup{(a)} and \textup{(b)}
we delete the chosen set from $V$ and restrict all families to
the remaining points. The links stay nested, so we need only
follow the smallest link in each nonempty group. When $m_1>0$
we still need the smallest link in the first group since
$\partial\mathcal B\subseteq\mathcal L_{r-1}$ gives a bound on
the degrees in $\mathcal B$.
Call a choice \emph{admissible} if the density of each of these
at most three links changes by at most $0.01/(u+1)$.
During these choices the number $m$ of remaining points in $V$
is at least $r(k-0.6)-(u+1)k$. Thus $\lambda=k/(m-k)\leq2/r$
for large $r$ since $k\geq2$ and $u=o(r)$.

\begin{claim}\label{cl:sh-admissible}
At each step the proportion of inadmissible choices among all
sets of the required size on the remaining points of $V$ is
$o(\rho^{(0)})$.
\end{claim}

\begin{proof}[Proof of Claim~\ref{cl:sh-admissible}]
For a uniform set of the required size on the remaining points,
the variance of each of these densities after deletion is at
most $4/r^2$ by Lemma~\ref{lem:sh-delete}\,\textup{(i)}.
When $r\rho^{(0)}<0.1$, we have
$u=0$, so there is just one choice to make. In this case the
complement of the smallest link has density at most $r\rho^{(0)}$,
so the same lemma gives the stronger bound $4\rho^{(0)}/r$.
Since $u\leq10r\rho^{(0)}$, Chebyshev's inequality and the union
bound show that the proportion of inadmissible choices is
\[
 O\left(\frac{(u+1)^2}{r^2}\min\{1,r\rho^{(0)}\}\right)
 =O\left((\rho^{(0)})^2+\rho^{(0)}/r\right)
 =o(\rho^{(0)}).\qedhere
\]
\end{proof}

\begin{claim}\label{cl:sh-outside}
We can choose $m_1+1$ disjoint members of $\mathcal B$ so that
each choice is admissible.
\end{claim}

\begin{proof}[Proof of Claim~\ref{cl:sh-outside}]
Suppose first that $m_1=0$. We need just one member of $\mathcal B$,
so Claim~\ref{cl:sh-admissible} gives an admissible choice. If $m_1>0$, we
choose admissible members of $\mathcal B$ successively, requiring
also $|\rho'-\rho|\leq0.6/r$ at each step.
Before any of these $m_1+1$ choices we have
$|\rho-\rho^{(0)}|\leq0.6m_1/r<0.7\rho^{(0)}$ provided all earlier
choices satisfy this requirement.

To see that such a choice is possible, note that
$\rho(\mathcal L_{r-1})\leq0.05+0.01=0.06$ by admissibility.
For every remaining point $i$, we still have
$\mathcal B(i)\subseteq\partial\mathcal B\subseteq\mathcal L_{r-1}$.
The link $\mathcal B(i)$ is on $m-1$ points, so
$\rho(\mathcal B(i))\leq0.06\binom m{k-1}/\binom{m-1}{k-1}
=0.06m/(m-k+1)<0.07$. Thus Lemma~\ref{lem:sh-degree}\,\textup{(ii)}
with $\eta=0.07$ gives
$\omega_1(\mathcal B)\leq0.08\rho$. For a uniform $k$-set on the
remaining $m$ points, Chebyshev's inequality and the second bound
in Lemma~\ref{lem:sh-delete}\,\textup{(i)} now give
\[
 \prob(|\rho'-\rho|>0.6/r)
 \leq\frac{r^2}{0.36}(0.08\lambda^2+\lambda^4)\rho
 \leq\frac{0.33}{0.36}\rho.
\]
Since $\rho\geq0.3\rho^{(0)}$, this probability together with
the proportion in Claim~\ref{cl:sh-admissible} is less than $\rho$.
Hence some member of $\mathcal B$ satisfies both requirements.
\end{proof}

Choose $m_1+1$ members of $\mathcal B$ as in Claim~\ref{cl:sh-outside}.
At each choice in \textup{(b)}, the smallest link in the
second group still has density at least $0.05-0.01=0.04$ by
admissibility of the earlier choices. Thus the link we need
contains an admissible member by Claim~\ref{cl:sh-admissible}.

We adjoin the corresponding points of $X$ to the sets chosen in
\textup{(b)}. We still need $R=r-1-u$ members, and there are
$N-(m_1+1)k-(u-m_1)(k-1)=R(k-1)+d-m_1$ points left in $V$.
The smallest of the $R$ links of initial density at least $0.9$
still has density at least $0.89$. Since $u=o(r)$ and $d\geq0.4r$,
we have $R\to\infty$ and $d-m_1\geq0.39R$. By Lemma~\ref{lem:weak}\,\textup{(ii)},
this link contains $R$ disjoint members. Each belongs to all $R$
links, so we can adjoin a different one of the corresponding
points of $X$ to each member. This completes a matching of size
$r$, a contradiction.
\end{proof}

\section{Families close to either construction before shifting}\label{sec:nonshift}

The family obtained by pairing in Lemma~\ref{lem:pair} need not
be shifted. For $\mathcal F\subseteq\binom{[n]}k$ we recall
the two minima from the outline, writing $\Delta_C$ and
$\Delta_S$ for $\Delta_C(\mathcal F)$ and $\Delta_S(\mathcal F)$,
respectively. Thus
\[
 \Delta_C=\min_{Q\in\binom{[n]}{rk-1}}\rho(\mathcal F\setminus\mathcal C_Q)
 \quad\text{and}\quad
 \Delta_S=\min_{X\in\binom{[n]}{r-1}}\rho(\mathcal F\setminus\mathcal S_X).
\]
We shall need the following result for families whose density
is close to that of one of the two constructions.

\begin{lemma}\label{lem:nonshift}
For every sufficiently small $\gamma>0$, the following holds for all
sufficiently large $r$ and $k$ in terms of $\gamma$. Let $n=rk+d$
and let $\mathcal F\subseteq\binom{[n]}k$ satisfy $\nu(\mathcal F)<r$.
\begin{itemize}
\item[\rm(i)] If $0\leq d\leq0.47r$ and
$|\rho-\rho_1|\leq\gamma^3$, then $\Delta_C\notin[\gamma^2,\gamma]$.
\item[\rm(ii)] If $0.45r\leq d\leq r$ and
$|\rho-\rho_2|\leq\gamma^3$, then $\Delta_S\notin[\gamma^2,\gamma]$.
\end{itemize}
\end{lemma}

We use the excluded interval $[\gamma^2,\gamma]$ in two ways.
\begin{itemize}
\item In Lemma~\ref{lem:reverse}, after reversing a pairing or a
shift we show that the corresponding minimum is less than
$\gamma$. Lemma~\ref{lem:nonshift} then gives a bound of less
than $\gamma^2$ again, independently of the number of steps.
\item In Lemma~\ref{lem:event-gap} we start with both minima
greater than $\gamma^2$. The lemma then puts both above $\gamma$,
which allows us to pass from a constrained maximum to a local
maximum of the tail probability.
\end{itemize}

To prove Lemma~\ref{lem:nonshift} we again start a matching
with members outside the construction.
In the proof of Lemma~\ref{lem:shift}, shiftedness gave nested
links. Here we choose a set $Q$ or $X$ attaining the corresponding
minimum. By exchanging one of its points with a point outside
it we obtain bounds on the initial degrees. We shall need these
bounds as we extend the matching.

\subsection{Changes in the point degrees}

To estimate the change in the point degrees after deleting a
uniform $b$-set, we return to the variance of the density
in Lemma~\ref{lem:sh-delete}. The key observation is that the
increase in this variance when we delete one more random point
is proportional to the expected sum of squares of the centered
link densities after the first $b$ deletions. We compute this
increase using the disjointness matrices $\overline W_{bk}$ and
$\overline W_{b+1,k}$.

\begin{lemma}\label{lem:ns-restriction}
Let $R$ be sufficiently large, $Rk/2\leq m\leq2Rk$ and
$\mathcal D\subseteq\binom{[m]}k$. Write $\rho=\rho(\mathcal D)$
and $h_i=\rho(\mathcal D(i))-\rho$ for $i\in[m]$. On deleting a
set $A$, use primes for the corresponding quantities of
$\mathcal D'=\mathcal D(\overline A)$ on $[m]\setminus A$.
\begin{itemize}
\item[\rm(i)] If $A$ is a uniform $b$-subset of $[m]$, where
$1\leq b\leq k$, then $\E\sum_{i\notin A}(h_i'-h_i)^2=O(\rho/R)$.
\item[\rm(ii)] If $m=Rk+t-1$ with $1\leq t=o(R)$, $\rho=o(1)$
and $A$ is uniform on $\binom{[m]}k\setminus\mathcal D$, then
\[
 \E\omega_1(\mathcal D')\leq(1+1/R)\omega_1(\mathcal D)+o(\rho/R).
\]
\end{itemize}
\end{lemma}

\begin{proof}
By Lemma~\ref{lem:sh-degree}\,\textup{(i)},
$\omega_1(\mathcal D)=a_m\sum_{i=1}^m h_i^2$, where
$a_m=k(m-1)/(m(m-k))$. We first estimate $\E\omega_1(\mathcal D')$
when $A$ is a uniform $b$-set. We shall use this estimate in both
parts of the lemma.

For $1\leq b\leq k+1$, let $v_b$ be the variance of the density
of $\mathcal D$ restricted to the complement of a uniform $b$-set.

\begin{claim}\label{cl:variance-increment}
If $A$ is a uniform $b$-set with $1\leq b\leq k$, then
\[
 v_{b+1}-v_b=\frac{k\E\omega_1(\mathcal D')}{(m-b-1)(m-b-k)}.
\]
\end{claim}

\begin{proof}[Proof of Claim~\ref{cl:variance-increment}]
Choose a point $i$ uniformly from $[m]\setminus A$.
Counting the members of $\mathcal D'$ according as they
contain $i$ or not gives
$\rho'-\rho(\mathcal D'(\overline i))=kh_i'/(m-b-k)$.
Given $A$, the mean of $\rho(\mathcal D'(\overline i))$ is $\rho'$.
Since $A\cup\{i\}$ is a uniform $(b+1)$-set, the law of total
variance gives
\[
 v_{b+1}-v_b
 =\frac{k^2}{(m-b-k)^2}\E\left(\frac1{m-b}\sum_{i\notin A}(h_i')^2\right).
\]
The claim follows from $\omega_1(\mathcal D')=a_{m-b}\sum_{i\notin A}(h_i')^2$.
\end{proof}

The $A$-entry of $\overline W_{bk}\chi_{\mathcal D}$ is
$\binom{m-b}k\rho'$. By orthogonality and Lemma~\ref{lem:johnson}\,\textup{(ii)},
\[
 v_b=\sum_{j=1}^k\sigma_{b,j}^2\omega_j(\mathcal D)
 \qquad\text{for }\sigma_{b,j}^2=\frac{\binom bj\binom kj}{\binom{m-b}j\binom{m-k}j}.
\]
By Claim~\ref{cl:variance-increment}, we can now estimate
$\E\omega_1(\mathcal D')$ term by term.
Substituting $\sigma_{b,1}^2=bk/((m-b)(m-k))$ and the corresponding
value for $b+1$, we see that the contribution of $j=1$ to
$\E\omega_1(\mathcal D')$ is $(1-\sigma_{b,1}^2)\omega_1(\mathcal D)$.
For $j\geq2$ with $\sigma_{b+1,j}>0$, the ratio
$\sigma_{b,j}^2/\sigma_{b+1,j}^2$ is
$(1-j/(b+1))(1-j/(m-b))$. Since $m-b-1,m-k\geq Rk/3$, we obtain
\[
 \sigma_{b+1,j}^2-\sigma_{b,j}^2
 \leq\frac{2j}{b+1}\sigma_{b+1,j}^2
 \leq\frac{2j}{b+1}\left(\frac{9(b+1)}{R^2k}\right)^j
 =O\left(\frac1{R^4k}\right).
\]
Here the last expression before the $O$-term is largest at $j=2$.
Multiplying by $(m-b-1)(m-b-k)/k=O(R^2k)$ and using
$\sum_{j=2}^k\omega_j(\mathcal D)\leq\rho$, we obtain
$\E\omega_1(\mathcal D')\leq\omega_1(\mathcal D)+O(\rho/R^2)$.

For each $i\in[m]$, conditional on $i\notin A$, a uniform $k$-set
on the remaining points contains $i$ with probability $k/(m-b)$.
By symmetry, given that it contains $i$, this set is uniform among
the $k$-sets of $[m]$ through $i$, and similarly for sets disjoint
from $\{i\}$. Thus $\E[\rho(\mathcal D'(i))\mid i\notin A]
=\rho(\mathcal D(i))$. Since
$\rho(\mathcal D(\overline i))=\rho-kh_i/(m-k)$, we obtain
$\E[\rho'\mid i\notin A]=\rho+(k/(m-b)-k/m)mh_i/(m-k)
=\rho+\sigma_{b,1}^2h_i$. Hence
$\E[h_i'\mid i\notin A]=(1-\sigma_{b,1}^2)h_i$.
Expanding the squares and using $\prob(i\notin A)=(m-b)/m$ gives
\begin{align*}
 a_{m-b}\E\sum_{i\notin A}(h_i'-h_i)^2
 &=\E\omega_1(\mathcal D')-
 (1-2\sigma_{b,1}^2)\frac{(m-b)a_{m-b}}{ma_m}\omega_1(\mathcal D)\\
 &\leq 2\sigma_{b,1}^2\omega_1(\mathcal D)+O(\rho/R^2)=O(\rho/R^2),
\end{align*}
since $(m-b)a_{m-b}\geq ma_m$ and $\sigma_{b,1}^2=O(R^{-2})$.
Now $a_{m-b}\geq1/(2R)$ gives \textup{(i)}.

For \textup{(ii)}, take $b=k$. To condition on
$A\notin\mathcal D$, we first bound the contribution of
$A\in\mathcal D$ to $\E\omega_1(\mathcal D')$ from below.
Using $a_{m-k}\geq a_m$, we expand $(h_i')^2$ about $h_i$ and
apply Cauchy--Schwarz to the cross term. This gives
\[
 \omega_1(\mathcal D')\geq \omega_1(\mathcal D)-a_m\sum_{i\in A}h_i^2
             -2\sqrt{\omega_1(\mathcal D)}\left(a_m\sum_{i\notin A}
                 (h_i'-h_i)^2\right)^{1/2}.
\]
We multiply by $\chi_{\mathcal D}(A)$ and take expectations.
The first subtracted term contributes at most
$(k/m)\omega_1(\mathcal D)$, its unconditional mean. By
Cauchy--Schwarz and \textup{(i)}, the last contributes at most
$2\sqrt{\rho a_m\omega_1(\mathcal D)}
(\E\sum_{i\notin A}(h_i'-h_i)^2)^{1/2}=O(\rho^{3/2}/R)$.
Subtracting this lower bound for
$\E[\chi_{\mathcal D}(A)\omega_1(\mathcal D')]$ from the upper
bound for $\E\omega_1(\mathcal D')$, we obtain
\begin{align*}
 \E[\omega_1(\mathcal D')\mid A\notin\mathcal D]
 &\leq \omega_1(\mathcal D)
 +\frac{(k/m)\omega_1(\mathcal D)+O(\rho^{3/2}/R+\rho/R^2)}{1-\rho}\\
 &\leq (1+1/R)\omega_1(\mathcal D)+o(\rho/R),
\end{align*}
since $k/m\leq1/R$ and $\omega_1(\mathcal D)\leq\rho=o(1)$.
\end{proof}

\subsection{The clique case}

\begin{proof}[Proof of Lemma~\ref{lem:nonshift}\,\textup{(i)}]
If \textup{(i)} fails, then for arbitrarily small $\gamma>0$
there are counterexamples with both $r$ and $k$ arbitrarily
large. Thus we may take a sequence of counterexamples with
$\gamma\to0$ and $r,k\geq\gamma^{-5}$. Choose an $(rk-1)$-set
$Q$ attaining the minimum in $\Delta_C$ and put
$U=[n]\setminus Q$ and
$\mathcal D=\binom Qk\setminus\mathcal F$. Let
$\rho^{(0)}=\rho_Q(\mathcal D)$. Since $0\leq d\leq0.47r$, we
have $\rho_1>0.3$ by Lemma~\ref{lem:densities}. As
$\Delta_C=\rho_1\rho^{(0)}+\rho(\mathcal F)-\rho_1$, the bounds
$\gamma^2\leq\Delta_C\leq\gamma$ and $|\rho(\mathcal F)-\rho_1|\leq\gamma^3$
give $\gamma^2/3\leq\rho^{(0)}\leq4\gamma$. In particular,
$(\rho^{(0)})^2r\to\infty$, $1/\rho^{(0)}=o(k)$ and
$|\rho(\mathcal F)-\rho_1|=o(\rho^{(0)})$.

Suppose that we have chosen $q$ disjoint members of $\mathcal F$
meeting $U$, covering $t$ points of $U$. Let $Y$ consist of the
remaining points of $Q$, so $|Y|=(r-q)k+t-1$. After each choice
we restrict $\mathcal D$ to $Y$ and write $\rho=\rho_Y(\mathcal D)$.
Since $r-q$ disjoint members of $\mathcal F$ in $Y$ would complete
the matching, Lemma~\ref{lem:small} gives
$\rho\geq(1-o(1))t/(r-q)$ whenever $1\leq t=o(r)$.

We shall keep $\rho\leq1.01\rho^{(0)}$ while choosing members
meeting $U$. The number of points of $U$ we can use depends on
the degrees in $\mathcal F\cap\binom Qk$.
\begin{itemize}
\item[\rm(i)] If some $v\in Q$ belongs to at most
$0.02\binom{rk-2}{k-1}$ members of $\mathcal F\cap\binom Qk$,
comparing $Q$ with the sets obtained by exchanging $v$ with
a point of $U$ will allow us to reach
$t=(1.03+o(1))\rho^{(0)}r$. The lower bound on $\rho$ then
gives a contradiction.
\item[\rm(ii)] Otherwise we reach $t=(0.30+o(1))\rho^{(0)}r$.
We then work inside $Y$, reducing the number of members still
needed to $\lfloor r/10\rfloor$ while keeping $t$ nearly unchanged
and $\rho\leq2\rho^{(0)}$. The same lemma will then give
$\rho\geq(3+o(1))\rho^{(0)}$.
\end{itemize}

We group the available members of $\mathcal F$ according to
their intersection $B$ with $U$. For $1\leq|B|\leq1/\rho^{(0)}$, put
\[
 \mathcal F_B=\mathcal F(B)\cap\binom Q{k-|B|}
 \quad\text{and}\quad
 w_B=\frac{\binom{rk-1}{k-|B|}}{\binom{rk-1}k}.
\]
Thus $\mathcal F_B$ consists of the sets $A\subseteq Q$ for which
$A\cup B\in\mathcal F$. Since each decrease in the lower index
of $\binom{rk-1}k$ multiplies it by at most $1/(r-1)$,
we have $w_B\leq(r-1)^{-|B|}$. As $|U|=d+1$, summing over these
$B$ gives $W=\sum_B w_B\leq\exp((d+1)/(r-1))-1\leq0.601$.
For $j>1/\rho^{(0)}$, the number of members meeting $U$ in $j$
points is at most
$\binom{d+1}j\binom{rk-1}{k-j}\leq(0.48^j/j!)\binom{rk-1}k$.
Their total number is $o(\rho^{(0)})\binom{rk-1}k$.

After each choice we restrict every $\mathcal F_B$ to $Y$ and set
$\mathcal F_B=\emptyset$ if any point of $B$ has been used.
We keep $w_B$ fixed and take the density of $\mathcal F_B$ on
the current $Y$. Let $\underline\rho_B$ be the smallest of these
densities from the start up to and including the current step. Put
\[
 H=\sum_Bw_B\underline\rho_B
 \quad\text{and}\quad
 D_i=r\sum_{B\ni i}w_B\underline\rho_B\qquad(i\in U).
\]
Initially $H\binom{rk-1}k$ counts the members meeting $U$ in
at least one and at most $1/\rho^{(0)}$ points. As
$|\mathcal F\setminus\mathcal C_Q|/\binom{rk-1}k=\Delta_C/\rho_1
=(1+o(1))\rho^{(0)}$, we start with $H\geq(1-o(1))\rho^{(0)}$.
Taking the minimum in the definition of $\underline\rho_B$ ensures
that $H$ and every $D_i$ are nonincreasing.

For $i\in Y$ put $d_i=\rho(\mathcal D(i))$ and $h_i=d_i-\rho$.
Given the previous choices and $H>0$, we choose $B$ with
probability $w_B\underline\rho_B/H$ and then $A$ uniformly
from the current $\mathcal F_B$. Thus $\prob(i\in B)=D_i/(rH)$
for $i\in U$. We add $A\cup B$ to the matching and delete $A$
from $Y$. We use primes for the quantities after this step.

We need to keep $H$ positive until we have used enough points
of $U$. In case \textup{(ii)} we shall also use the bound on the
changes in the $h_i$ to show that few points of $Y$ need to be
deleted singly when we extend the matching inside $Y$.

\begin{claim}\label{cl:ns-step}
Suppose that we have made $O(\rho^{(0)}r)$ choices and that
$H\geq0.005\rho^{(0)}$ and $\rho\leq2\rho^{(0)}$. The following
bounds hold uniformly over all such choices.
\begin{itemize}
\item[\rm(i)] We have
$\E(H-H')\leq \sum_{i\in U}D_i^2/(r^2H)+0.602/r$.
\item[\rm(ii)] We have $\E\sum_{i\in Y\setminus A}(h_i'-h_i)^2=O(1/r)$
and $\E(\rho'-\rho)_+=o(1/r)$.
\end{itemize}
\end{claim}

\begin{proof}[Proof of Claim~\ref{cl:ns-step}]
We have $|Y|=(1+o(1))rk$, so $\lambda=k/(|Y|-k)=(1+o(1))/r$
in Lemma~\ref{lem:sh-delete}. For \textup{(i)}, we bound the two
contributions to $H-H'$. First, all families indexed
by sets meeting $B$ become empty. Their contribution to $H$ is
at most $\sum_{i\in B}D_i/r$, so the expected loss is at most
$\sum_{i\in U}D_i^2/(r^2H)$.
Second, take $J$ disjoint from $B$ with $\underline\rho_J>0$.
The minimum $\underline\rho_J$ decreases only if
$\rho(\mathcal F_J')<\underline\rho_J$. Since
$\underline\rho_J\leq\rho(\mathcal F_J)$, the relative decrease
in the minimum is then at most the relative decrease in
$\rho(\mathcal F_J)$.

For a uniform $(k-|B|)$-set on the remaining points of $Q$,
the mean square change in $\rho(\mathcal F_J)$ is at most
$\lambda^2\rho(\mathcal F_J)$ by Lemma~\ref{lem:sh-delete}\,\textup{(i)}.
Conditioning on membership in $\mathcal F_B$ divides this bound
by $\rho(\mathcal F_B)$. Thus by Cauchy--Schwarz,
\begin{align*}
 \E[\underline\rho_J-\underline\rho_J'\mid B]
 &\leq\frac{\underline\rho_J}{\rho(\mathcal F_J)}
   \E[(\rho(\mathcal F_J)-\rho(\mathcal F_J'))_+\mid B]\leq\frac{\underline\rho_J}{\rho(\mathcal F_J)}
     \lambda\sqrt{\frac{\rho(\mathcal F_J)}{\rho(\mathcal F_B)}}
 \leq\lambda\sqrt{\frac{\underline\rho_J}{\underline\rho_B}}.
\end{align*}
Multiplying by $w_Jw_B\underline\rho_B/H$ and summing
over all disjoint $J,B$ bounds the second contribution. Including
the pairs with $J\cap B\ne\emptyset$ only increases this bound.
Adding the first contribution gives
\begin{align*}
 \E(H-H')&\leq \frac{\sum_{i\in U}D_i^2}{r^2H}
       +\frac{\lambda}{H}\left(\sum_Bw_B\sqrt{\underline\rho_B}\right)^2\leq \frac{\sum_{i\in U}D_i^2}{r^2H}+\frac{0.602}r,
\end{align*}
where we used Cauchy--Schwarz and $\lambda W\leq0.602/r$.

For the first estimate in \textup{(ii)}, fix $B$ with
$\underline\rho_B>0$. By Lemma~\ref{lem:ns-restriction}\,\textup{(i)}
with $R=r$, the expected sum of squares for a uniform $(k-|B|)$-set
of $Y$ is $O(\rho/r)$. Conditioning on $A\in\mathcal F_B$ divides
this bound by $\rho(\mathcal F_B)$. Multiplying by
$w_B\underline\rho_B/H$ and summing over $B$ gives
$O(\rho W/(rH))=O(1/r)$, since $\underline\rho_B\leq\rho(\mathcal F_B)$.

It remains to bound $\E(\rho'-\rho)_+$. We may assume $\rho>0$.
For each $B$ with $\underline\rho_B>0$, let $\mathcal W_B$ consist of those
$A\in\mathcal F_B$ for which $\rho'>\rho$. Given $B$, this event
has probability $\rho(\mathcal W_B)/\rho(\mathcal F_B)$ and on
this event $A$ is uniform in $\mathcal W_B$.
We apply Lemma~\ref{lem:sh-delete}\,\textup{(ii)} to each nonempty $\mathcal W_B$,
multiply the bound on $\E(\rho'-\rho)$ by
$w_B\underline\rho_B\rho(\mathcal W_B)/(H\rho(\mathcal F_B))$ and
sum over $B$. For $0<\alpha<1$ we have
\[
 \underline\rho_B\frac{\rho(\mathcal W_B)}{\rho(\mathcal F_B)}
 \leq\min\{\underline\rho_B,\rho(\mathcal W_B)\}
 \leq\underline\rho_B^\alpha\rho(\mathcal W_B)^{1-\alpha}.
\]
We take $\alpha=1/2$ for the terms with denominator
$\sqrt{\rho(\mathcal W_B)}$ and $\alpha=3/4$ for the term involving
$\sqrt{\log(1/\rho(\mathcal W_B))}$, using
$u^{1/4}\sqrt{\log(1/u)}\leq1$ for $0<u\leq1$.
Since $\sum_Bw_B\underline\rho_B^\alpha\leq W^{1-\alpha}H^\alpha$,
\begin{align*}
 \E(\rho'-\rho)_+
 &\leq 2\lambda\left(
 \rho\sqrt{\frac{W\log(1/\rho)}H}
 +\sqrt{\rho}\left(\frac WH\right)^{1/4}\right)
 +\lambda^2\sqrt{\frac{\rho W}H}\\
 &=O\left(\frac{(\rho^{(0)})^{1/4}}r+\frac1{r^2}\right)=o(1/r).\qedhere
\end{align*}
\end{proof}

We now use Claim~\ref{cl:ns-step} to choose the members meeting
$U$. In the first case the exchange gives a stronger bound on
$\sum_{i\in U}D_i^2$, so we can use more points of $U$ before
$H$ becomes too small.

\begin{claim}\label{cl:ns-outside}
We can choose $q$ disjoint members of $\mathcal F$ meeting $U$
so that $\rho\leq1.01\rho^{(0)}$ and the following hold.
\begin{itemize}
\item[\rm(i)] If $|\mathcal F[v]\cap\binom Qk|\leq0.02\binom{rk-2}{k-1}$
for some $v\in Q$, then $t=(1.03+o(1))\rho^{(0)}r$.
\item[\rm(ii)] Otherwise $t=(0.30+o(1))\rho^{(0)}r$ and
\[
 \sum_{\text{choices}}\sum_{i\in Y\setminus A}(h_i'-h_i)^2
 =O(\rho^{(0)}),
\]
where $Y$ is taken just before the choice of $A\cup B$.
\end{itemize}
\end{claim}

\begin{proof}[Proof of Claim~\ref{cl:ns-outside}]
At each step put $a=\E|B|$ and $b=\prob(|B|=1)$. Since $B$ is
nonempty, $a\geq2-b$. Also $\sum_{i\in U}D_i=rH\sum_{i\in U}
\prob(i\in B)=rHa$.

\textup{(i)} Fix $v\in Q$ as in \textup{(i)}.
For each $i\in U$, exchanging $v$ and $i$ in the original $Q$
cannot increase the number of members contained in $Q$.
The exchange gains all members of the form $A\cup\{i\}$ with
$A\in\mathcal F_{\{i\}}$ and $v\notin A$, and loses at most
$0.02\binom{rk-2}{k-1}$ members. At most $\binom{rk-2}{k-2}$ sets
$A$ contain $v$. Dividing by $\binom{rk-1}{k-1}$ gives
$\underline\rho_{\{i\}}\leq0.02+(k-1)/(rk-1)$ initially and
hence at every step.

Write $D_i=x_i+y_i$, where $x_i=rw_{\{i\}}\underline\rho_{\{i\}}$
is the contribution of $B=\{i\}$. Then $x_i\leq0.021$. Summing
the bounds on $w_B$ over the other sets containing $i$ gives
$y_i\leq(r/(r-1))((1+1/(r-1))^d-1)\leq0.601$.
Thus $D_i^2=x_i^2+(2x_i+y_i)y_i\leq0.021x_i+0.643y_i$.
Since $\sum_i x_i=rHb$ and $\sum_i y_i=rH(a-b)$, we obtain
from Claim~\ref{cl:ns-step}
\begin{align*}
 \E\big[H-H'+100(\rho'-\rho)_+\big]
 &\leq\frac{0.021b+0.643(a-b)+0.602+o(1)}r\\
 &\leq\frac{0.945a+o(1)}r<\frac{0.96}r\E|B|,
\end{align*}
where we used $a\geq2-b$. Hence we can choose $A\cup B$ so that
$H-H'+100(\rho'-\rho)_+\leq0.96|B|/r$.

We stop when the number $t$ of points used in $U$ first reaches
$1.03\rho^{(0)}r$. Each step uses between one and
$1/\rho^{(0)}=o(\rho^{(0)}r)$ points of $U$, so we need at most
$\lceil1.03\rho^{(0)}r\rceil$ choices. Summing up to any step
and using $H'\leq H$, we see that $H$ decreases by at most $0.96t/r$
and $\rho$ increases by at most $0.0096t/r$. Since
$t\leq(1.03+o(1))\rho^{(0)}r$, this leaves
$H\geq0.01\rho^{(0)}$ and $\rho\leq1.01\rho^{(0)}$.
Thus Claim~\ref{cl:ns-step} applies until we reach
$t=(1.03+o(1))\rho^{(0)}r$.

\textup{(ii)} Here we also bound the changes in the $h_i$.
As $D_i\leq(r/(r-1))^{d+1}\leq1.61$ and $\sum_iD_i=rHa$, we have
$\E(H-H')\leq(1.61a+0.602)/r$ by Claim~\ref{cl:ns-step}\,\textup{(i)}.
By Claim~\ref{cl:ns-step}\,\textup{(ii)}, we may choose an absolute
constant $\lambda_0>0$ so small that
$\lambda_0\E\sum_{i\in Y\setminus A}(h_i'-h_i)^2\leq0.04/r$
at every step. Since $a=\E|B|\geq1$, the expected value of the
left side below is at most $(1.61a+0.602+0.04+o(1))/r<2.30a/r$.
Thus we may choose $A\cup B$ so that
\[
 H-H'+100(\rho'-\rho)_+
 +\lambda_0\sum_{i\in Y\setminus A}(h_i'-h_i)^2\leq2.30|B|/r.
\]

This time we stop when $t$ first reaches $0.30\rho^{(0)}r$.
As in \textup{(i)}, $t=(0.30+o(1))\rho^{(0)}r$ at the last step.
The sum of the right sides is at most $(0.69+o(1))\rho^{(0)}$.
Since all three terms on the left are nonnegative, we have
$H\geq0.3\rho^{(0)}$ and $\rho\leq1.01\rho^{(0)}$ throughout,
and the sum of squares is at most $(0.69+o(1))\rho^{(0)}/\lambda_0$.
\end{proof}

Make the $q$ choices in Claim~\ref{cl:ns-outside} and put $R=r-q$.
As $q\leq t=o(r)$, we have $R=(1-o(1))r$. The remaining set $Y$
has $m=Rk+t-1$ points and $\nu(\mathcal F\cap\binom Yk)<R$,
since $R$ disjoint members inside $Y$ would complete the matching.
In Claim~\ref{cl:ns-outside}\,\textup{(i)}, Lemma~\ref{lem:small}
gives $\rho\geq(1-o(1))t/R=(1.03+o(1))\rho^{(0)}$, contradicting
$\rho\leq1.01\rho^{(0)}$.

Thus we may assume that Claim~\ref{cl:ns-outside}\,\textup{(ii)}
applies. Now $t=(0.30+o(1))\rho^{(0)}r$. We shall reduce $R$ to
$R_0=\lfloor r/10\rfloor$ while keeping $t$ nearly unchanged and
$\rho$ below $2\rho^{(0)}$. Lemma~\ref{lem:small} will then give
a contradiction. Whenever we delete a member of $\mathcal F$
contained in $Y$, we decrease $R$ by one. Deleting a single point
instead decreases $t$ by one. Both operations preserve $m=Rk+t-1$
and $\nu(\mathcal F\cap\binom Yk)<R$ on the new ground set $Y$.

\begin{claim}\label{cl:ns-clean}
We can make such deletions until $\max_{i\in Y}d_i<0.01$, keeping
$R=(1-o(1))r$, $t=(0.30+o(1))\rho^{(0)}r$ and
$\rho\leq1.01\rho^{(0)}$.
\end{claim}

\begin{proof}[Proof of Claim~\ref{cl:ns-clean}]
As long as some point has degree at least $0.01$ in
$\mathcal D=\binom Yk\setminus\mathcal F$, we choose such a point $v$.
If $d_v\geq0.99$, we delete $v$ alone. Otherwise we delete $v$
together with a member of $\mathcal F(v)\cap\binom{Y\setminus\{v\}}{k-1}$.
In the latter case we have deleted one member of $\mathcal F$
through $v$, so only $R$ decreases.

We show that $\rho$ decreases by at least $0.005/r$ at each step.
It suffices to consider the first $\lceil202\rho^{(0)}r\rceil+1$
steps, since $\rho\leq1.01\rho^{(0)}$ at the start. In particular
$m=(1+o(1))rk$ throughout. Write $\widetilde{\mathcal D}=\mathcal D(\overline v)$
and use tildes for its parameters on $Y\setminus\{v\}$.
As long as $\rho\leq1.01\rho^{(0)}$, deleting $v$ decreases the
density by $\rho-\widetilde\rho=k(d_v-\rho)/(m-k)\geq(0.01-o(1))/r$.
For $i\ne v$, we have $|\widetilde h_i-h_i|\leq k/m+(k-1)/(m-1)$,
since the two terms are the proportions of sets containing $v$
among all $k$-sets and among those through $i$, respectively.

When $d_v<0.99$ the link from which we choose the other $k-1$
points has density at least $0.01$. Applying
Lemma~\ref{lem:sh-delete}\,\textup{(i)} and
Lemma~\ref{lem:ns-restriction}\,\textup{(i)} with $R=r$ to
$\widetilde{\mathcal D}$ and
dividing by this density gives, for a uniform member $A$ of the link,
\[
 \E\left(r^2(\rho'-\widetilde\rho)^2+
     r\sum_{i\in Y\setminus(A\cup\{v\})}(h_i'-\widetilde h_i)^2\right)=O(\rho).
\]
We choose $A$ for which the expression in parentheses is $O(\rho)$.
Then $|\rho'-\widetilde\rho|=O(\sqrt{\rho}/r)=o(1/r)$, and
$\sum_{i\in Y\setminus(A\cup\{v\})}(h_i'-\widetilde h_i)^2=O(\rho/r)$
for this same $A$. Thus in either case $\rho$ decreases by at
least $0.005/r$. We take at most $202\rho^{(0)}r$ steps and have
$R=(1-o(1))r$ when we finish.

To see why $t$ has changed little, consider a point $i$ deleted
alone. Initially $h_i\leq0.98$ on $Q$ by the lower bound on
$|\mathcal F[i]\cap\binom Qk|$ in Claim~\ref{cl:ns-outside}\,\textup{(ii)}.
Immediately before deleting $i$
we have $h_i\geq0.99-1.01\rho^{(0)}$. The changes $\widetilde h_i-h_i$ at
earlier steps sum to $O(\rho^{(0)})$, since each has absolute value
at most $2k/(m-1)$. Hence the changes
due to the $q$ choices in Claim~\ref{cl:ns-outside}\,\textup{(ii)}
and those due to deleting members of the links sum to at least
$0.005$ for this $i$.

There are $O(\rho^{(0)}r)$ such changes for each $i$. By
Cauchy--Schwarz, the sum of their squares for each point deleted
alone is at least a positive constant times $1/(\rho^{(0)}r)$.
On the other hand, the sum of the squares over all points is
$O(\rho^{(0)})$ by Claim~\ref{cl:ns-outside}\,\textup{(ii)} and
the bound $O(\rho^{(0)}/r)$ for each deletion from a link. Hence
at most $O((\rho^{(0)})^2r)=o(\rho^{(0)}r)$ points are deleted
alone, as required.
\end{proof}

By Claim~\ref{cl:ns-clean} and
Lemma~\ref{lem:sh-degree}\,\textup{(ii)} with $\eta=0.01$,
we now have $\omega_1(\mathcal D)\leq0.012\rho$. We delete members of
$\mathcal F\cap\binom Yk$ until $R=R_0$, keeping $t$ fixed.
To bound the increase in $\rho$, put
$\Psi_R=\rho+(R/R_0-1)\omega_1(\mathcal D)$.
At present $\Psi_R\leq1.2\rho^{(0)}$ since $R/R_0\leq10+o(1)$.

Suppose $R>R_0$ and $\rho\leq2\rho^{(0)}$. For a uniform member
of $\mathcal F\cap\binom Yk$, Lemma~\ref{lem:sh-delete}\,\textup{(iv)}
with $m=Rk+t-1$ and $k/(m-k)=(1+o(1))/R$ gives
$\E\rho'\leq\rho+\omega_1(\mathcal D)/R+o(\rho^{(0)}/R)$.
Since $1\leq t=o(R)$, Lemma~\ref{lem:ns-restriction}\,\textup{(ii)}
gives
\begin{align*}
 \E\Psi_{R-1}'&=\E\rho'+\left(\frac{R-1}{R_0}-1\right)\E\omega_1(\mathcal D')\\
 &\leq\rho+\left(\frac1R+\left(\frac{R-1}{R_0}-1\right)
        \left(1+\frac1R\right)\right)\omega_1(\mathcal D)
        +o(\rho^{(0)}/R)\\
 &\leq\Psi_R+o(\rho^{(0)}/R),
\end{align*}
where the coefficient of $\omega_1(\mathcal D)$ is
$R/R_0-1-1/(RR_0)$. We choose a member with $\Psi_{R-1}'$ at
most its mean. Since $\sum_{R=R_0+1}^r1/R=O(1)$, the errors sum to
$o(\rho^{(0)})$. Thus $\rho\leq\Psi_R\leq2\rho^{(0)}$ throughout.
At $R=R_0$, Lemma~\ref{lem:small} gives
$\rho\geq(1-o(1))t/R_0=(3+o(1))\rho^{(0)}$, a contradiction.
\end{proof}

\subsection{The cover case}

\begin{proof}[Proof of Lemma~\ref{lem:nonshift}\,\textup{(ii)}]
As in the clique case, if \textup{(ii)} fails we can take a sequence
of counterexamples with $\gamma\to0$ and $r,k\geq\gamma^{-5}$.
Choose an $(r-1)$-set $X$ attaining the minimum in
$\Delta_S$ and put $V=[n]\setminus X$, $N=|V|=r(k-1)+d+1$ and
$\mathcal B=\mathcal F(\overline X)$. Write
$\rho^{(0)}=\rho_V(\mathcal B)$ for the initial density of
$\mathcal B$ and $\rho$ for its density on the remaining points
of $V$. Since $\Delta_S=(1-\rho_2)\rho^{(0)}\in[\gamma^2,\gamma]$
and $1-\rho_2>0.3$ by Lemma~\ref{lem:densities}, we have
$\gamma^2/3\leq\rho^{(0)}\leq4\gamma$. Thus $r\rho^{(0)}\to\infty$
and $|\rho(\mathcal F)-\rho_2|=o(\rho^{(0)})$.

For $i\in X$ put
$\mathcal L_i=\mathcal F(i)\cap\binom V{k-1}$ and
$\mathcal D_i=\binom V{k-1}\setminus\mathcal L_i$.
We use $\rho^{(0)}(\mathcal L_i)$ and $\rho^{(0)}(\mathcal D_i)$
for their densities on $V$, and $\rho(\mathcal L_i)$ and
$\rho(\mathcal D_i)$ for their densities on the remaining points.
The number of members of $\mathcal S_X\setminus\mathcal F$ meeting
$X$ in just one point is $\sum_{i\in X}|\mathcal D_i|$. Dividing
$|\mathcal S_X\setminus\mathcal F|=|\mathcal B|+(\rho_2-\rho(\mathcal F))\binom nk$
by $\binom N{k-1}$ gives
\begin{equation}\label{eq:ns-roots}
 \sum_{i\in X}\rho^{(0)}(\mathcal D_i)
 \leq\frac{N-k+1}{k}\left(\rho^{(0)}+\frac{\rho_2-\rho(\mathcal F)}{1-\rho_2}\right)
 \leq(1+o(1))r\rho^{(0)} .
\end{equation}
Let $X_1=\{i\in X:\rho^{(0)}(\mathcal L_i)<0.01\}$ and
$X_2=X\setminus X_1$. We keep this partition fixed and put
$m=|X_1|$ and $R=|X_2|$.
Since each $i\in X_1$ contributes more than $0.99$ to the sum
in~\eqref{eq:ns-roots}, we have $m+1\leq1.1r\rho^{(0)}$ and
$R=(1-o(1))r$.

Since $m+1+R=r$, it suffices to find $m+1$ members of $\mathcal B$
and $R$ sets of size $k-1$ in $V$, all pairwise disjoint,
with the following properties.
\begin{itemize}
\item[\rm(a)] Each of the $R$ sets belongs to at least $0.999R$
of the links indexed by $X_2$.
\item[\rm(b)] For every $i\in X_2$, more than $0.001R$ of the
$R$ sets belong to $\mathcal L_i$.
\end{itemize}
Indeed, join each of the $R$ sets to the points of $X_2$ whose
links contain it. By \textup{(a)}, every nonempty collection of
at most $0.999R$ sets has at least $0.999R$ neighbors. A larger
collection has every point of $X_2$ as a neighbor by \textup{(b)}.
Thus Hall's theorem allows us to adjoin a distinct point of $X_2$
to each set, giving the required matching.

To choose the $m+1$ members of $\mathcal B$, we first bound the
point degrees in $\mathcal B$ when $m>0$. For any $i\in X_1$ and
$x\in V$, replacing $i$ by $x$ in $X$ gains all members of
$\mathcal B[x]$ and loses only
members meeting $X$ in $\{i\}$. By the choice of $X$,
$|\mathcal B[x]|\leq|\mathcal L_i|\leq0.01\binom N{k-1}$.
Dividing by $\binom{N-1}{k-1}$ gives
$\rho^{(0)}(\mathcal B(x))\leq0.01N/(N-k+1)<0.011$ for every $x\in V$.
Hence $\omega_1(\mathcal B)\leq0.013\rho^{(0)}$ initially
by Lemma~\ref{lem:sh-degree}\,\textup{(ii)}.

For any $m\geq0$ we make random choices in two stages.
In the first stage we choose $m+1$ members of $\mathcal B$.
In the second we choose $t=\lfloor R/2\rfloor$ sets of size
$k-1$ satisfying \textup{(a)}. We shall choose these $t$ sets
so that every link indexed by $X_2$ already contains more
than $0.001R$ of them, as required in \textup{(b)}. We can
then use Lemma~\ref{lem:weak}\,\textup{(ii)} to find the
remaining $R-t$ sets satisfying \textup{(a)}.

At each step let $\mathcal W$ be the current $\mathcal B$ in
the first stage and the family of all remaining $(k-1)$-sets
satisfying \textup{(a)} in the second. We choose a uniform
member of $\mathcal W$, delete its points from $V$ and restrict
all families to the remaining points. The number $v$ of remaining points
is $(1+o(1))rk$ throughout the first stage. Even at the end of
the second stage we have
$v=N-(m+1)k-t(k-1)=(R-t)(k-1)+d-m\geq0.4rk$.
We condition on all previous choices and use primes for the
quantities after the next choice.

We need enough members of $\mathcal B$ throughout the first
stage and enough sets in each link throughout both stages.
After each choice, including the last in either stage, we stop if
$|\rho(\mathcal D_i)-\rho^{(0)}(\mathcal D_i)|>10^{-6}$ for some
$i\in X_2$. During the first stage, if $m>0$, we also stop if
$\rho\notin[\rho^{(0)}/2,2\rho^{(0)}]$ or
$\omega_1(\mathcal B)>0.05\rho^{(0)}$. After stopping we leave
all families and densities unchanged.

Before stopping, in the first stage $\mathcal W=\mathcal B$ has
density at least $\rho^{(0)}/2$, including the single choice when
$m=0$. Write $\bar\rho=R^{-1}\sum_{i\in X_2}\rho(\mathcal D_i)$.
Initially $\bar\rho=O(\rho^{(0)})=o(1)$ by~\eqref{eq:ns-roots}.
Thus before stopping we have $\bar\rho\leq2\cdot10^{-6}$.
At any such step of the second stage, each $(k-1)$-set
outside $\mathcal W$ belongs to more than $0.001R$ of the
$\mathcal D_i$ with $i\in X_2$. Hence
$1-\rho(\mathcal W)\leq1000\bar\rho\leq0.002$.

\begin{claim}\label{cl:ns-B}
The probability of stopping because of either condition on
$\mathcal B$ is $o(1)$.
\end{claim}

\begin{proof}[Proof of Claim~\ref{cl:ns-B}]
We may assume $m>0$. We first bound the increase in
$\sqrt{\omega_1(\mathcal B)}$ during the first stage.
For each remaining point $x$ put $h_x=\rho(\mathcal B(x))-\rho$.
If $A$ is the next member chosen from $\mathcal B$, then
$\E\sum_{x\notin A}(h_x'-h_x)^2=O(1/r)$, where the sum is over
the remaining points outside $A$. Indeed, conditioning a uniform
$k$-set to belong to $\mathcal B$ divides the bound in
Lemma~\ref{lem:ns-restriction}\,\textup{(i)} with $R=r$ by $\rho$.

By Lemma~\ref{lem:sh-degree}\,\textup{(i)}, the coefficient of
$\sum_x h_x^2$ in $\omega_1(\mathcal B)$ is
$k(v-1)/(v(v-k))=O(1/r)$. Replacing $v$ by $v-k$ multiplies this
coefficient by $1+O(1/r)$. Hence the triangle inequality gives
\[
 \sqrt{\omega_1(\mathcal B')}
 \leq(1+O(1/r))\sqrt{\omega_1(\mathcal B)}
   +O(1/\sqrt r)\left(\sum_{x\notin A}(h_x'-h_x)^2\right)^{1/2}.
\]
Since $\omega_1(\mathcal B)\leq1$, the conditional expectation of
the positive part of the increment is $O(1/r)$ by Cauchy--Schwarz.
Thus the expected sum of these positive parts over all $m+1$ steps
is $O((m+1)/r)=O(\rho^{(0)})$. By Markov's inequality the sum is
at most $0.05\sqrt{\rho^{(0)}}$ with probability $1-o(1)$.
On this event we have $\sqrt{\omega_1(\mathcal B)}\leq
(\sqrt{0.013}+0.05)\sqrt{\rho^{(0)}}<\sqrt{0.05\rho^{(0)}}$
throughout the first stage.

For the density, Lemma~\ref{lem:sh-delete}\,\textup{(iii)} gives
$\E(\rho'-\rho)=-k\omega_1(\mathcal B)/((v-k)\rho)+O(1/r^2)$
before stopping. Since $\omega_1(\mathcal B)/\rho\leq0.10$ and
$k/(v-k)=(1+o(1))/r$, the conditional mean has absolute value
at most $0.11/r$. The conditional variance
is $O(1/r^2)$, since conditioning on membership in $\mathcal B$
divides the bound on the second moment of the increment in
Lemma~\ref{lem:sh-delete}\,\textup{(i)} by $\rho$.
Over the $m+1$ steps, the absolute values of the conditional means
sum to at most $0.121\rho^{(0)}$. The increments minus their
conditional means are orthogonal, so their sum has second moment
$O((m+1)/r^2)=O(\rho^{(0)}/r)=o((\rho^{(0)})^2)$.
By Chebyshev's inequality, with probability $1-o(1)$ this sum has
absolute value at most $\rho^{(0)}/4$. On this event the
density at the end of the first stage differs from $\rho^{(0)}$ by less than $\rho^{(0)}/2$.
Since the density stays fixed after stopping, it could not have
left the specified interval.
\end{proof}

We next estimate the changes in the densities of the $R$ links.
In the second stage the proportion of sets excluded from
$\mathcal W$ is at most $1000\bar\rho$. We shall use this bound
to estimate the conditional mean of each increment.

\begin{claim}\label{cl:ns-links}
The probability of stopping because of a link in either stage is $o(1)$.
\end{claim}

\begin{proof}[Proof of Claim~\ref{cl:ns-links}]
For $i\in X_2$, given the previous choices, let $c_i$
and $\sigma_i^2$ be the conditional mean and variance of
$\rho(\mathcal D_i')-\rho(\mathcal D_i)$ in the current step.
First choose a uniform $k$-set in the first stage or a uniform
$(k-1)$-set in the second stage from the remaining $v$ points.
By Lemma~\ref{lem:sh-delete}\,\textup{(i)}, the increment has
mean zero and variance at most $9\rho(\mathcal D_i)/r^2$, since
$k/(v-k)\leq3/r$. We now condition on the chosen set belonging
to $\mathcal W$. Applying Cauchy--Schwarz to the increment
and the centered indicator of membership in $\mathcal W$ gives
the first bound below, and dividing the second moment by
$\rho(\mathcal W)$ gives the second.
\begin{equation}\label{eq:ns-drift}
 |c_i|\leq\frac3r\sqrt{\frac{\rho(\mathcal D_i)(1-\rho(\mathcal W))}{\rho(\mathcal W)}}
 \quad\text{and}\quad
 \sigma_i^2\leq\frac{9\rho(\mathcal D_i)}{\rho(\mathcal W)r^2}.
\end{equation}
After stopping take $c_i=\sigma_i^2=0$ and use $\rho(\mathcal W)=1$
in these estimates.

In the first stage $\rho(\mathcal W)\geq\rho^{(0)}/2$, so by
\eqref{eq:ns-drift}, the sum of $\max_{i\in X_2}|c_i|$ over the
$m+1$ steps is $O((m+1)/(r\sqrt{\rho^{(0)}}))=O(\sqrt{\rho^{(0)}})$.
As the conditional mean of $\bar\rho'-\bar\rho$ is the average of
the $c_i$ and initially $\bar\rho=O(\rho^{(0)})$ by~\eqref{eq:ns-roots},
we have $\E\bar\rho=O(\sqrt{\rho^{(0)}})$ throughout this stage.

In the second stage, $1-\rho(\mathcal W)\leq1000\bar\rho$ gives
$|c_i|\leq100\sqrt{\rho(\mathcal D_i)\bar\rho}/r$.
By Cauchy--Schwarz the average of $\sqrt{\rho(\mathcal D_i)}$ over
$X_2$ is at most $\sqrt{\bar\rho}$. Hence the conditional mean of
$\bar\rho'$ is at most $(1+100/r)\bar\rho$. Iterating over at most
$t$ steps multiplies the bound on $\E\bar\rho$ by at most
$(1+100/r)^t=O(1)$. Thus the expected sum of $\max_{i\in X_2}|c_i|$
over the second stage is at most
$(100/r)\sum_{\text{steps}}\sqrt{\E\bar\rho}
=O((\rho^{(0)})^{1/4})=o(1)$.

For $i\in X_2$, let $M_i$ be the sum of
$\rho(\mathcal D_i')-\rho(\mathcal D_i)-c_i$ over both stages.
For fixed $i$ these summands have conditional mean zero and hence
are pairwise orthogonal. By~\eqref{eq:ns-drift},
\begin{align*}
 \E\sum_{i\in X_2}M_i^2
 &=\sum_{\text{steps}}\sum_{i\in X_2}\E\sigma_i^2
 \leq\frac9r\sum_{\text{steps}}\E\frac{\bar\rho}{\rho(\mathcal W)}=O\left(\frac{m+1}{r}\frac{\sqrt{\rho^{(0)}}}{\rho^{(0)}}
        +\frac tr\sqrt{\rho^{(0)}}\right)=o(1).
\end{align*}
At the end of the two stages, each link density differs from its
initial value by at most
$\max_{i\in X_2}|M_i|+\sum_{\text{steps}}\max_{i\in X_2}|c_i|$.
Since $\E\max_{i\in X_2}|M_i|\leq(\E\sum_{i\in X_2}M_i^2)^{1/2}=o(1)$,
Markov's inequality shows that this bound exceeds $10^{-6}$ with
probability $o(1)$. As the densities stay fixed after stopping,
the probability of stopping because of a link is $o(1)$.
\end{proof}

We now verify that we can meet \textup{(b)} using just the
$t$ sets from the second stage.

\begin{claim}\label{cl:ns-sets}
We can complete both stages without stopping so that for every
$i\in X_2$ more than $0.001R$ of the $t$ sets chosen in the second
stage belong to the original $\mathcal L_i$.
\end{claim}

\begin{proof}[Proof of Claim~\ref{cl:ns-sets}]
Fix $i\in X_2$. At each step of the second stage before stopping,
the conditional probability of choosing a member of $\mathcal L_i$
is $\rho(\mathcal W\cap\mathcal L_i)/\rho(\mathcal W)$, which is
at least $\rho(\mathcal L_i)-(1-\rho(\mathcal W))
\geq0.01-10^{-6}-0.002>0.007$. Count such a choice as a success,
and count every step after stopping as a success. Let $Z_i$ be the
number of successes in these $t$ steps. For the indicator $I$ of success at any
step, the conditional expectation of $e^{-I}$ is at most
$1-0.007(1-e^{-1})$. Thus successive conditioning gives
\[
 \prob(Z_i<0.003t)\leq e^{0.003t}\E e^{-Z_i}
 \leq e^{0.003t}(1-0.007(1-e^{-1}))^t\leq e^{-0.0014t}.
\]
Since $Re^{-0.0014t}=o(1)$, with probability $1-o(1)$ we have
$Z_i\geq0.003t>0.001R$ for all $i\in X_2$. By
Claims~\ref{cl:ns-B} and~\ref{cl:ns-links}, the probability of
stopping is $o(1)$. This proves the claim.
\end{proof}

Make the choices in Claim~\ref{cl:ns-sets}.
There remain $N-(m+1)k-t(k-1)=(R-t)(k-1)+d-m$ points of $V$.
The family of $(k-1)$-sets on these points belonging to at least
$0.999R$ links indexed by $X_2$ has density at least
$1-1000\bar\rho\geq0.998$. Since $m=o(r)$ and $d\geq0.45r$,
we have $d-m\geq0.39(R-t)$. As $R-t\to\infty$ and $0.998>0.80$,
Lemma~\ref{lem:weak}\,\textup{(ii)} gives $R-t$ disjoint members
of this family.
All $R$ sets satisfy \textup{(a)}, and Claim~\ref{cl:ns-sets}
gives \textup{(b)} already for the first $t$. By the application
of Hall's theorem above, these sets together with the $m+1$
members of $\mathcal B$ give a matching of size $r$ in
$\mathcal F$, a contradiction.
\end{proof}

\section{The two cases at the crossing}\label{sec:main}

We now prove Proposition~\ref{prop:crossing}. Let $r=s+1$ and
$k\geq2$. Recall that $n_0$ is the largest $n$ for which
$\rho_1\geq\rho_2$. For $n=rk+d\in\{n_0,n_0+1\}$ we shall apply
Lemma~\ref{lem:iterate} and find a clique or a cover family
approximating the resulting family $\mathcal H$.

\subsection{The two densities at the crossing}

To locate $n_0$, let $x_k$ be the unique solution in $(0,1]$ of
\begin{equation}\label{eq:cross}
 (kx_k)^k=1-(1-x_k)^k.
\end{equation}
Indeed, on dividing by $x_k$, the left side increases strictly
from zero to $k^k$, while the right side
$\sum_{i=0}^{k-1}(1-x_k)^i$ decreases strictly from $k$ to one.
Writing $x_k=1/(k+c_k)$, we obtain
$(1+c_k/k)^k-(1-(1-c_k)/k)^k=1$. The left side increases
strictly in $c_k$ on $[0,1]$ and takes values below and above one
at the endpoints. The two main terms in Lemma~\ref{lem:densities}
agree at $d/r=c_k$, where their common value is $(kx_k)^k$.
As explained in Section~\ref{sec:outline}, we need the following
uniform stability result at $x_k$ to identify the extremal
construction by independent sampling.

\begin{proposition}\label{prop:iid}
For every $\varepsilon>0$ there is a $\delta>0$ such that the
following holds for all $k\geq2$. Let $U_1,\ldots,U_k$ be
independent and uniform on $(0,1)$. For a nonincreasing function
$v:(0,1)\to[0,1]$, let $E=\{\sum_{i=1}^k v(U_i)\geq1\}$ and put
\[
 H_C=\{\max_i U_i\leq kx_k\}
 \qquad\text{and}\qquad H_S=\{\min_i U_i\leq x_k\}.
\]
If $\int_0^1v\leq x_k$ and $\prob(E)\geq(kx_k)^k-\delta$, then
\[
 \min\{\prob(E\setminus H_C),\prob(E\setminus H_S)\}\leq\varepsilon.
\]
\end{proposition}

Taking $v=\mathbf1_{(0,kx_k]}/k$ gives $E=H_C$, while
$v=\mathbf1_{(0,x_k]}$ gives $E=H_S$. Both functions have integral
$x_k$ and both events have probability $(kx_k)^k$ by~\eqref{eq:cross}.
We prove Proposition~\ref{prop:iid} in Sections~\ref{sec:iid}
and~\ref{sec:local}. We first check that the density required
there agrees with the densities at both $n_0$ and $n_0+1$ up
to an error uniform in $k$.

\begin{lemma}\label{lem:two-sizes}
Let $k\geq2$ and $x_k=1/(k+c_k)$ be given by~\eqref{eq:cross}.
Then $0.45<c_k\leq1/2$ and $c_k\to-\log(1-e^{-1})\in(0.45,0.47)$
as $k\to\infty$. For all sufficiently large $r$, the largest $n_0$
for which $\rho_1\geq\rho_2$ satisfies $rk\leq n_0<rk+r$.
For $n=rk+d\in\{n_0,n_0+1\}$, we have, uniformly in $k$,
\[
 \frac dr=c_k+O(1/r)\qquad\text{and}\qquad
 \rho_i=(kx_k)^k+O(1/r)\quad(i=1,2).
\]
\end{lemma}

\begin{proof}
The bounds on $c_k$ follow from Lemma~\ref{lem:cross-c}\,\textup{(i)}.
As $k\to\infty$, we have
$1=(1+c_k/k)^k-(1-(1-c_k)/k)^k=e^{c_k}(1-e^{-1})+o(1)$,
which gives the limit.

The difference between the two main terms in Lemma~\ref{lem:densities} is
$f(u)=(k/(k+u))^k-1+(1-1/(k+u))^k$, where $u=d/r$.
We have $f(c_k)=0$. For $0\leq u\leq1$,
\[
 -f'(u)=\left(\frac{k}{k+u}\right)^{k+1}
 \left(1-\frac{(k+u-1)^{k-1}}{k^k}\right)
 \geq e^{-1}\frac{k}{k+1}\left(1-\frac1k\right)\geq\frac1{3e}.
\]
Hence $f(0)$ and $-f(1)$ are bounded away from zero uniformly
in $k$. By Lemma~\ref{lem:densities}, for all sufficiently large $r$ we
have $rk\leq n_0<rk+r$.

Take $n=rk+d\in\{n_0,n_0+1\}$, so that $0\leq d\leq r$.
Fix an $(r-1)$-set in $[n_0]$. The size of its
cover family increases by at most $\binom{n_0}{k-1}$ when we add
$n_0+1$, since every new member contains that point. The clique
size lies between the two sizes of the cover family. Thus
\[
 \frac{|d/r-c_k|}{3e}\leq|f(d/r)|
 \leq|\rho_1-\rho_2|+O(1/r)
 \leq\frac{\binom{n_0}{k-1}}{\binom{n_0}k}+O(1/r)=O(1/r).
\]
The first main term in Lemma~\ref{lem:densities} has derivative of
absolute value at most one and equals $(kx_k)^k$ at $c_k$.
Thus $\rho_1=(kx_k)^k+O(1/r)$, and $|\rho_1-\rho_2|=O(1/r)$
gives the same estimate for $\rho_2$.
\end{proof}

\subsection{From the reduced family to the original family}\label{sub:transfer}

We separate the two uses of stability. The first lemma concerns
only the last family. We state it with $d/r=c_j+o(1)$ since
the reduction preserves $d$ but changes the uniformity.

\begin{lemma}\label{lem:end}
Let $r\to\infty$, $2\leq j\leq r^{1/8}$ and $d/r=c_j+o(1)$.
Suppose that $\mathcal H\subseteq\binom{[rj+d]}j$ is shifted,
$\nu(\mathcal H)<r$ and $\rho(\mathcal H)\geq(jx_j)^j-o(1)$.
Then for some $\mathcal T\in\{\mathcal C_{[rj-1]},\mathcal S_{[r-1]}\}$
we have $\rho(\mathcal H\setminus\mathcal T)=o(1)$ and
$\rho(\mathcal H)=(jx_j)^j+o(1)$.
\end{lemma}

In the second lemma $\mathcal H$ must be obtained by the procedure
in Section~\ref{sub:iteration}. We use the injections
chosen in Step A and undo the shifts in Step B. Recall that
$\Delta_C$ and $\Delta_S$ are the two minima defined in
Section~\ref{sec:nonshift}.

\begin{lemma}\label{lem:reverse}
Let $r\to\infty$, $k\geq2$ and $n=rk+d\in\{n_0,n_0+1\}$.
Suppose that $\mathcal F\subseteq\binom{[n]}k$ is shifted,
$\nu(\mathcal F)<r$ and $\rho(\mathcal F)\geq\max\{\rho_1,\rho_2\}$.
Let $\mathcal H$ be obtained from $\mathcal F$ as in
Lemma~\ref{lem:iterate}.
\begin{itemize}
\item[\rm(i)] If $\Delta_C(\mathcal H)=o(1)$, then $\Delta_C(\mathcal F)=o(1)$.
\item[\rm(ii)] If $\Delta_S(\mathcal H)=o(1)$, then $\Delta_S(\mathcal F)=o(1)$.
\end{itemize}
\end{lemma}

We defer the proofs of Lemmas~\ref{lem:end} and~\ref{lem:reverse}
to Sections~\ref{sub:sampling} and~\ref{sub:reversal}, respectively.

\pdfbookmark[3]{Proof of Proposition \ref{prop:crossing}}{crossingProof}
\begin{proof}[Proof of Proposition~\ref{prop:crossing}]
Suppose that there is a sequence of shifted counterexamples with
$r\to\infty$ and $n\in\{n_0,n_0+1\}$. Thus each
$\mathcal F\subseteq\binom{[n]}k$ satisfies $\nu(\mathcal F)<r$
and $\rho\geq\max\{\rho_1,\rho_2\}$, but
$\mathcal F\notin\{\mathcal C_{[rk-1]},\mathcal S_{[r-1]}\}$.
By Lemma~\ref{lem:two-sizes}, $0.4r\leq d\leq0.6r$ for all
sufficiently large $r$. Apply Lemma~\ref{lem:iterate} to
$\mathcal F$, obtaining a shifted family
$\mathcal H\subseteq\binom{[rj+d]}j$ with $2\leq j\leq r^{1/8}$
and $\nu(\mathcal H)<r$.

We check the two estimates in Lemma~\ref{lem:end}. Whenever
$j<k$, we have $k>j>r^{1/8}/2$. Thus $c_j$ and $c_k$ both tend
to $-\log(1-e^{-1})$ and $(jx_j)^j$ and $(kx_k)^k$ both tend
to $1-e^{-1}$. It follows from Lemmas~\ref{lem:two-sizes}
and~\ref{lem:iterate}\,\textup{(iii)} that, also allowing $j=k$,
\[
 d/r=c_j+o(1)\qquad\text{and}\qquad
 \rho(\mathcal H)=\rho(\mathcal F)+o(1)\geq(jx_j)^j-o(1).
\]
Apply Lemma~\ref{lem:end} and pass to a subsequence on which the
construction is always a clique or always a cover family.
By Lemma~\ref{lem:reverse}, the corresponding minimum for
$\mathcal F$ is $o(1)$. Since $\mathcal F$ is shifted, the minimum
is attained at $[rk-1]$ or $[r-1]$, respectively, by
Lemma~\ref{lem:shifts}\,\textup{(i)}.

To apply Lemma~\ref{lem:shift}, note that $\rho_1$ and $1-\rho_2$
are bounded away from zero by Lemma~\ref{lem:two-sizes}, since
$(kx_k)^k\geq e^{-1/2}$ and $(1-x_k)^k\geq(1-1/k)^k\geq1/4$.
In the clique case $\rho\geq\rho_1$ gives
\[
 \frac{|\mathcal C_{[rk-1]}\setminus\mathcal F|}{\binom{rk-1}k}
 =\frac{\Delta_C+\rho_1-\rho}{\rho_1}\leq\frac{\Delta_C}{\rho_1}=o(1).
\]
In the cover case we have
$|\mathcal F\setminus\mathcal S_{[r-1]}|/\binom{n-r+1}k
=\Delta_S/(1-\rho_2)=o(1)$.
Since $0.4r\leq d\leq0.6r$, Lemma~\ref{lem:shift}\,\textup{(i)}
and \textup{(ii)}, respectively, give a contradiction.
\end{proof}

\subsection{Independent sampling for the reduced family}\label{sub:sampling}

\begin{proof}[Proof of Lemma~\ref{lem:end}]
To ensure that the weights in Lemma~\ref{lem:round} have average
at most $x_j$, we enlarge the ground set to $[N]$, where
$N=\max\{rj+d,\lceil r/x_j\rceil\}$. Since $r/x_j=rj+rc_j$,
we have added only $o(r)$ isolated points, all after $rj+d$.
The family is still shifted and $N\leq rj+r$. A uniform $j$-set
in $[N]$ meets the added points with probability at most
$j(N-rj-d)/N=o(1)$. Hence
$\rho_{[N]}(\mathcal H)\geq(jx_j)^j-o(1)$.

Apply Lemma~\ref{lem:round} on $[N]$. For independent uniform
$U_1,\ldots,U_j$ on $(0,1)$, write $Y_i=\lceil NU_i\rceil$.
Put $v(t)=w_{\lceil Nt\rceil}$. Since the weights are nonincreasing
and have sum less than $r$, $v$ is nonincreasing and
$\int_0^1 v<r/N\leq x_j$. Thus we may compare the event
$A=\{\{Y_1,\ldots,Y_j\}\in\mathcal H\}$ with the event
$E=\{\sum_{i=1}^j v(U_i)\geq1\}$ in Lemma~\ref{lem:round}, which gives
\[
 \prob(E)\geq\prob(A)-\prob(A\setminus E)
 \geq \rho_{[N]}(\mathcal H)-o(1)\geq(jx_j)^j-o(1).
\]
By Proposition~\ref{prop:iid} with $j$ in place of $k$, we may
choose $H\in\{H_C,H_S\}$ so that $\prob(E\setminus H)=o(1)$.
Thus $\prob(A\setminus H)\leq\prob(A\setminus E)+\prob(E\setminus H)=o(1)$.

We now return to the ground set $[rj+d]$. Replacing $jx_j$ by
$(rj-1)/N$ in $H_C$ gives the event that all $Y_i$ lie in $[rj-1]$.
Replacing $x_j$ by $(r-1)/N$ in $H_S$ gives the event that some
$Y_i$ lies in $[r-1]$. Since $N-r/x_j=o(r)$ and $x_j\leq1/j$,
we have $Nx_j-r=o(r/j)$. Either event changes only if some $U_i$
lies between the old and new cutoffs, with probability at most
$j(j|Nx_j-r|+1)/N=o(1)$. With probability $1-o(1)$ the $Y_i$
are distinct and belong to $[rj+d]$, since
$\binom j2/N+j(N-rj-d)/N=o(1)$. Conditional on this event, they
form a uniform $j$-set in $[rj+d]$. Under this conditioning, $A$
means membership in $\mathcal H$ and the modified event means
membership in the corresponding construction $\mathcal T$. Thus
$\rho_{[rj+d]}(\mathcal H\setminus\mathcal T)=o(1)$.
Since $d/r=c_j+o(1)$ and the two main terms in
Lemma~\ref{lem:densities} have derivatives of absolute value at
most one on $[0,1]$, we have $\rho(\mathcal T)=(jx_j)^j+o(1)$.
The density assertion follows from
$(jx_j)^j-o(1)\leq\rho(\mathcal H)\leq\rho(\mathcal T)+o(1)$.
\end{proof}

\subsection{Reversing the reduction}\label{sub:reversal}

\begin{proof}[Proof of Lemma~\ref{lem:reverse}]
Fix the type of construction, a clique in \textup{(i)} and a
cover family in \textup{(ii)}. Let $j$ be the uniformity of
$\mathcal H$. If $j=k$, then $\mathcal H=\mathcal F$, so we
may restrict attention to $j<k$.

We first check that Lemma~\ref{lem:nonshift} applies at every
step, including the individual shifts. We have $k>j>r^{1/8}/2$
by Lemma~\ref{lem:iterate}\,\textup{(i)}. Hence
$d/r\to-\log(1-e^{-1})$ by Lemma~\ref{lem:two-sizes}, and in
particular $0.45r\leq d\leq0.47r$ for sufficiently large $r$.
By Lemma~\ref{lem:densities}, both constructions have density
$1-e^{-1}+o(1)$ uniformly over the uniformities from $j$ to $k$.
By hypothesis there is a construction $\mathcal T$ of the fixed
type with $\rho(\mathcal H\setminus\mathcal T)=o(1)$. Thus
\[
 1-e^{-1}-o(1)\leq\rho(\mathcal F)=\rho(\mathcal H)+o(1)
 \leq\rho(\mathcal T)+o(1)=1-e^{-1}+o(1).
\]
By Lemma~\ref{lem:iterate} every intermediate family also has
density $1-e^{-1}+o(1)$ and matching number less than $r$.

Fix $0<\gamma<1/27$ sufficiently small for Lemma~\ref{lem:nonshift}.
For large $r$ the density of each family is within $\gamma^3$
of both construction densities at its uniformity. We show by
reverse induction that the minimum of the fixed type is less
than $\gamma^2$ at every step. This holds for $\mathcal H$
by hypothesis. At each reversal it suffices to obtain an upper
bound strictly less than $\gamma$, since Lemma~\ref{lem:nonshift}
excludes the interval $[\gamma^2,\gamma]$. The minimizing set
may change at each step.

\smallskip
\noindent\emph{Reversing Step B.}
We undo the shifts one at a time, keeping the same construction
for a single reversal. At uniformity $\ell$ a shift changes
membership only for sets containing exactly one of the two points
involved, a proportion at most $2\ell/(r\ell+d)\leq2/r$. Hence
the new minimum is at most $\gamma^2+2/r<\gamma$.

\smallskip
\noindent\emph{Reversing Step A.}
Consider a pairing from $i$ to $\ell=\lceil i/2\rceil$.
Let $\mathcal A$ and $\mathcal G$ be the families just before and
after the pairing, and let $\sigma$ be the injection in
Lemma~\ref{lem:pair}. By induction, choose a construction
$\mathcal T$ of the required type with
$\rho(\mathcal G\setminus\mathcal T)<\gamma^2$. We use $\sigma$
to identify the points outside a clique or those defining a cover
family before the pairing. Their number is $d+1$ or $r-1$,
respectively, independently of the uniformity.
\begin{itemize}
\item[\rm(i)] In the clique case take $Y$ to be the $d+1$ points outside
the clique and put $\mathcal A'=\mathcal A$ and $\mathcal G'=\mathcal G$.
Then $\mathcal G'[\binom Y1]=\mathcal G\setminus\mathcal T$.
\item[\rm(ii)] In the cover case write $\mathcal T=\mathcal S_Y$ and let
$\mathcal A',\mathcal G'$ be the complements of $\mathcal A,\mathcal G$
in $\binom{[ri+d]}i$ and $\binom{[r\ell+d]}\ell$, respectively.
Now $\mathcal G'[\binom Y1]=\mathcal T\setminus\mathcal G$.
\end{itemize}
As $\rho(\mathcal G)=\rho(\mathcal T)+o(1)$, in either case
$\rho(\mathcal G'[\binom Y1])\leq\gamma^2+o(1)$.

Let $U$ be uniform on $\binom{[r\ell+d]}\ell$ and put $Z=|U\cap Y|$.
Counting the $h$-subsets of $Y$ contained in $U$ gives
$\E\binom Zh=\binom{|Y|}h\binom{\ell}h/\binom{r\ell+d}h\leq2^h/h!$
for $1\leq h\leq3$, since $|Y|\leq2r$. Thus
$\E Z^3=\E Z+6\E\binom Z2+6\E\binom Z3\leq22$.
The degree sum over $Y$ counts each $G\in\mathcal G'$ exactly
$|G\cap Y|$ times. Applying Lemma~\ref{lem:pair}, which also holds
for complements, and then H\"older's inequality, we obtain
\begin{align*}
 \rho\big(\mathcal A'[\tbinom{\sigma(Y)}1]\big)
 &\leq\frac{I(\binom{\sigma(Y)}1,\mathcal A')}{\binom{ri+d}i}
 =\frac{I(\binom Y1,\mathcal G')}{\binom{r\ell+d}\ell}+o(1)=\E\big[Z\mathbf1_{\{U\in\mathcal G'[\binom Y1]\}}\big]+o(1)\\
 &\leq(\E Z^3)^{1/3}\rho\big(\mathcal G'[\tbinom Y1]\big)^{2/3}+o(1)
 \leq3\gamma^{4/3}+o(1).
\end{align*}

In the clique case $\mathcal A'[\binom{\sigma(Y)}1]$ consists of
the members of $\mathcal A$ outside the clique on
$[ri+d]\setminus\sigma(Y)$. In the cover case this family is
$\mathcal S_{\sigma(Y)}\setminus\mathcal A$. Since
$\rho(\mathcal S_{\sigma(Y)})=\rho(\mathcal A)+o(1)$, we obtain
the same bound for $\rho(\mathcal A\setminus\mathcal S_{\sigma(Y)})$
up to $o(1)$. The error is uniform over all pairings since
the error in Lemma~\ref{lem:pair} is $O(i^{-1/5})$ and $i\geq j$.
Thus in either case the minimum is at most
$3\gamma^{4/3}+o(1)<\gamma$, completing the induction.
In particular the minimum for $\mathcal F$ is less than
$\gamma^2$ for all sufficiently large $r$. Since $\gamma$ can
be arbitrarily small, this proves the lemma.
\end{proof}

\section{Stability for sums of independent random variables}\label{sec:iid}

In this section we prove Proposition~\ref{prop:iid}. Throughout
this section and Section~\ref{sec:local}, put $x=x_k=1/(k+c_k)$,
$c=c_k$ and $q=(1-x)^k=1-(kx)^k$.

Let $U_1,\ldots,U_k$ be independent and uniform on $(0,1)$.
For a distribution $P$ on $[0,1]$, write $v$ for its nonincreasing
quantile function. Thus the $v(U_i)$ are independent with common
distribution $P$. Let $E=\{\sum_{i=1}^k v(U_i)\geq1\}$ and
$F_k(P)=\prob(E)$. Recall that $H_C=\{\max_i U_i\leq kx\}$
and $H_S=\{\min_i U_i\leq x\}$. The two distributions
\[
 C_x=(1-kx)\delta_0+kx\delta_{1/k}
 \qquad\text{and}\qquad B_x=(1-x)\delta_0+x\delta_1,
\]
where $\delta_z$ denotes unit mass at $z$, give $E=H_C$ and $E=H_S$,
respectively, up to events of probability zero.

As $k\to\infty$, both $C_x$ and $B_x$ converge weakly to $\delta_0$.
Yet $H_C\setminus H_S$ is the event that
all the $U_i$ belong to $(x,kx]$, so
\[
 \prob(H_C\setminus H_S)
 =((k-1)x)^k=(1-q)(1-1/k)^k\longrightarrow(1-e^{-1})e^{-1}.
\]
Thus weak convergence alone does not distinguish the two
constructions. We compare $E$ with $H_C$ and $H_S$ using the same
uniform random variables $U_1,\ldots,U_k$.

For fixed $k$, the characterization of the maximizing distributions
in part~\textup{(i)} of the following lemma suffices by compactness.
When $k$ tends to infinity, we shall also need to determine the
structure of local maximizers whose values approach the maximum.
We prove both parts together in Section~\ref{sub:localmax}.

\pdfbookmark[2]{Local maxima and the two extremal distributions}{localDistributions}
\begin{lemma}\label{lem:local}
Consider $F_k$ on the space of probability distributions on
$[0,1]$ of mean $x$, with the weak topology.
\begin{itemize}
\item[\rm(i)] For every $k\geq2$, the maximum of $F_k$ is $1-q$,
attained only by $C_x$ and $B_x$.
\item[\rm(ii)] Along any sequence with $k\to\infty$, if $P=P_k$
is a local maximizer of $F_k$ and $F_k(P)\geq1-q-o(1)$, then
\[
 \min\{\prob(E\setminus H_C),\prob(E\setminus H_S)\}=o(1).
\]
\end{itemize}
\end{lemma}

A distribution for which $F_k(P)$ is close to its maximum need
not satisfy the first variation condition used in the proof of
Lemma~\ref{lem:local}. To obtain a local maximizer, we maximize
$F_k(P)$ subject to lower bounds on both $\prob(E\setminus H_C)$
and $\prob(E\setminus H_S)$. We use the next two lemmas to show
that the maximum is attained and that, if its value is $1-q-o(1)$
as $k\to\infty$, both constraints hold strictly at every maximizing
distribution for all sufficiently large $k$.

\begin{lemma}\label{lem:usc}
For fixed $k$ and any measurable $B\subseteq(0,1)^k$,
$\prob(E\cap B)$ is upper semicontinuous in $P$ in the weak
topology. In particular $F_k$ attains its maximum over all
probability distributions on $[0,1]$ of mean $x$.
\end{lemma}

\begin{proof}
Suppose $P_n$ converges weakly to $P$ and write $v_n$ for the
nonincreasing quantile function of $P_n$. At each continuity
point $u$ of $v$, we have $v_n(u)\to v(u)$. Indeed, choose
continuity points of the distribution function of $P$ on either
side of $v(u)$, arbitrarily close to it. The probabilities that
an observation from $P$ exceeds these points are strictly larger
and strictly smaller than $u$, respectively, by continuity of
$v$ at $u$. The same holds for $P_n$ for large $n$ by weak
convergence, so $v_n(u)$ lies between the two points.

As $v$ has at most countably many discontinuities, the sums
$\sum_{i=1}^k v_n(U_i)$ converge almost surely to $\sum_{i=1}^k v(U_i)$.
Wherever the limit is less than one, the approximating sums
are eventually less than one. Thus by Fatou's lemma,
\[
 \prob(B\setminus E)\leq
 \liminf_{n\to\infty}\prob\left(B\cap
 \left\{\sum_{i=1}^k v_n(U_i)<1\right\}\right).
\]
Subtracting from $\prob(B)$ gives upper semicontinuity.
Taking $B=(0,1)^k$ gives this property for $F_k$.
The space of probability distributions on $[0,1]$ is weakly
compact. Since the mean is continuous, the distributions of
mean $x$ form a compact subset, on which $F_k$ attains its maximum.
\end{proof}

For large $k$ we must rule out equality in either constraint.
We do this by reversing the passage from sets to independent
observations in Lemma~\ref{lem:end}. A discretization of the
event $E$ gives a family to which Lemma~\ref{lem:nonshift} applies.
The density bound used in its proof is Lemma~\ref{lem:weak},
which we proved without Proposition~\ref{prop:iid}.

\pdfbookmark[2]{From independent observations to sets}{eventGap}
\begin{lemma}\label{lem:event-gap}
Fix a sufficiently small $\gamma>0$. Suppose that along a sequence
with $k\to\infty$, $P=P_k$ has mean $x=x_k$,
$F_k(P)=1-q+o(1)$ and
$\prob(E\setminus H)\geq\gamma/2$ for both $H=H_C,H_S$.
Then for all sufficiently large $k$ along this sequence,
$\prob(E\setminus H)>3\gamma/4$ for both $H=H_C,H_S$.
\end{lemma}

\begin{proof}
We approximate $E$ by a shifted family to which we can apply
Lemma~\ref{lem:nonshift}. Take $r=k^3$ and
$N=\lfloor(r-2)/x\rfloor=rk+d$. Since $1/x=k+c_k$, we have
$d/r=c_k+O(k/r)\to-\log(1-e^{-1})$ by Lemma~\ref{lem:two-sizes}.
Set $v(0)=1$ and $w_i=v((i-1)/N)$ for $i\in[N]$.
By monotonicity, $w_i\leq N\int_{(i-2)/N}^{(i-1)/N}v(t)\,dt$
for $i\geq2$. Hence $\sum_i w_i\leq 1+Nx<r$, and the family
\[
 \mathcal F=\left\{F\in\binom{[N]}k:\sum_{i\in F}w_i\geq1\right\}
\]
is shifted, since the weights are nonincreasing. A matching of
size $r$ would have total weight at least $r$, so $\nu(\mathcal F)<r$.

Put $Y_i=\lceil NU_i\rceil$. Replacing $v(U_i)$ by $w_{Y_i}$
can only enlarge $E$. The increase in probability is at most $k/N$.
Indeed, unless some $U_i\leq1/N$, we have $w_{Y_i}\leq v(U_i-1/N)$
for all $i$, so translation by $-1/N$ in each coordinate maps the
part of the enlarged event with $\min_i U_i>1/N$ into $E$ and
preserves volume.
The $Y_i$ are distinct with probability at least $1-\binom k2/N$,
and conditional on this event they form a uniform $k$-set on $[N]$.
Since $Nx=r+O(1)$, replacing $kx$ by $(rk-1)/N$ in $H_C$ and
$x$ by $(r-1)/N$ in $H_S$ changes either event on a set of
probability $O(k^2/N)=o(1)$.

For $H=H_C$ let $\mathcal T=\mathcal C_{[rk-1]}$, and for $H=H_S$
let $\mathcal T=\mathcal S_{[r-1]}$. Conditional on distinctness,
the modified events $E$ and $H$ are precisely the events that
$\{Y_1,\ldots,Y_k\}$ belongs to $\mathcal F$ and to $\mathcal T$,
respectively. Conditioning changes each probability by at most
$\binom k2/N$. In particular $\rho=\rho(\mathcal F)=F_k(P)+o(1)$
and $\rho(\mathcal T)=1-q+o(1)$. Applying the same estimates to
the difference of the events gives
\[
 \left|\rho(\mathcal F\setminus\mathcal T)-\prob(E\setminus H)\right|
 \leq\frac{\binom k2}N+\frac kN+\frac{k(k|Nx-r|+1)}N=o(1).
\]

Since $\mathcal F$ is shifted, the two choices of $\mathcal T$
attain the minima $\Delta_C$ and $\Delta_S$ by
Lemma~\ref{lem:shifts}\,\textup{(i)}. Both minima are at least
$\gamma/2-o(1)>\gamma^2$. For large $k$, $0.45<d/r<0.47$ and
$|\rho-\rho(\mathcal T)|<\gamma^3$ for both constructions, since
$F_k(P)=1-q+o(1)$. Thus Lemma~\ref{lem:nonshift}\,\textup{(i)}
and \textup{(ii)} give $\rho(\mathcal F\setminus\mathcal T)>\gamma$
in both cases. It follows that $\prob(E\setminus H)>\gamma-o(1)>3\gamma/4$,
as required.
\end{proof}

\pdfbookmark[2]{Proof of Proposition \ref{prop:iid}}{stabilityProof}
\begin{proof}[Proof of Proposition~\ref{prop:iid}]
We may assume $\int_0^1v=x$. Indeed, if $\int_0^1v<x$, we can
increase the integral to $x$ by taking a convex combination of
$v$ and the constant function one. This preserves monotonicity
and can only enlarge $E$, while $H_C$ and $H_S$ are unchanged.
Let $P$ be the distribution of $v(U_1)$. Since $v$ is
nonincreasing, it agrees almost everywhere with the nonincreasing
quantile function of $P$.

Suppose the proposition fails. By Lemma~\ref{lem:local}\,\textup{(i)},
$F_k(P)\leq1-q$. Thus for some fixed $\varepsilon>0$ there is a
sequence of distributions of mean $x=x_k$, with $k$ possibly
varying, for which $F_k(P)=1-q-o(1)$ and
$\prob(E\setminus H)\geq\varepsilon$ for both $H=H_C,H_S$.

Choose $0<\gamma<\varepsilon$ sufficiently small for
Lemma~\ref{lem:event-gap}. For each $k$ in this sequence we
maximize $F_k(P)$ over distributions of mean $x$ subject to
\[
 \prob(E\setminus H_C)\geq\gamma/2
 \qquad\text{and}\qquad
 \prob(E\setminus H_S)\geq\gamma/2.
\]
The admissible class is nonempty. By Lemma~\ref{lem:usc} with
$B=(0,1)^k\setminus H$, each constraint defines a closed subset
of the compact space of distributions of mean $x$. Hence $F_k$
attains its maximum on this class.

Let $P$ now denote a maximizing distribution. For each fixed $k$,
neither $C_x$ nor $B_x$ satisfies both constraints. Thus the
maximum is strictly less than $1-q$ by
Lemma~\ref{lem:local}\,\textup{(i)}. Since it is at least
$1-q-o(1)$ along our sequence, we have $k\to\infty$.

We show that $P$ is a local maximizer among all distributions
of mean $x$. By Lemma~\ref{lem:event-gap}, for large $k$ we
have $\prob(E\cap H)<F_k(P)-3\gamma/4$ for both $H=H_C,H_S$.
By Lemma~\ref{lem:usc} with $B=H$, both intersection probabilities
remain below $F_k(P)-\gamma/2$ in some neighborhood of $P$.
If a distribution of mean $x$ in this neighborhood gave a
larger probability of $E$, subtracting either intersection
probability would give more than $\gamma/2$. This contradicts
the choice of $P$. Thus $P$ is a local maximizer, contrary to
Lemma~\ref{lem:local}\,\textup{(ii)}.
\end{proof}

\section{Local maxima of the tail probability}\label{sec:local}

To prove Lemma~\ref{lem:local}, we adapt the arguments of Chi,
Sun and Wang~\cite[Sections~3--6]{CSW} to local maximizers of
the tail probability. The main difficulty in part~\textup{(ii)}
is that the gap between $1-q$ and $F_k(P)$ may tend to zero
arbitrarily slowly.

Let $P$ be a local maximizer of $F_k$ among distributions on
$[0,1]$ of mean $x=x_k$.
Recall that $x=1/(k+c)$, where $c=c_k$, and put $a=kx$ and
$q=(1-x)^k=1-a^k$. For the nonincreasing quantile function $v$
of $P$, let $X_i=v(U_i)$ and put $S_j=X_1+\cdots+X_j$.
We call $E=\{S_k\geq1\}$ a success and $S_k<1$ a failure.

To estimate the variance of $S_k$ conditional on failure,
we shall compare the probability of failure after deleting one
observation with the expected shortfall $\E(1-S_k)_+$ before
deletion. We need this comparison for fixed $k$ and also when
$k\to\infty$ and $\E[1-S_k\mid S_k<1]=O(1/k)$. In both cases a
lower bound on the mass at zero suffices in place of local
maximality.

\begin{lemma}\label{lem:deletion}
Let $P$ be a distribution on $[0,1]$ of mean $x$ such that
$P\notin\{C_x,B_x\}$ and $P\{0\}\geq1-a$. Put
\[
 y=\frac{\prob(S_{k-1}<1)}q-1
 \qquad\text{and}\qquad
 z=\frac{\E(1-S_k)_+}{qx}.
\]
\begin{itemize}
\item[\rm(i)] If $F_k(P)\geq1-q$, then $k\geq6$, $z>4.3$ and
$(z-1)y>0.95$.
\item[\rm(ii)] Suppose that $k\to\infty$, $F_k(P)\geq1-q-o(1)$,
$\prob(E\setminus H_C)\geq\varepsilon$ for some fixed
$\varepsilon>0$ and $z=O(1)$. Then $
 \liminf z>4.3$ and $\liminf (z-1)y>0.95$.
\end{itemize}
\end{lemma}

We defer the proof of Lemma~\ref{lem:deletion} to Section~\ref{sub:deletion}.

\subsection{The structure of a local maximizer}\label{sub:localmax}

\begin{proof}[Proof of Lemma~\ref{lem:local}]
Suppose that one of the two assertions fails. Write
$p=\prob(S_k<1)$ and $\delta=1-a=cx$.
\begin{itemize}
\item[\rm(i)] If the first assertion fails, then for some fixed
$k$ there is a maximizer $P\notin\{C_x,B_x\}$ with $p\leq q$,
by Lemma~\ref{lem:usc} and $F_k(C_x)=F_k(B_x)=1-q$.
\item[\rm(ii)] If the second assertion fails, we have a sequence
of local maximizers $P$ with $k\to\infty$ and $p\leq q+o(1)$.
Passing to a subsequence, we may assume that for some fixed
$\varepsilon>0$,
\[
 \prob(E\setminus H_C)\geq\varepsilon
 \qquad\text{and}\qquad
 \prob(E\setminus H_S)\geq\varepsilon.
\]
\end{itemize}
In either case $P$ is a local maximizer distinct from $C_x$
and $B_x$. For the sequence in \textup{(ii)}, we shall use the
first lower bound when applying Lemma~\ref{lem:deletion} and the
second when counting successes with all observations in the
lower interval of Claim~\ref{cl:intervals}.

Each summand has mean $x$. Thus Lemma~\ref{lem:cap}\,\textup{(ii)}
with $t=\delta$ gives $p\geq c/(1+c)>1/4$, since $0.45<c\leq1/2$ by
Lemma~\ref{lem:cross-c}\,\textup{(i)}. Put
\[
 r_0=\E[1-S_k\mid S_k<1]\qquad\text{and}\qquad
 v_f=\operatorname{Var}(S_k\mid S_k<1).
\]
To apply Lemma~\ref{lem:deletion}, we first show that
$P\{0\}\geq1-a$. The atom at zero allows us to perturb $P$
while preserving its mean. We use the resulting first variation
condition to estimate $v_f$.

\begin{claim}\label{cl:variation}
There is an $M\in(x,1]$ such that, with $D=M-x$, the following hold.
\begin{itemize}
\item[\rm(i)] We have $P\{0\}\geq1-a$.
\item[\rm(ii)] We have $X_1\leq M$ almost surely and
\[
 \prob(S_{k-1}<1-z)=\frac{p(M-z)}D
 \qquad\text{for }P\text{-almost every }z.
\]
Conditional on failure, $X_1$ has distribution $(M-z)P(dz)/D$.
\item[\rm(iii)] We have $\delta<r_0\leq M$ and
\[
 \operatorname{Var}S_k=D(r_0-\delta)
 \qquad\text{and}\qquad v_f\leq(r_0-\delta)(M-r_0).
\]
\end{itemize}
\end{claim}

\begin{proof}[Proof of Claim~\ref{cl:variation}]
\textup{(i)} For $0<t<1/k$, we replace each observation by
$g_t(X_i)=\min\{1,(X_i-t)_+/(1-kt)\}$. If $S_k\geq1$, the new sum
is still at least one, since either some $g_t(X_i)=1$ or the new
sum is at least $(S_k-kt)/(1-kt)$.

Suppose $P\{0\}<\delta$. Since $\min\{X_1,t\}/t$ is bounded by
one and converges to $\mathbf1_{\{X_1>0\}}$ as $t\downarrow0$, we have
\[
 m_t=\E g_t(X_1)\leq\frac{x-\E\min\{X_1,t\}}{1-kt}
 =x+t\big(kx-\prob(X_1>0)\big)+o(t)<x
\]
for all sufficiently small $t>0$.

To restore the mean, we independently replace each $g_t(X_i)$
by one with probability $(x-m_t)/(1-m_t)$. The new sum is at least
one whenever $S_k\geq1$ or at least one replacement is made.
Since $p>0$, the probability of success strictly increases.
As $t\downarrow0$ the new common distribution converges weakly to
$P$, contradicting local maximality. Hence $P\{0\}\geq\delta$.

\textup{(ii)} For $z\in[0,1]$, let
$h(z)=\prob(S_{k-1}\geq1-z)$ be the probability of success
when the last observation is fixed at $z$. To add mass $t$ at
$z$ while preserving the mean, we subtract $(tz/x)P$ and adjust
the mass at zero. Since $P\{0\}>0$, the resulting measure
$P_t=(1-tz/x)P+t\delta_z+t(z/x-1)\delta_0$ is a probability
distribution for small $t>0$. In the expansion of $F_k(P_t)$ the
linear term comes from varying one of the $k$ factors in the product
measure. All $k$ contributions are equal, so local maximality gives
\[
 0\geq\left.\frac1k\frac{d}{dt}F_k(P_t)\right|_{t=0}
 =h(z)-h(0)-\frac zx\big(1-p-h(0)\big).
\]

The right side integrates to zero with respect to $P$, since
$\E h(X_k)=1-p$. Thus equality holds for $P$-almost every $z$.
Taking $z=1$ in the inequality gives
$1-p-h(0)\geq x(1-h(0))>0$. Put
$M=x(1-h(0))/(1-p-h(0))$ and $D=M-x$. Then $x<M\leq1$.
Since $D=xp/(1-p-h(0))$, equality in the first variation gives
the desired formula for $\prob(S_{k-1}<1-z)$. Its nonnegativity
gives $X_1\leq M$ almost surely. By independence and symmetry,
the conditional law of $X_1$ on failure is
$\prob(S_{k-1}<1-z)P(dz)/p=(M-z)P(dz)/D$.

\textup{(iii)} For $X$ with distribution $P$, part~\textup{(ii)} gives
\[
 1-r_0=\E[S_k\mid S_k<1]
 =\frac{k\E[X(M-X)]}D=kx-\frac{k\operatorname{Var}X}D,
\]
which gives the identity. For the inequality put $g(z)=\E(1-S_{k-1}-z)_+$
and let $X'$ be an independent copy of $X$. For $0\leq y<z$,
the integrands defining $g(y)$ and $g(z)$ agree when $S_{k-1}\geq1$
and differ by at most $z-y$ otherwise. Thus
$0\leq g(y)-g(z)\leq(z-y)(1-h(0))=(z-y)pM/D$ by part~\textup{(ii)}
at zero. On failure we have $S_k-kx=\delta-(1-S_k)$. Conditioning
on one observation at a time and using the bound on $g(y)-g(z)$,
we obtain
\begin{align*}
 p\big(v_f+r_0(r_0-\delta)\big)
 &=-\E[(S_k-kx)(1-S_k)_+]=-k\operatorname{Cov}(X,g(X))\\
 &=\frac k2\E[(X-X')(g(X')-g(X))]\\
 &\leq\frac{kpM}{2D}\E(X-X')^2
 =\frac{pM}D\operatorname{Var} S_k=pM(r_0-\delta).
\end{align*}
Thus $v_f\leq(r_0-\delta)(M-r_0)$. As $P$ has positive mean and an
atom at zero, $\operatorname{Var}S_k>0$. The variance identity
gives $r_0>\delta$, whence $r_0\leq M$.
\end{proof}

By Claim~\ref{cl:variation}\,\textup{(iii)}, to bound $v_f$ it
suffices to show that $r_0$ is close to $M$. Since $P\{0\}>0$,
taking $z=0$ in Claim~\ref{cl:variation}\,\textup{(ii)} gives
\[
 \prob(S_{k-1}<1)-\prob(S_k<1)=\frac{px}{D}.
\]
Thus we can estimate $D$ by considering the increase in the
probability of failure after deleting one observation. When
$kr_0\to\infty$, we have $D\geq r_0-x$ and hence $x/D\to0$.
The increase may then be smaller than the error in $p\leq q+o(1)$.
In this case we vary the common distribution of all $k$ observations
and estimate the resulting change in the probability of failure
using Lemma~\ref{lem:cap}\,\textup{(i)}.

\begin{claim}\label{cl:local-gap}
We have $k\geq6$, $D>3.3x$ and $M-r_0<D/20$. For the sequence
in Lemma~\ref{lem:local}\,\textup{(ii)}, these inequalities hold
for all sufficiently large $k$.
\end{claim}

\begin{proof}[Proof of Claim~\ref{cl:local-gap}]
In the case $k\to\infty$, if the claim fails along a subsequence,
we can pass to a further subsequence on which $kr_0$ is bounded
or tends to infinity. Thus it suffices to consider the
following two cases.

\smallskip
\noindent\emph{Case 1. Either $k$ is fixed or $kr_0$ is bounded.}
In the notation of Lemma~\ref{lem:deletion},
$y=\prob(S_{k-1}<1)/q-1$ and $z=pr_0/(qx)$, since
$\E(1-S_k)_+=pr_0$. By Claim~\ref{cl:variation}\,\textup{(i)},
$P\{0\}\geq1-a$. For fixed $k$, Lemma~\ref{lem:deletion}\,\textup{(i)}
applies since $p\leq q$. If $k\to\infty$, then $z=O(1)$
since $1/x=k+c$ and $q$ is bounded away from zero. As
$\prob(E\setminus H_C)\geq\varepsilon$ and $p\leq q+o(1)$,
we can apply Lemma~\ref{lem:deletion}\,\textup{(ii)}.

Thus $k\geq6$, and $z$ and $(z-1)y$ exceed $4.3$ and
$0.95$, respectively, by amounts bounded away from zero.
Evaluating the identity of Claim~\ref{cl:variation}\,\textup{(ii)}
at the atom at zero gives $q(1+y)=pM/D=p(1+x/D)$.
We have $z=O(1)$ in this case and $y=O(1)$ since $0\leq y+1\leq1/q$.
Using $p\leq q+o(1)$, we obtain
\[
 r_0/x=qz/p\geq z-o(1)
 \qquad\text{and}\qquad
 x/D=q(1+y)/p-1\geq y-o(1),
\]
where the error terms are zero for fixed $k$. Since $r_0\leq M$ by
Claim~\ref{cl:variation}\,\textup{(iii)}, the first bound gives
$D/x\geq r_0/x-1>3.3$. In particular $x/D$ is bounded. Hence
\[
 \frac{M-r_0}D=1-\left(\frac{r_0}x-1\right)\frac xD
 \leq1-(z-1)y+o(1)<\frac1{20}
\]
as required.

\smallskip
\noindent\emph{Case 2. Both $k$ and $kr_0$ tend to infinity.}
Here $x=o(r_0)$ and $D\geq r_0-x$, so $D/x\to\infty$. Put
$\tau=(r_0-\delta)/D$. By $r_0\leq M$ we have
$\tau\leq1+(x-\delta)/D=1+o(1)$. Since
$(M-r_0)/D=1-\tau+(x-\delta)/D$, it suffices to prove
$\liminf\tau\geq1$. We shall decrease the mean of the sum by $t(r_0-\delta)$
and estimate the change in the probability of failure in two ways.

For $0<t<1$, we sample the $k$ observations independently, each
from $P$ with probability $1-t$ and from the conditional law of
$X_1$ given $S_k<1$ with probability $t$. Write $\prob_t$ and
$\E_t$ for probability and expectation under this product law,
and $p_t$ and $r_t$ for the corresponding failure probability
and conditional mean shortfall. By symmetry the conditional law
has mean $(1-r_0)/k$, so $1-\E_t S_k=\delta+t(r_0-\delta)$.
By Claim~\ref{cl:variation}\,\textup{(ii)} its density with respect to $P$ at $z$ is
$(M-z)/D$. Hence the product law has density
$L_t=\prod_{i=1}^k(1+t(x-X_i)/D)$ with respect to the original law.

The products indexed by distinct subsets of $[k]$ in the expansion
of $L_t$ are orthogonal, since a factor of mean zero occurs just
once in their product. Each $(x-X_i)/D$ has variance $\tau/k$
by Claim~\ref{cl:variation}\,\textup{(iii)}. Summing over subsets of size at least two gives
\[
 \E\left(L_t-1-t\frac{kx-S_k}{D}\right)^2
 =\sum_{i=2}^k\binom ki(t^2\tau/k)^i
 \leq e^{t^2\tau}-1-t^2\tau=O(t^4\tau^2).
\]
On integrating over $S_k<1$, the linear term contributes $pt\tau$
since $\E[kx-S_k\mid S_k<1]=r_0-\delta$. By Cauchy--Schwarz the other
nonconstant terms contribute $O(t^2)$ in total. Hence
$p_t=p(1+t\tau)+O(t^2)$.

Including the linear term in the second moment gives
$\E(L_t-1)^2=O(t^2\tau)$. Applying Cauchy--Schwarz again, we have
\begin{align*}
 |p_tr_t-pr_0|^2
 &=\big|\E[(L_t-1)(1-S_k)_+]\big|^2\leq \E(L_t-1)^2\,\E(1-S_k)^2\\
 &
 =O(t^2\tau)\big(\delta^2+D(r_0-\delta)\big)=O(t^2r_0^2),
\end{align*}
since $\tau D=r_0-\delta$, $\tau=O(1)$ and $\delta<r_0$.
Together with $p>1/4$ this gives $r_t=r_0(1+O(t))$ uniformly for
small $t$.

Fix such a $t$. For large $k$ we have $r_t>x$ and $\E_t X_i\leq x$.
We apply Lemma~\ref{lem:cap}\,\textup{(i)} with threshold one and $x$ as the upper
bound on the individual means. The exponent
is nonnegative since the conditional mean on failure is at most
the unconditional mean. Using $\log(1-u)\geq-u/(1-u)$, we obtain
\begin{align*}
 \log p+t\tau+O(t^2)=\log p_t
 &\geq\frac{r_t-\delta-t(r_0-\delta)}x\log(1-x/r_t)\geq-1+\frac{\delta+t(r_0-\delta)-x}{r_t-x}.
\end{align*}

Since $q\to e^{-1}$ and $p\leq q+o(1)$, we have $\log p\leq-1+o(1)$.
Dividing the numerator and denominator of the last fraction by $r_0$
gives $(t+o(1))/(1+O(t)+o(1))=t+O(t^2)+o(1)$, since $x=o(r_0)$.
Taking $k\to\infty$ first gives $\liminf\tau\geq1-O(t)$. Letting
$t\downarrow0$, we obtain $\tau\to1$ and hence $(M-r_0)/D\to0$.
This proves the claim.
\end{proof}

We now use the variance bound to separate the support of $P$
into two intervals. By counting failures with zero or one
observation in the upper interval, we shall obtain a lower bound
on the probability of success given that all observations lie
in the lower interval.

Since $k\geq6$ by Claim~\ref{cl:local-gap},
Lemma~\ref{lem:cross-c}\,\textup{(i)} gives
$0.45<c<1/2$ and $1/3<q<e^{-1}$. In particular $a=k/(k+c)>12/13$.
Recall that $p\leq q$ for fixed $k$ and $p\leq q+o(1)$ along
the sequence. Thus we may take $p\leq1.0001q<3/8$ in both cases.

We use Shevtsova's Berry--Esseen bound~\cite[Theorem~1]{Shevtsova}
twice, first to show that the upper interval has positive probability
and later to bound the variance of the sum of observations in the
lower interval.
Let $Z_1,\ldots,Z_n$ be independent copies of a centered random
variable $Z$ with $\E|Z|^3<\infty$, where $n\geq2$ and
$\sigma^2=n\E Z^2>0$. For every real $y$ we have
\begin{equation}\label{eq:normal-error}
 \left|\prob\left(\sum_{i=1}^n Z_i<y\sigma\right)-\Phi(y)\right|
 \leq0.3328\left(\frac{n\E|Z|^3}{\sigma^3}
                      +\frac{0.429}{\sqrt n}\right),
\end{equation}
where $\Phi$ is the standard normal distribution function.
The bound holds for strict inequalities by continuity of $\Phi$.

\begin{claim}\label{cl:intervals}
We have $v_f<0.056D^2$. Almost surely $X_1$ lies in one of
the intervals $[0,x+D/14]$ and $(x+17D/20,M]$, each of which
has positive probability.
\end{claim}

\begin{proof}[Proof of Claim~\ref{cl:intervals}]
By Claim~\ref{cl:local-gap}, $r_0>x+0.95D>(M+\delta)/2$.
Since $(r_0-\delta)(M-r_0)$
decreases for $r_0>(M+\delta)/2$, Claim~\ref{cl:variation}\,\textup{(iii)}
gives
\[
 \frac{v_f}{D^2}\leq\frac{(r_0-\delta)(M-r_0)}{D^2}
 <\frac1{20}\left(0.95+\frac{(1-c)x}D\right)
 <\frac1{20}\left(0.95+\frac{0.55}{3.3}\right)<0.056.
\]
Suppose the identity in Claim~\ref{cl:variation}\,\textup{(ii)}
holds at $z=x+bD$ with $1/14\leq b\leq17/20$.
Since $1-S_k>z$ implies $S_{k-1}<1-z$, applying Cantelli's
inequality to $1-S_k$ conditional on $S_k<1$ gives
\[
 b=1-\frac{\prob(S_{k-1}<1-z)}p
 \leq\prob(1-S_k\leq z\mid S_k<1)
 \leq\frac{v_f}{v_f+(r_0-z)^2}.
\]
As $r_0-z>(0.95-b)D$, this gives
$v_f/D^2\geq b(0.95-b)^2/(1-b)\geq17/300$, a contradiction.
For the last inequality it suffices to check the endpoints, since
the derivative has the sign of $2b^2-3b+0.95$ and changes sign
only from positive to negative on this interval. The identity
holds for $P$-almost every $z$, so the two intervals together
have probability one.

The first interval has positive probability since $\E X_1=x$.
If the second interval has probability zero, then
$X_1\leq x+D/14$ almost surely, so
$\E X_1^2\leq(x+D/14)x$. Writing $\sigma^2=\operatorname{Var}S_k$
and applying Claim~\ref{cl:variation}\,\textup{(iii)}, we obtain
\[
 D(0.95D+x/2)<D(r_0-\delta)=\sigma^2=k(\E X_1^2-x^2)\leq kxD/14.
\]
Thus $k>14(0.95D/x+1/2)>50$. Since $D/x>3.3$, the lower bound on
$\sigma^2$ gives $|X_1-x|\leq\max\{x,D/14\}<0.3\sigma$.
Consequently $k\E|X_1-x|^3\leq0.3\sigma k\operatorname{Var}X_1
=0.3\sigma^3$. Applying~\eqref{eq:normal-error} to the $X_i-x$
at $y=0$ gives
\[
 1-p\leq\prob(S_k\geq kx)
 \leq\frac12+0.3328\left(0.3+\frac{0.429}{\sqrt{50}}\right)<\frac58,
\]
contrary to $p<3/8$.
\end{proof}

We call an observation \emph{lower} or \emph{upper} according
to which of the two intervals in Claim~\ref{cl:intervals} contains
it. Let $X_L,X_U$ have the conditional distributions of $X_1$
given that it is lower and upper, respectively. Let
$X_{L,1},\ldots,X_{L,k}$ be independent copies of $X_L$, independent
of $X_U$. Write $q_L=\prob(X_1\leq x+D/14)$ and let
$\lambda=k(1-q_L)$ be the expected number of upper observations.

We first show that the probability $\lambda/k$ of an upper
observation is less than $x$. This will imply that every
observation is lower on $E\setminus H_S$. We then estimate how
large an upper observation must be. For both bounds we apply
Lemma~\ref{lem:cap}\,\textup{(ii)} to the sum of $k-1$ lower
observations.

\begin{claim}\label{cl:upper}
Let $x_0=\E X_L$. Then $0<x_0<x$, $\lambda<a$ and
$X_U>1-(k-1)x_0-x_0/5$ almost surely.
\end{claim}

\begin{proof}[Proof of Claim~\ref{cl:upper}]
Since $q_L(x-x_0)=(1-q_L)(\E X_U-x)>0$, we have $x_0<x$.
Conditioning on the interval containing $X_1$ and using
Claim~\ref{cl:variation}\,\textup{(iii)}, we obtain
\[
 \frac{\lambda}{q_L}(\E X_U-x)^2
 =kq_L(x_0-x)^2+\lambda(\E X_U-x)^2
 \leq k\operatorname{Var}X_1=D(r_0-\delta)\leq D(M-\delta).
\]
As $\E X_U-x>0.85D$ and $(M-\delta)/D=1+(1-c)x/D$,
we have $\lambda/q_L<(1+0.55/3.3)/0.85^2<5/3$.

Fix an upper value $z$ satisfying the identity in
Claim~\ref{cl:variation}\,\textup{(ii)}. Restricting the other
$k-1$ observations to the lower interval gives
\begin{equation}\label{eq:local-upper}
 q_L^{k-1}\prob\left(\sum_{i=1}^{k-1}X_{L,i}<1-z\right)
 \leq\prob(S_{k-1}<1-z)=p\,\frac{M-z}D<0.15p.
\end{equation}
Averaging over $X_U$, we see that the probability of failure given
that $X_k$ is upper is at most $0.15p$. By the union bound, the
probability of failure with at least one upper observation is at
most $0.15\lambda p$. Hence $q_L^{k-1}\geq q_L^k\geq
(1-0.15\lambda)p>3p/4$.

If $x_0=0$, then $X_L=0$ almost surely. For $z<1$ the left side
of~\eqref{eq:local-upper} would equal $q_L^{k-1}>3p/4$.
Thus $X_U=1$ almost surely, giving $P=B_x$, which we have excluded
in both cases.

If $1-z\geq(k-1+\eta)x_0$ for some $\eta>0$, then
Lemma~\ref{lem:cap}\,\textup{(ii)} with $M=x_0$ and $t=\eta x_0$,
together with~\eqref{eq:local-upper}, gives
$q_L^{k-1}\min\{\eta/(1+\eta),e^{-1}\}<0.15p$.
For $\eta=c$ this contradicts $q_L^{k-1}>3p/4$ and $c>0.45$.
Thus $X_U-x_0>1-(k+c)x_0=(k+c)(x-x_0)$ almost surely.
Since $\lambda(\E X_U-x_0)=k(x-x_0)$, we obtain
$\lambda<k/(k+c)=a$. Hence $q_L>1-x$ and
$q_L^{k-1}>q\geq p/1.0001$. Taking $\eta=1/5$ now gives a
contradiction since $q_L^{k-1}/6>0.15p$. It follows that
$X_U>1-(k-1+1/5)x_0$ almost surely.
\end{proof}

To count failures with at most one upper observation, put
$B_j=\sum_{i=1}^j(X_{L,i}-x_0)$. Given that all observations are
lower, $S_k$ has the distribution of $kx_0+B_k$. Given exactly
one upper observation, $S_k$ has the distribution of
$(k-1)x_0+B_{k-1}+X_U$.

We measure deviations from $x_0$ in units of $A=M-x_0$.
Put $u=x_0/A$ and $H=\E(M-X_U)/A$. Since $x_0<x<D/3$ and
$A>D$, we have $0<u<1/3$ and $0\leq AH<0.15D$.
By conditioning on the interval containing $X_1$, we have
$k(x-x_0)=\lambda(\E X_U-x_0)=\lambda A(1-H)$. Thus
\[
 \frac{1-kx_0}A=\frac{(k+c)(x-x_0)+cx_0}A
 =\frac{\lambda(1-H)}a+cu.
\]
Write $t=1-\lambda(1-H)/a$, so that $(1-kx_0)/A=1-t+cu$.
In the next claim we use a lower bound on the probability of
failure given one upper observation to estimate the probability
of success given none. The upper bound in \textup{(i)} will be
used to estimate the variance of $B_k/A$.

\begin{claim}\label{cl:lower-probabilities}
We have $H+u/4<t<1$. Moreover,
\begin{itemize}
\item[\rm(i)] $\displaystyle
 \frac{pAH}D\leq\prob(B_{k-1}<1-(k-1)x_0-X_U)
 \leq1.0001e^{-(a-\lambda)}H$.
\item[\rm(ii)] $\prob(B_k/A\geq1-t)\geq\prob(B_k\geq1-kx_0)>0.3t$.
\end{itemize}
\end{claim}

\begin{proof}[Proof of Claim~\ref{cl:lower-probabilities}]
By Claim~\ref{cl:upper},
$1-H=(\E X_U-x_0)/A>1-t+(c-1/5)u$. Since $c>0.45$ and
$\lambda(1-H)>0$, we have $H+u/4<t<1$.

For \textup{(i)}, fix an upper value $z$ for which~\eqref{eq:local-upper}
holds.
The probability that $k-1$ lower observations have sum less than
$1-z$ is at least $\prob(S_{k-1}<1-z)$, since $X_L$ is stochastically
dominated by $X_1$. By~\eqref{eq:local-upper} this last probability
is $p(M-z)/D$, and dividing it by $q_L^{k-1}$ gives an upper bound
on the probability for the lower observations.
Averaging over $X_U$ gives the lower bound in \textup{(i)} and
the upper bound $pAH/(Dq_L^{k-1})$. Since
$D/A=1-\lambda(1-H)/k\geq q_L$ and $q_L-(1-x)=(a-\lambda)/k$,
we have
\[
 \frac{pAH}{Dq_L^{k-1}}\leq1.0001H\frac{q}{q_L^k}
 =1.0001H\left(1-\frac{a-\lambda}{kq_L}\right)^k
 \leq1.0001He^{-(a-\lambda)}.
\]

For \textup{(ii)}, let $\beta=\prob(B_k\geq1-kx_0)$ be the
probability of success given that all observations are lower.
We first show that $p\leq q(1+\beta/100)$. For fixed $k$ this
follows from $p\leq q$. Along the sequence we use
$\prob(E\setminus H_S)\geq\varepsilon$. Since $v$ is nonincreasing
and $1-q_L=\lambda/k<x$, an upper observation $X_i=v(U_i)$
requires $U_i\leq x$ almost surely. Thus on $E\setminus H_S$
all observations are lower, giving
$q_L^k\beta\geq\prob(E\setminus H_S)\geq\varepsilon$.
In particular $\beta\geq\varepsilon$, so the desired bound
follows from $p\leq q+o(1)$ and $q>1/3$.

The probabilities of zero and one upper observation are $q_L^k$
and $\lambda q_L^{k-1}$, respectively. Counting failures in these
two cases and using \textup{(i)}, we have
\[
 p\geq q_L^k(1-\beta)+\lambda q_L^{k-1}\prob(B_{k-1}<1-(k-1)x_0-X_U)
 \geq q_L^k(1-\beta)+\lambda q_L^{k-1}\frac{pAH}D.
\]
Since $AH<0.15D$ and $\lambda<1$, the factor
$1-\lambda q_L^{k-1}AH/D$ is positive. Substituting the upper
bound on $p$ and using $q<q_L^k$, we obtain
\begin{align*}
 1.01\beta
 &\geq\left(1+\frac{q}{100q_L^k}\right)\beta
 \geq 1-\frac{q}{q_L^k}\left(1-\frac{\lambda q_L^{k-1}AH}{D}\right)\\
 &=\frac{q_L^k-q}{q_L^k}+\frac{q\lambda AH}{q_LD}
 \geq q(a-\lambda+\lambda H)=qat>\frac{4t}{13}.
\end{align*}
Here we used $q_L^k-q\geq(a-\lambda)(1-x)^{k-1}$ by convexity,
$A>D$ and $a>12/13$. Thus $\beta>0.3t$.
Since $(1-kx_0)/A=1-t+cu>1-t$, this proves \textup{(ii)}.
\end{proof}

We shall contradict Claim~\ref{cl:lower-probabilities}\,\textup{(ii)}
by an exponential moment estimate. For this we need an upper
bound on each summand of $B_k/A$ and on the variance of the sum.

\begin{claim}\label{cl:small-variance}
Let $Z=(X_L-x_0)/A$ and $V=\operatorname{Var}(B_k/A)=k\E Z^2$.
Then
\begin{itemize}
\item[\rm(i)] $-u\leq Z<0.07$ almost surely.
\item[\rm(ii)] $t<0.1$ and $V<\min\{4t,1/25\}$.
\end{itemize}
\end{claim}

\begin{proof}[Proof of Claim~\ref{cl:small-variance}]
For \textup{(i)}, fix a lower value $z$ satisfying the identity
in Claim~\ref{cl:variation}\,\textup{(ii)}. Given $S_k<1$, the
distribution of $X_k$ is $(M-w)P(dw)/D$, so the conditional
probability that $X_k$ is lower is $q_L(M-x_0)/D$. By independence
and the same identity, the probability that $X_k$ is lower and
$S_{k-1}<1-z$ is $q_Lp(M-z)/D$. Since $1-S_k>z$ implies
$S_{k-1}<1-z$, we divide the latter probability by $p$ and subtract
it from the former to obtain
\begin{align*}
 \frac{q_L(z-x_0)}D
 &\leq\prob(X_k\text{ is lower},\ 1-S_k\leq z\mid S_k<1)\\
 &\leq\frac{v_f}{v_f+(r_0-z)^2}
 \leq\frac{0.056}{0.056+(0.95-1/14)^2}.
\end{align*}
Here we applied Cantelli's inequality with $r_0-z>(0.95-1/14)D$
and used Claim~\ref{cl:intervals}. As $\lambda<1$, $H<0.15$ and
$kq_L>5$, we have $D/(q_LA)=1+\lambda H/(kq_L)<1.03$.
Thus $(z-x_0)/A<0.07$. The lower bound follows from $X_L\geq0$.

For \textup{(ii)}, we first relate $V$ to $t$. By
Claim~\ref{cl:variation}\,\textup{(i)} and $x_0>0$, we have $V>0$.
Conditioning on the interval containing $X_1$ and using
Claim~\ref{cl:variation}\,\textup{(iii)}, we obtain
\begin{align*}
 q_LA^2V
 &=k\E(X_1-x_0)^2-\lambda\E(X_U-x_0)^2\\
 &=D(r_0-\delta)+k(x-x_0)^2-\lambda\E(X_U-x_0)^2\\
 &=D(r_0-1+kx_0)+\lambda\E[(X_U-x_0)(M-X_U)].
\end{align*}
For the last equality we used $k(x-x_0)=\lambda(\E X_U-x_0)$,
$A-(x-x_0)=D$ and $\delta=1-kx$. Since $(1-kx_0)/A=1-t+cu$,
we have $(r_0-1+kx_0)/A=t+(1-c)u-(M-r_0)/A$. Also
$0\leq X_U-x_0\leq A$ and $a-\lambda=a(t-H)/(1-H)>au/4$ give
\[
 0\leq\frac{\lambda\E[(X_U-x_0)(M-X_U)]}{A^2}
 \leq\lambda H=at-(a-\lambda)<at-au/4.
\]
It follows that $V\geq t-0.05+u/2$. Indeed, if the right side
is positive we use $D/A\geq q_L$, $(M-r_0)/A<0.05$ and $c<1/2$.
For the upper bound we use $D/A<1$ and $u<4t$ to get
$q_LV\leq(1+a)t+(0.55-a/4)u<3.2t$. Now $q_L>1-x>5/6$ gives $V<4t$.

Put $\sigma^2=\operatorname{Var}(B_{k-1}/A)=(1-1/k)V$.
Taking expectations in $(Z+u)(0.07-Z)\geq0$ gives $V/k\leq0.07u$.
By conditioning on the interval containing $X_1$, we also have
$q_LA^2V=kq_L\operatorname{Var}X_L\leq\operatorname{Var}S_k$.
Since $1-1/k<q_L$ and $A>D$, Claim~\ref{cl:variation}\,\textup{(iii)}
and the lower bound on $V$ give
\[
 t+0.43u-0.05\leq V-0.07u\leq\sigma^2
 \leq\frac{\operatorname{Var}S_k}{D^2}\leq1+\frac{(1-c)x}D\leq\frac76.
\]
It suffices to show that $\sigma<0.18$, since then
$t\leq\sigma^2+0.05<0.1$ and $V\leq6\sigma^2/5<1/25$.

We return to the probability of failure given exactly one upper
observation. Conditional on $X_U$, we apply~\eqref{eq:normal-error}
to $B_{k-1}/A$ at $y=(1-(k-1)x_0-X_U)/(A\sigma)$.
The standard normal density is less than $0.4$, so
$\Phi(y)\geq1/2-0.4y_-$. By \textup{(i)},
$(k-1)\E|Z|^3\leq\max\{u,0.07\}\sigma^2$. Averaging over $X_U$
and multiplying by $\sigma$, we obtain
\begin{align*}
 \sigma\prob(B_{k-1}<1-(k-1)x_0-X_U)&\geq\frac{\sigma}2-0.4\sigma\E y_-
    -0.3328\left(\frac{(k-1)\E|Z|^3}{\sigma^2}
                         +\frac{0.429\sigma}{\sqrt{k-1}}\right)\\
 &\geq\frac{\sigma}2-0.4\sigma\E y_-
    -\frac{\max\{u,0.07\}}3-0.143\sqrt{0.07u}.
\end{align*}
Here $0.3328\cdot0.429<0.143$ and $\sigma/\sqrt{k-1}=\sqrt{V/k}$.
By Claim~\ref{cl:upper}, $y_+\leq u/(5\sigma)$, so
\[
 \sigma\E y_-=\sigma\E y_+-\sigma\E y
 \leq\frac u5+\frac{\E X_U-x_0}A-\frac{1-kx_0}A
 =t-H-(c-1/5)u\leq t-H-u/4.
\]
Comparing with Claim~\ref{cl:lower-probabilities}\,\textup{(i)}
now gives
\[
 (0.5-1.0001e^{-(a-\lambda)}H)\sigma
 \leq0.4(t-H-u/4)+\frac{\max\{u,0.07\}}3+0.143\sqrt{0.07u}.
\]
Since $12/13<a<1$, $0<u<1/3$, $0\leq H<0.15$ and
$H<t<1$, Lemma~\ref{lem:normal-numeric} applies with
$\lambda=a(1-t)/(1-H)$. Thus $\sigma<0.18$ as required.
\end{proof}

Finally, for $z\leq0.1$, Taylor's formula gives
$e^{10z}-1-10z=100z^2\int_0^1(1-w)e^{10wz}\,dw
\leq100(e-2)z^2\leq72z^2$. By Claim~\ref{cl:small-variance},
$\E e^{10Z}\leq1+72V/k$, $V<\min\{1/25,4t\}$ and $1-t>0.9$.
The function $e^{10z}-1-10z$ is nonnegative and exceeds $8000$
for $z\geq0.9$. Applying this to the sum $B_k/A$ of $k$ independent
copies of $Z$ and using convexity in $V$ on $[0,1/25]$, we obtain
\begin{align*}
 8000\prob(B_k/A\geq1-t)
 &\leq \E(e^{10B_k/A}-1-10B_k/A)=(\E e^{10Z})^k-1\\
 &\leq e^{72V}-1\leq25(e^{2.88}-1)V<425V<1700t,
\end{align*}
contrary to Claim~\ref{cl:lower-probabilities}\,\textup{(ii)}.
\end{proof}

\subsection{The comparison after one deletion}\label{sub:deletion}

\begin{proof}[Proof of Lemma~\ref{lem:deletion}]
Recall that $X_1,\ldots,X_k$ are independent with common
distribution $P$ of mean $x$, where $P\notin\{C_x,B_x\}$.
With $a=kx$ and $q=1-a^k$, we have
$q(1+y)=\prob(S_{k-1}<1)$ and $qxz=\E(1-S_k)_+$.
We prove both parts together, taking the $o(1)$ terms to be
zero in \textup{(i)}.

We compare the failure probabilities after successive deletions
with those in a sequence of examples.
We first use the lower bound on $F_k(P)$ to show that $z>4.3$.
To bound $(z-1)y$, we then choose weights so that the resulting
linear inequality in $y$ and $z$ is sharp for two consecutive
examples.

Since $P\{0\}\geq1-a$, we can write $P=(1-a)\delta_0+aQ$ for a
distribution $Q$ on $[0,1]$ of mean $x/a=1/k$. To sample from $P$,
we may first sample from $Q$ and then replace the observation by
zero with probability $1-a$. We describe
this choice on the probability space defining $H_C$. Let $V_i$ be
uniform on $(0,1)$ and let $I_i$ be Bernoulli with mean $1-a$, all
$2k$ variables being independent. Take $U_i=aV_i$ if $I_i=0$ and
$U_i=a+(1-a)V_i$ otherwise. The $U_i$ are independent and uniform
on $(0,1)$. If $Y_i$ is the nonincreasing quantile of $Q$ at $V_i$,
then $X_i=v(U_i)=(1-I_i)Y_i$ almost surely. Thus $H_C$ is the
event of no replacement, even when $Q$ itself has an atom at zero.

Given $i$ replacements, $S_k$ has the same distribution as
$Y_1+\cdots+Y_{k-i}$, since the $Y_\ell$ are identically distributed
and independent of the choices of positions. We multiply the sum
and threshold by $k$ so that each $kY_\ell$ has mean one.
For $0\leq i\leq k$ put $T_i=k-k\sum_{\ell=1}^{k-i}Y_\ell$ and write
$\pi_i=\prob(T_i>0)$ and $m_i=\E(T_i)_+$. Thus $\pi_i$ is the
conditional probability of failure and $m_i/k$ is the conditional
expected shortfall given $i$ replacements.

For $1\leq j\leq k$, consider the following example. The first
$k-j$ observations equal $1/k$, and each of the last $j$
independently equals $j/k$ with probability $1/j$ and zero otherwise.
For these examples the order of deletion matters. We always delete
the last $i$ observations. If $i<j$, failure occurs precisely when
all the remaining $j-i$ random observations are zero, in which case
$T_i=j$. If $i\geq j$, we have $T_i=i$ with probability one.
Thus the values of $\pi_i$ and $m_i$ in this example are, respectively,
\[
 h_i(j)=(1-1/j)^{(j-i)_+}
 \qquad\text{and}\qquad
 f_i(j)=\max\{i,j\}h_i(j),
\]
where $0^0=1$. In particular,
$0=f_0(1)<f_0(2)<\cdots<f_0(k)$ since $(1-1/j)^j$ increases with $j$.

For $1\leq i\leq k$ and $1\leq j<k$, we choose $L_i(j)$ so that
$m_i+L_i(j)\pi_i$ takes the same value in examples $j$ and $j+1$.
If $i\geq j$, we may take $L_i(j)=0$ since $f_i(j)=f_i(j+1)=i$.
For $i<j$, solving $(j+L_i(j))h_i(j)=(j+1+L_i(j))h_i(j+1)$
gives $L_i(j)=1/(h_i(j)/h_i(j+1)-1)-j$, which also gives zero
for $i=j$. Here $h_i(j)>h_i(j+1)$ for $1\leq i\leq j$ by
Lemma~\ref{lem:reciprocal}\,\textup{(i)}.

We shall match $m_0$ by taking a convex combination of two
consecutive examples. The same combination then gives lower
bounds on weighted sums of the failure probabilities.

\begin{claim}\label{cl:rec}
We have $0<m_0<f_0(k)$.
\begin{itemize}
\item[\rm(i)] For $1\leq i\leq k$ and $1\leq j<k$, we have $ m_i-m_{i-1}\leq\pi_i$ and $m_i+L_i(j)\pi_i\geq f_i(j)+L_i(j)h_i(j)$. 
Moreover, both inequalities hold with equality in the examples indexed by
$j$ and $j+1$.

\item[\rm(ii)] Choose $1\leq s<k$
and $0\leq\theta\leq1$ such that
$m_0=(1-\theta)f_0(s)+\theta f_0(s+1)$. Write
$\bar h_i=(1-\theta)h_i(s)+\theta h_i(s+1)$. Then $\pi_0\geq\bar h_0$, with strict inequality if
$0<\theta<1$. Moreover,
\[
 \sum_{i=1}^k b_i\pi_i\geq\sum_{i=1}^k b_i\bar h_i
 \qquad\text{for }b_1\geq\cdots\geq b_k\geq0.
\]
\end{itemize}
\end{claim}

\begin{proof}[Proof of Claim~\ref{cl:rec}]
\textup{(i)} Since $T_{i-1}=T_i-kY_{k-i+1}$, the decrease in the positive
part is at most $kY_{k-i+1}$ on $T_i>0$ and is zero otherwise.
By independence,
$m_i-m_{i-1}\leq\E[kY_{k-i+1}\mathbf1_{\{T_i>0\}}]=\pi_i$.
Equality holds in every example since $f_i(j)-f_{i-1}(j)=h_i(j)$.

For $\pi_i>0$ put $t_i=\E[T_i\mid T_i>0]=m_i/\pi_i$.
Since $\E T_i=i$, we have $\pi_i>0$ and $t_i\geq i$ for $i\geq1$.
For $t_i>1$ and $i<k$, we apply Lemma~\ref{lem:cap}\,\textup{(i)} at threshold
$k$ to $kY_1,\ldots,kY_{k-i}$ with $M=1$. Their sum has mean
$k-i$, so the exponent in the first bound is
$\lfloor t_i\rfloor-i$. Multiplying by $t_i$ gives
\begin{equation}\label{eq:cap-rec}
 m_i\geq G_i(t_i),\qquad\text{where}\qquad
 G_i(t)=\lfloor t\rfloor(1-1/t)^{\lfloor t\rfloor-i}.
\end{equation}
This also holds for $i=k$ since $T_k=k$, and for $t_i=1$ since
$G_0(1)=0$ and $m_1\geq1=G_1(1)$.

Fix $i\geq1$. For $j\leq i$, the second inequality
in \textup{(i)} reduces to $m_i\geq i$. For $j>i$
we need $(\pi_i,m_i)$ to lie on or above the line through
$(h_i(j),f_i(j))$ and $(h_i(j+1),f_i(j+1))$.
By Lemma~\ref{lem:reciprocal}, $1/h_i(\ell)$ is increasing
and concave for integers $\ell\geq i$, and $L_i(j)\geq0$.
Write $L=L_i(j)$. The line $y=(t+L)/((j+L)h_i(j))$ agrees with
$1/h_i(t)$ at $j$ and $j+1$ by the choice of $L$. By concavity,
the extension of this line lies on or above the graph at every
integer $\ell\geq i$, since no integer lies strictly between $j$
and $j+1$. Thus $(\ell+L)h_i(\ell)\geq(j+L)h_i(j)$.

On $[\ell,\ell+1]$ the expression
$G_i(t)(1+L/t)=\ell(1-1/t)^{\ell-i}(1+L/t)$ is log-concave in
$1/t$, so its minimum occurs at an endpoint. The formula holds
also at $\ell+1$ since $\ell=(\ell+1)(1-1/(\ell+1))$.
By~\eqref{eq:cap-rec},
\[
 m_i+L\pi_i=m_i(1+L/t_i)
 \geq G_i(t_i)(1+L/t_i)
 \geq (j+L)h_i(j)=f_i(j)+Lh_i(j).
\]

Before proving \textup{(ii)}, we check that $0<m_0<f_0(k)$.
We replace the $Y_\ell$ one at a time. Given
$Y_\ell=u$, we replace it by one with probability $u$ and by zero
otherwise, independently for different $\ell$. By convexity of
$(T_0)_+$ in each observation, its expectation cannot decrease.
The resulting variables are independent Bernoulli variables of
mean $1/k$, so $m_0\leq f_0(k)$.
If $m_0=0$, then $T_0=0$
almost surely since $\E T_0=0$. By independence $Y_i=1/k$ almost
surely, giving $P=C_x$. If $m_0=f_0(k)$, equality must hold at
each Bernoulli replacement.
Suppose $Q((0,1))>0$. After the first $k-2$ replacements there
is positive probability that all the Bernoulli variables vanish
and the last two observations lie in $(0,1)$. For such values $u,w$,
replacing $u$ by a Bernoulli variable of mean $u$ strictly increases
the conditional expected shortfall, since
$(1-u-w)_+<(1-u)(1-w)$. This is a contradiction.
Thus $Q$ is Bernoulli of mean $1/k$ and $P=B_x$, also excluded.

\textup{(ii)} We can now choose $s$ and $\theta$ as in the claim.
Since $m_0>0$, we have $\pi_0>0$ and $t_0=m_0/\pi_0$ is defined.
The function $G_0$ is continuous and strictly increasing
on $[1,\infty)$, with $G_0(s+1)=f_0(s+1)$. Thus $t_0\leq s+1$,
since $t_0>s+1$ would give $m_0>f_0(s+1)$ by~\eqref{eq:cap-rec}.
If $t_0\geq s$, that bound gives $m_0\geq s(1-1/t_0)^s$.
If $t_0<s$, we have $m_0\geq f_0(s)\geq s(1-1/t_0)_+^s$.
Solving for $1/t_0$, we obtain
$\pi_0=m_0/t_0\geq m_0(1-(m_0/s)^{1/s})\geq\bar h_0$.
Indeed, the function $w\mapsto w(1-(w/s)^{1/s})$ is strictly concave and
takes the values $h_0(s)$ and $h_0(s+1)$ at $f_0(s)$ and $f_0(s+1)$,
respectively. This also gives strictness for $0<\theta<1$.

Finally put $\bar f_i=(1-\theta)f_i(s)+\theta f_i(s+1)$,
$D_0=0$ and $D_i=\sum_{\ell=1}^i(\pi_\ell-\bar h_\ell)$.
Since the same two examples give equality in both inequalities
of \textup{(i)}, we have $\bar f_i-\bar f_{i-1}=\bar h_i$
and may replace the right side of the second inequality at $j=s$
by $\bar f_i+L_i(s)\bar h_i$. Using $m_0=\bar f_0$, we obtain
\[
 D_i\geq\sum_{\ell=1}^i(m_\ell-m_{\ell-1}-\bar h_\ell)
 =m_i-\bar f_i\geq-L_i(s)(D_i-D_{i-1}).
\]
Thus $(1+L_i(s))D_i\geq L_i(s)D_{i-1}$ and $D_i\geq0$ by induction.
Taking $b_{k+1}=0$, summation by parts gives
$\sum_{i=1}^k b_i(\pi_i-\bar h_i)=\sum_{i=1}^k(b_i-b_{i+1})D_i\geq0$,
as required.
\end{proof}

We now condition on the number $N_k=\sum_{i=1}^k I_i$ of
replacements by zero. Since $(1-a)/a=c/k$, we have
$\prob(N_k=i)=a^kb_i$ with $b_i=\binom ki(c/k)^i$.
In example $j$ we delete the last $N_k$ observations, so the
probability of success is $a^k A_j$, where
$A_j=\sum_{i=0}^{j-1}b_i(1-h_i(j))$. The sum ends at $j-1$
because $h_i(j)=1$ for $i\geq j$. In examples $1$ and $k$ the
observations are identically distributed. Deleting the last $N_k$
has the same effect on the sum as replacing each observation
independently by zero with probability $1-a$. This gives $C_x$ and
$B_x$, respectively, so $A_1=A_k=1$.

\begin{claim}\label{cl:shortfall}
We have $k\geq6$ and
\[
 z\geq\frac e2\big(f_0(4)+f_0(5)+0.45(h_0(4)+h_0(5))\big)>4.3.
\]
\end{claim}

\begin{proof}[Proof of Claim~\ref{cl:shortfall}]
Write $R=Y_1+\cdots+Y_k$. Given the $Y_i$, the expected sum after
the replacements is $aR$. If $R<1$, every choice of replacements
gives a failure. Since $a=kx$ and $1-a=cx$, we have
\begin{equation}\label{eq:short}
 qxz\geq\E[(1-aR)\mathbf1_{\{R<1\}}]=x(m_0+c\pi_0).
\end{equation}
For $k\to\infty$ we also need $m_0$ bounded away from zero.
On $E\setminus H_C$, some $I_i=1$ and $\sum_{\ell\ne i}Y_\ell\geq1$,
since replacing further observations by zero cannot increase
the sum. The two events for a given $i$ are independent.
Thus by hypothesis and the union bound,
\[
 \varepsilon\leq\prob(E\setminus H_C)
 \leq k(1-a)\prob(Y_1+\cdots+Y_{k-1}\geq1)\leq k(1-a)m_0.
\]
Indeed, on $Y_1+\cdots+Y_{k-1}\geq1$ the conditional expectation
of $(R-1)_+$ given $Y_1,\ldots,Y_{k-1}$ is at least $1/k$,
and $k\E(R-1)_+=k\E(1-R)_+=m_0$ since $\E R=1$.
As $k(1-a)=ca<1$, this gives $m_0\geq\varepsilon$.

Choose $s$ and $\theta$ as in Claim~\ref{cl:rec}\,\textup{(ii)}.
Since $b_{i+1}/b_i=c(k-i)/(k(i+1))<1$, we can apply both bounds
in Claim~\ref{cl:rec}\,\textup{(ii)}. Using $a^k=1-q$, we obtain
\begin{align*}
 1-q-o(1)\leq F_k(P)
 &=(1-q)\sum_{i=0}^k b_i(1-\pi_i)\leq(1-q)\sum_{i=0}^k b_i(1-\bar h_i)\\
 &
 =(1-q)\big((1-\theta)A_s+\theta A_{s+1}\big).
\end{align*}
If $k=2$, then $s=1$ and $0<\theta<1$ since $0<m_0<f_0(2)$.
Thus $\pi_0>\bar h_0$ by Claim~\ref{cl:rec}\,\textup{(ii)}.
As $A_1=A_2=1$, this gives $F_k(P)<1-q$, a contradiction.
For $3\leq k\leq5$, Lemma~\ref{lem:cross-c}\,\textup{(ii)}
gives $\max_{2\leq j<k}A_j<0.9999$. At least one of these terms
has positive weight since $0<m_0<f_0(k)$, so again $F_k(P)<1-q$.

Thus we may assume that $k\geq6$. By
Lemma~\ref{lem:cross-c}\,\textup{(iii)}, each of $A_2,A_3,A_4$
and $(A_4+A_5)/2$ is at most $1-3\cdot10^{-6}$. It follows
that $s\geq4$, with $\theta>1/2$
if $s=4$. Indeed, for $s=1$ we have $\theta=m_0/f_0(2)$, which is
bounded away from zero also when $k\to\infty$. For $s=2,3$ both
terms in the average are at most $1-3\cdot10^{-6}$. For $s=4$ and
$\theta\leq1/2$ the average is at most
$\max\{A_4,(A_4+A_5)/2\}$. Each case contradicts $F_k(P)\geq1-q-o(1)$.

By~\eqref{eq:short} and Claim~\ref{cl:rec}\,\textup{(ii)},
$z\geq(m_0+c\bar h_0)/q$. Both $f_0(j)$ and $h_0(j)$ increase
with $j$. Thus $m_0\geq(f_0(4)+f_0(5))/2$ and
$\bar h_0\geq(h_0(4)+h_0(5))/2$. The bound follows since
$c>0.45$ and $q<e^{-1}$ by Lemma~\ref{lem:cross-c}\,\textup{(i)}.
\end{proof}

To estimate $(z-1)y$, we now express $y$ and $z$ as weighted
sums of the $\pi_i$ and $m_i$, respectively.
Let $N=I_1+\cdots+I_{k-1}$. We have $\prob(N=i-1)=a^{k-1}e_i$,
where $e_i=\binom{k-1}{i-1}(c/k)^{i-1}=ib_i/c$ for $1\leq i\leq k$.
Given $N=i-1$, the $k-i$ observations left have common law $Q$
and are independent, so $\prob(S_{k-1}<1\mid N=i-1)=\pi_i$.
Similarly $\E[(1-S_k)_+\mid N_k=i]=m_i/k$. Since $kx=a$,
\[
 \frac{q(1+y)}{a^{k-1}}=\sum_{i=1}^k e_i\pi_i
 \quad\text{and}\quad
 \frac{qz}{a^{k-1}}=\sum_{i=0}^k b_i m_i.
\]
Replacing $\pi_i,m_i$ by $h_i(j),f_i(j)$ in these sums gives
the corresponding values $H_j,Z_j$ of $y,z$. Equivalently,
$1+H_j=\E h_{N+1}(j)/q$ and $Z_j=\E f_{N_k}(j)/(aq)$.

\begin{claim}\label{cl:secant}
For each $1\leq j<k$, there is a $K>0$ such that
\[
 z+Ky\geq Z_j+KH_j=Z_{j+1}+KH_{j+1}.
\]
\end{claim}

\begin{proof}[Proof of Claim~\ref{cl:secant}]
Fix $1\leq j<k$ and write $L_i=L_i(j)$. We seek $K>0$ such that
$z+Ky$ is at least its common value in examples $j$ and $j+1$.
To obtain the required coefficients of $m_i$ and $\pi_i$,
give $m_{i-1}+\pi_i-m_i$ weight $\lambda_i$ for $1\leq i\leq k$
and set $\lambda_{k+1}=0$. These terms contribute
$\lambda_{i+1}-\lambda_i$ to the coefficient of $m_i$ for $i\geq1$.
Thus we must give $m_i+L_i\pi_i$ weight $b_i+\lambda_i-\lambda_{i+1}$.
Equating the coefficient of $\pi_i$ to $Ke_i$ gives
$\lambda_i+L_i(b_i+\lambda_i-\lambda_{i+1})=Ke_i$, or
\begin{equation}\label{eq:weights}
 \lambda_i=\frac{Ke_i+L_i(\lambda_{i+1}-b_i)}{1+L_i}
 \qquad (i=k,k-1,\ldots,1),
\end{equation}
where $K$ must also satisfy $\lambda_1=b_0=1$ to give the
coefficient of $m_0$. Since $e_i>0$ and $L_i\geq0$, backward
induction shows that each $\lambda_i$, $1\leq i\leq k$, is affine
and strictly increasing in $K$, with $\lambda_i\leq0$ at $K=0$.
Thus there is a unique such $K>0$, and we have
\begin{equation}\label{eq:weighted-deletion}
 \frac{q\big(z+K(1+y)\big)}{a^{k-1}}
 =\sum_{i=1}^k(b_i+\lambda_i-\lambda_{i+1})(m_i+L_i\pi_i)
  +\sum_{i=1}^k\lambda_i(m_{i-1}+\pi_i-m_i).
\end{equation}

We check that all the weights are nonnegative.
Since $e_{i+1}/e_i=(k-i)c/(ki)<1$ for $i<k$, we have
$\lambda_{i+1}\leq Ke_i$ at each step of the backward induction.
Indeed, this holds at $i=k$, and substituting in~\eqref{eq:weights}
gives $\lambda_i\leq(Ke_i+L_iKe_i)/(1+L_i)=Ke_i$.
Consequently
$b_i+\lambda_i-\lambda_{i+1}=(b_i+Ke_i-\lambda_{i+1})/(1+L_i)>0$.
If some $\lambda_i$ is negative, take the largest such $i$.
Then $\lambda_{i+1}\geq0$ gives $K<L_i b_i/e_i=cL_i/i$.
By Lemma~\ref{lem:reciprocal}\,\textup{(ii)}, we have $K<cL_h/h$ for every $h<i$.
Thus $Ke_h-L_h b_h<0$. Starting with $\lambda_i<0$ and applying
\eqref{eq:weights} successively gives $\lambda_1<0$, contrary to
$\lambda_1=1$.

In both examples $j$ and $j+1$, every term in the first sum
in~\eqref{eq:weighted-deletion} attains the lower bound given by
Claim~\ref{cl:rec}\,\textup{(i)}, and the second sum vanishes.
Since all weights are nonnegative, the claim follows.
\end{proof}

To use Claim~\ref{cl:secant}, we first bound $(Z_j-1)H_j$ for
$4\leq j\leq k$. Recall that
$N_k=N+I_k$, where $I_k$ is independent of $N$. Since
$f_{i+1}(j)-f_i(j)=h_{i+1}(j)$, we obtain
\begin{align*}
 aqZ_j&=\E\big[a f_N(j)+(1-a)f_{N+1}(j)\big]=\E\big[f_{N+1}(j)-a h_{N+1}(j)\big]\\
 &
 \geq(j-a)\E h_{N+1}(j)=(j-a)q(1+H_j).
\end{align*}
Thus $Z_j\geq(j/a-1)(1+H_j)$. By Lemma~\ref{lem:endpoint},
$H_j>0.95/(j/a-1.05)$, so $(j/a-1)H_j>0.95+0.05H_j$.
Consequently
\[
 (Z_j-1)H_j\geq(j/a-1)H_j(1+H_j)-H_j
 >(0.95+0.05H_j)(1+H_j)-H_j=0.95+0.05H_j^2.
\]
By Lemma~\ref{lem:reciprocal}\,\textup{(i)}, $h_i(j)$ is
nonincreasing in $j$ for each $i\geq1$, and hence so is $H_j$.
Applying Claim~\ref{cl:rec}\,\textup{(ii)} with the decreasing
weights $e_i$ bounds $y$ from below by a convex combination
of two consecutive terms of this sequence. Thus $y\geq H_k$.
If $y\geq H_4$, then $(z-1)y>3.3H_4>0.95$ with an absolute
positive margin, since $4/a-1.05\leq4(1+0.473/6)-1.05<3.3$ by
Lemma~\ref{lem:cross-c}\,\textup{(iii)}. Otherwise choose $4\leq j<k$ with
$H_{j+1}\leq y\leq H_j$. Since $1+0.95/y+0.05y$ is convex on
$(0,\infty)$, the segment joining $(H_j,Z_j)$ and
$(H_{j+1},Z_{j+1})$ lies strictly above its graph. By
Claim~\ref{cl:secant}, $(y,z)$ lies on or above this segment,
so $(z-1)y>0.95+0.05y^2$. In part~\textup{(ii)}, this gives
a positive margin independent of $k$, since $z=O(1)$ and
$y>0.95/(z-1)$. Together with Claim~\ref{cl:shortfall}, this
proves the lemma.
\end{proof}

\section{Numerical inequalities}\label{sec:numerical}

\subsection{The densities and the crossing mean}

We first estimate $\rho_1$ and $\rho_2$ for $rk\leq n\leq rk+r$.
In Section~\ref{sec:nonshift} we need lower bounds on $\rho_1$
and $1-\rho_2$. In Section~\ref{sec:main} we need the error terms
to be uniform in $k$ to locate the largest $n$ for which
$\rho_1\geq\rho_2$.

\begin{lemma}\label{lem:densities}
Let $r,k$ be positive integers and let $d$ be an integer with
$0\leq d\leq r$. Put $n=rk+d$ and
$u=d/r$. Let $\rho_1$ and $\rho_2$ be the densities of a clique
on $rk-1$ points and a cover family with a cover of size $r-1$,
respectively, in $\binom{[n]}k$. As $r\to\infty$, uniformly in $k,d$,
\[
 \rho_1=\left(\frac{k}{k+u}\right)^k+O(1/r)
 \quad\text{and}\quad
 \rho_2=1-\left(1-\frac1{k+u}\right)^k+O(1/r).
\]
As $k\to\infty$, the two main terms tend uniformly on $[0,1]$
to $e^{-u}$ and $1-e^{-1}$, respectively.
\end{lemma}

\begin{proof}
Write $\rho_1=\binom{rk-1}k/\binom nk$ and
$1-\rho_2=\binom{n-r+1}k/\binom nk$ as products of $k$ factors.
For $0\leq i<k$, the factors $(rk-1-i)/(n-i)$ and
$(n-r+1-i)/(n-i)$ differ from $rk/n$ and $1-r/n$ by at most
$(1+id/n)/(n-i)$ and $(1+ir/n)/(n-i)$, respectively. Both errors
are at most $2/(n-k+1)$ since $d\leq r$ and $kr\leq n$.
Replacing one factor at a time changes each product by at most
$2k/(n-k+1)=O(1/r)$ in all, as every factor lies in $[0,1]$.
For the limits, $k\log(1+u/k)=u+O(1/k)$ and
$k\log(1-1/(k+u))=-1+O(1/k)$ uniformly for $0\leq u\leq1$.
\end{proof}

Recall that $x_k=1/(k+c_k)$ satisfies~\eqref{eq:cross}.
We need bounds on $c_k$ in Lemma~\ref{lem:two-sizes} and in
Section~\ref{sec:local}. In the proof of Lemma~\ref{lem:deletion},
the probability of success in example $j$ after deleting the
last $N_k$ observations, where $N_k$ is binomial with parameters
$k$ and $1-kx_k$, is $(kx_k)^kA_j$. We give the estimates
on $A_j$ used in Claim~\ref{cl:shortfall}.

\begin{lemma}\label{lem:cross-c}
Let $k\geq2$ be an integer and let $c\in(0,1)$ satisfy
$(1+c/k)^k-(1-(1-c)/k)^k=1$. For $2\leq j\leq k$ put
\[
 A_j=\sum_{i=0}^{j-1}\binom ki(c/k)^i\big(1-(1-1/j)^{j-i}\big).
\]
Then the following hold.
\begin{itemize}
\item[\rm(i)] We have $0.45<c\leq1/2$, with $c=1/2$ only for $k=2$.
For $q=(1-1/(k+c))^k$ we have $q<e^{-1}$, and $q>1/3$ for $k\geq6$.
\item[\rm(ii)] For $3\leq k\leq5$ we have $\max_{2\leq j<k}A_j<0.9999$.
\item[\rm(iii)] For $k\geq6$ we have
$0.4586+0.081/k<c<0.45869+0.082/k<0.473$ and
\[
 \max\{A_2,A_3,A_4,(A_4+A_5)/2\}\leq1-3\cdot10^{-6}.
\]
\end{itemize}
\end{lemma}

\begin{proof}
The left side of the equation for $c$ is strictly increasing on
$[0,1]$, and each $A_j$ is nondecreasing in $c$. For $k=2$ we have
$c=1/2$. For $k=3,4,5$, substitution in the equation gives $c>0.45$
and the respective upper bounds $0.48609$, $0.47917$ and $0.47504$.
Substituting these upper bounds for $c$ in $A_j$ gives
$\max_{2\leq j<k} A_j<0.9999$ in each case, proving \textup{(ii)}.

For \textup{(iii)}, suppose $k\geq6$ and put
$C_0=0.4586+0.081/k$ and $C_1=0.45869+0.082/k<0.473$.
We bound $c$ by evaluating the difference
$(1+u/k)^k-(1-(1-u)/k)^k-1$ at $u=C_0,C_1$.
Keeping the terms with $i\leq6$ in the two binomial expansions gives
\[
 F(u)=\sum_{i=1}^6\binom ki\frac{u^i-(u-1)^i}{k^i}-1.
\]
At either value of $u$, we have $\max\{u,1-u\}\leq0.55$.
Thus the error is at most
$2\sum_{i\geq7}0.55^i/i!\leq2\cdot0.55^7/(7!(1-0.55/8))<7\cdot10^{-6}$.
To prove $C_0<c<C_1$, it suffices to show that $-F(C_0)$ and $F(C_1)$
both exceed $7\cdot10^{-6}$. For the estimates on the $A_j$, we
substitute $C_1$ for $c$ and prove the same lower bound for
$1-A_2$, $1-A_3$, $1-A_4$ and $2-A_4-A_5$.

All six expressions are polynomials in $1/k$ of degree at most
ten. Indeed, $\binom ki/k^i=\frac1{i!}\prod_{h=0}^{i-1}(1-h/k)$ has
degree $i-1$ for $i\geq1$, and $u^i-(u-1)^i$ has degree $i-1$
in $u$. In the sums defining the $A_j$ we only need $i\leq4$.
Write each expression as $\sum_{h=0}^{10}p_h/k^h$. To bound it
from below for all $k\geq6$, we multiply by $k^{10}$ and expand
in powers of $k-6$. The coefficient of $(k-6)^\ell$ divided by the
corresponding coefficient in $k^{10}$ is
\[
 \sum_{h=0}^{10-\ell}\frac{p_h}{6^h}
 \frac{\binom{10-h}{\ell}}{\binom{10}{\ell}}.
\]
Since $k-6\geq0$, a lower bound for all eleven ratios is a lower
bound for the expression itself. Substituting $\ell=0,\ldots,10$
gives the following table. In each column we give an index $\ell$
at which the ratio is smallest and a strict lower bound on the
minimum in units of $10^{-6}$.
\[
 \begin{array}{c|rrrrrr}
 &-F(C_0)&F(C_1)&1-A_2&1-A_3&1-A_4&2-A_4-A_5\\ \hline
 \ell&9&10&0&0&0&1\\
 \text{Lower bound}&78.41&11.42&13821&2886&212&7.51
 \end{array}
\]
For instance, in the last column the minimum is
$\sum_{h=0}^9(1-h/10)p_h/6^h>7.51\cdot10^{-6}$.
The first two columns give $C_0<c<C_1$. The last four give the
desired bounds on $A_2,A_3,A_4$ and, at $C_1$, the estimate
$1-(A_4+A_5)/2>3.75\cdot10^{-6}$. Since the $A_j$ are
nondecreasing in $c$, this proves part~\textup{(iii)}.

To finish \textup{(i)}, note that $c\leq1/2$ gives
$1-1/(k+c)\leq(k-1/2)/(k+1/2)$. Applying
$\log((1+u)/(1-u))>2u$ at $u=1/(2k)$ gives $q<e^{-1}$.
Since $(1-1/k)^k$ increases with $k$, we have
$q>(1-1/k)^k\geq(5/6)^6>1/3$ for $k\geq6$.
\end{proof}

\subsection{Estimates for the deletion argument}

Recall that $h_i(j)$ is the probability of failure in example $j$
after deleting the last $i$ observations. The concavity in
\textup{(i)} gives the comparison in Claim~\ref{cl:rec}\,\textup{(i)}.
The monotonicity in \textup{(ii)} is used to choose nonnegative
weights in Claim~\ref{cl:secant}.

\begin{lemma}\label{lem:reciprocal}
For positive integers $i,j$ put $h_i(j)=(1-1/j)^{(j-i)_+}$,
where $0^0=1$.
\begin{itemize}
\item[\rm(i)] For fixed $i$, the sequence $1/h_i(j)$ is strictly
increasing and concave for $j\geq i$.
\item[\rm(ii)] For fixed $j$, put
$L_i(j)=1/(h_i(j)/h_i(j+1)-1)-j$ for $1\leq i\leq j$ and
$L_i(j)=0$ for $i>j$. Then $L_1(j)\geq\cdots\geq L_j(j)=0$.
\end{itemize}
\end{lemma}

\begin{proof}
\textup{(i)} Fix $i\geq1$ and let
$g(t)=(i-t)\log(1-1/t)$ for $t\geq\max\{i,2\}$, so that
$e^{g(j)}=1/h_i(j)$ for integers $j$ in this range.
Expanding the logarithm and differentiating, we obtain
\[
 0<tg'(t)=\sum_{\ell\geq2}(i-1+1/\ell)t^{1-\ell}
 \leq\frac{i-1/2}{t-1}\leq2.
\]
Every term of $g'(t)$ is a positive multiple of $t^{-\ell}$ with
$\ell\geq2$, so $g''(t)\leq-2g'(t)/t\leq-g'(t)^2$.
Hence $(e^g)''=e^g(g''+(g')^2)\leq0$, and $e^g$ is strictly
increasing and concave. For $i=1$ the first three values of the
sequence are $1,2,9/4$, so concavity extends to $j=1$.

\textup{(ii)} By part~\textup{(i)}, $h_i(j)/h_i(j+1)>1$ for $1\leq i\leq j$.
For fixed $j\geq2$, increasing $i$ by one up to $j$ multiplies
this ratio by $j^2/(j^2-1)>1$. Hence $L_i(j)$ decreases as $i$
increases to $j$. Since $h_j(j)=1$ and $h_j(j+1)=j/(j+1)$,
we have $L_j(j)=0$, also for $j=1$.
\end{proof}

We now bound the first coordinate $H_j$ of the point $(H_j,Z_j)$
in the proof of Lemma~\ref{lem:deletion}.

\begin{lemma}\label{lem:endpoint}
Let $k\geq6$, $4\leq j\leq k$, $x=1/(k+c_k)$, $a=kx$ and $q=(1-x)^k$.
Let $N$ have the binomial distribution with parameters $k-1$ and
$1-a$. With $h_i(j)$ as in Lemma~\ref{lem:reciprocal}, we have
\[
 H_j=\frac{\E h_{N+1}(j)}q-1>\frac{0.95}{j/a-1.05}.
\]
\end{lemma}

\begin{proof}
Write $c=c_k$ and $t=j-1\geq3$. We replace $N$ by $L=\min\{N,3\}$
so that $L\leq t$ for every $j\geq4$. Then
$h_{N+1}(j)\geq h_{L+1}(j)=h_1(j)(1+1/t)^L$.
Keeping the first three terms of the binomial expansion and
taking expectations, we obtain
\begin{equation}\label{eq:truncate}
 1+H_j\geq\frac{h_1(j)}q
 \left(1+\frac{\E L}t+\frac{\E\binom L2}{t^2}\right).
\end{equation}
To estimate the two expectations, note that $k(1-a)=c/(1+c/k)$.
By Lemma~\ref{lem:cross-c}\,\textup{(iii)}, with
$C_0=0.4586+0.081/k$ we have
$0.473>c>k(1-a)\geq C_0/(1+C_0/k)\geq0.4586-0.13/k$.
The last inequality follows from
$(0.4586-0.13/k)C_0\leq0.4586^2<0.081+0.13$.

Counting the $h$-subsets of the successful trials gives
$\E\binom Nh=\binom{k-1}h(1-a)^h$. In particular
$\E\binom N4\leq0.473^4/24<0.0021$. For $N\geq4$ we have
$N-L=N-3\leq\binom N4$ and
$\binom N2-\binom L2=(N-3)(N+2)/2\leq3\binom N4$. Hence
{\thickmuskip=4.5mu
\begin{align*}
 \E L&\geq(k-1)(1-a)-\E\binom N4
 \geq(1-1/k)(0.4586-0.13/k)-0.0021>0.456-0.59/k,\\
 \E\binom L2&\geq\binom{k-1}2(1-a)^2-3\E\binom N4\geq\frac{(1-1/k)(1-2/k)}2(0.4586-0.13/k)^2-0.0063>0.045,
\end{align*}}
where the lower bound for $\E\binom L2$ is smallest at $k=6$.

To estimate $h_1(j)/q$, we expand both logarithms. In the
expansion of $-\log q$ the terms of even degree are nonnegative
since $c<1/2$. Keeping the first three terms and
using $c^3+(1-c)^3\geq1/4$ and Lemma~\ref{lem:cross-c}\,\textup{(iii)},
we obtain
\begin{align*}
 -\log q
 &= k\log\frac{1+c/k}{1-(1-c)/k}
 \geq 1+\frac{1/2-c}k+\frac{c^3+(1-c)^3}{3k^2}\\
 &\geq 1+\frac{0.04131}k+\frac{1/12-0.082}{k^2}
 >1+\frac{0.041}k.
\end{align*}
Also $\log(eh_1(j))=\sum_{\ell\geq1}1/(\ell(\ell+1)j^\ell)
\geq-\log(1-1/(2j))$ since $2^\ell\geq\ell+1$.
Consequently $(1-1/(2j))h_1(j)/q\geq e^{0.041/k}\geq1+0.041/k$.

Substituting these estimates in~\eqref{eq:truncate} and using
$j/a-1.05=t-0.05+cj/k$ gives
\begin{align*}
 (j/a-1.05)\left(1-\frac1{2j}\right)H_j&\geq(j/a-1.05)\left[\left(1+\frac{0.041}k\right)
 \left(1+\frac{\E L}t+\frac{\E\binom L2}{t^2}\right)-1+\frac1{2j}\right]\\
 &\geq
 \left(t-0.05+\frac{0.458j}k\right)
 \left(\frac1{2j}+\frac{0.456-0.59/k}t+\frac{0.045}{t^2}+\frac{0.041}k\right).
\end{align*}
We show that the last product exceeds $0.95(1-1/(2j))$.
For fixed $j\geq4$ both factors are positive affine functions of
$1/k$ on $[0,1/6]$. The logarithm of the product is concave, so
it suffices to check the endpoints of this interval.

Subtract $0.95(1-1/(2j))$ from the product, multiply by $jt^2$
and put $w=j-4$. At $1/k=0$ the resulting polynomial is
$0.006w^3+0.0322w^2+0.05115w+0.0234$. At $1/k=1/6$ the quartic
is bounded below, coefficient by coefficient, by
$0.007w^4+0.068w^3+0.20w^2+0.21w+0.08$. Both polynomials
are positive for $w\geq0$.
\end{proof}

\subsection{An estimate for the normal approximation}

Finally we give the estimate for $\sigma$ used after the normal
approximation in the proof of Claim~\ref{cl:small-variance}\,\textup{(ii)}.

\begin{lemma}\label{lem:normal-numeric}
Let $12/13<a<1$, $0\leq u\leq1/3$, $0\leq H\leq0.15$ and
$H\leq t\leq1$. Put $\lambda=a(1-t)/(1-H)$. Suppose that
$\sigma\geq0$ satisfies $t+0.43u-0.05\leq\sigma^2\leq7/6$ and
\[
 (0.5-1.0001e^{-(a-\lambda)}H)\sigma
 \leq0.4(t-H-u/4)+\frac{\max\{u,0.07\}}3+0.143\sqrt{0.07u}.
\]
Then $\sigma<0.18$.
\end{lemma}

\begin{proof}
We first bound the right side by $0.4(t+0.43u-H)+0.05$.
Indeed, $\sqrt{0.07u}\leq(u+0.07)/2$. Subtracting
$0.4(t+0.43u-H)$ leaves at most
$\max\{u,0.07\}/3+0.143(u+0.07)/2-0.272u$, a convex function of
$u$ which is less than $0.05$ at $u=0,1/3$.

Since $(t-H)/(1-H)$ is nonincreasing in $H$,
$(a-\lambda)/a=(t-H)/(1-H)\geq(t-0.15)_+/0.85$.
We have $e^{-a}<0.4$ as $a>12/13$. By convexity of $e^{-y}$
on $[0,a]$, we obtain
\[
 e^{-(a-\lambda)}\leq1-0.6\frac{a-\lambda}a
 \leq1-0.7(t-0.15)\leq1.21-0.7(t+0.43u),
\]
where the last inequality uses $u\leq1/3$. Since
$0.0001e^{-(a-\lambda)}H<0.001$, substituting both estimates gives
\begin{align*}
 0&\geq(0.499-1.21H)\sigma+0.4H-(0.4-0.7H\sigma)(t+0.43u)-0.05\\
 &\geq(0.499-1.175H)\sigma+0.4H-0.4\sigma^2+0.7H\sigma^3-0.07.
\end{align*}
For the second inequality we used $t+0.43u\leq\sigma^2+0.05$
and $0.4-0.7H\sigma>0$, as $H\leq0.15$ and
$\sigma\leq\sqrt{7/6}<1.081$.

Suppose $\sigma\geq0.18$. On $[0.18,1.081]\times[0,0.15]$,
the polynomial in the last line is affine in $H$ and concave in
$\sigma$, since its second derivative in $\sigma$ is
$4.2H\sigma-0.8<0$. Thus its minimum occurs at a vertex.
Substitution at the four vertices gives the minimum $0.0019946$
at $(\sigma,H)=(1.081,0)$, contradicting the displayed inequality.
Hence $\sigma<0.18$.
\end{proof}

\pdfbookmark[1]{Acknowledgments}{acknowledgments}
\section*{Acknowledgments}
B. Lv is supported by the National Natural Science Foundation of China
(12571347 \& 12131011), and the Beijing Natural Science Foundation (1252010).
\bigskip

\noindent\textbf{Declaration on the use of AI.}\;
The authors used several versions of ChatGPT (mainly GPT-6 Pro and GPT-6 Astra) to assist
with testing their ideas, performing technical calculations, and exploring
simplifications of involved arguments.
All AI-assisted content was independently checked and reviewed by the
authors before being incorporated into the manuscript. The authors take
full responsibility for the accuracy, integrity, and originality of the
manuscript.

\pdfbookmark[1]{References}{references}

\end{document}